\documentclass{amsart}
\usepackage{amsmath,amssymb,amsfonts,amsthm}
\usepackage{graphicx}
\usepackage{xcolor}
\numberwithin{equation}{section}
\theoremstyle{plain}
\newtheorem{theorem}{Theorem}[section]
\newtheorem{proposition}[theorem]{Proposition}
\newtheorem{lemma}[theorem]{Lemma}
\newtheorem{corollary}[theorem]{Corollary}
\theoremstyle{definition}

\newtheorem{definition}[theorem]{Definition}
\newtheorem{example}[theorem]{Example}
\theoremstyle{remark}
\newtheorem{remark}[theorem]{Remark}
\usepackage{tikz}
\usetikzlibrary{patterns}
\usepackage{placeins}
\usepackage[breaklinks,colorlinks]{hyperref}
\usepackage{geometry}
\usepackage[shortlabels]{enumitem}
\usepackage{cite}
\newcommand{\G}{\mathcal G}
\newcommand{\V}{\mathcal V}
\newcommand{\E}{\mathcal E}
\newcommand{\dd}{\,\mathrm d}
\renewcommand{\Cap}{\operatorname{Cap}}
\newcommand{\EE}{\mathbb E}
\newcommand{\PP}{\mathbb P}
\newcommand{\en}[2]{\mathfrak a(#1,#2)}
\newcommand{\R}{\mathbb R}
\newcommand{\Z}{\mathbb Z}

\begin{document}
\title[Lane-Emden inequalities on metric graphs I]{Lane-Emden inequalities on metric graphs I: Capacity, volume, and sharp Liouville theorems}

\author{Yang Liu}
\address{Yau Mathematical Sciences Center, Tsinghua University, Beijing, 100084, China}
\email{dliuyang@tsinghua.edu.cn}

	\author{Yong Lin}
\address{Yau Mathematical Sciences Center; Department of Mathematical Sciences, Tsinghua University, Beijing, 100084, China}
\email{yonglin@tsinghua.edu.cn}

	\author{Yuhua Sun}
\address{School of Mathematical Sciences and LPMC, Nankai University, Tianjin, 300071, China}
\email{sunyuhua@nankai.edu.cn}
	\thanks{Corresponding author: Yuhua Sun}


\begin{abstract}
	In this paper, we study the Lane-Emden inequality $-u''\geq\sigma u^q$, $q>1$, for the  Kirchhoff Laplacian on noncompact metric graphs. By decomposing the Green current into directed paths and applying a one-dimensional Hardy inequality, we prove a relative capacity lower bound for the nonlinear Green energy on finite balls, with the optimal constant $(q-1)/2$. For any nonzero nonnegative weak supersolution, a regularized estimate and a bound on the slope of the Green function give uniform bounds on both the Green energy and the value of the Green function at its pole along an exhaustion. We combine these bounds to prove Liouville theorems under capacity or volume growth conditions. We use natural balls when $\sigma\geq c>0$ and potential-adapted balls with weighted volume when $\sigma>0$. In each case, we assume that every closed ball of finite radius meets finitely many edges. For radial chains with arbitrary layer multiplicities and radial potentials, we use the tail resistance to characterize the existence of supersolutions and explicitly construct positive classical supersolutions. On these chains, we show that the volume thresholds are sharp at every finite iterated-logarithmic order. We impose no uniform bounds on vertex degrees or edge lengths and allow edge lengths to approach zero.
\end{abstract}
\maketitle
\tableofcontents

\section{Introduction}\label{sec:intro}
Let $\G=(\V,\E)$ be an infinite, connected, locally finite metric graph with edge lengths $\ell_e$ and arc-length measure $m$. We consider the Lane-Emden inequality
\begin{equation}\label{eq:problem}
	-u_e''\geq\sigma_e u_e^q
	\quad\text{in }(0,\ell_e),\quad e\in\E,
	\qquad u\geq0,\quad q>1.
\end{equation}
Throughout this paper, we assume that the potential $\sigma=\{\sigma_e\}_{e\in\E}$ is nonnegative and not identically zero, with $\sigma_e\in C([0,\ell_e])$ for every $e\in\E$. We do not require the values of $\sigma_e$ on adjacent edges to agree at their common vertex.

We study \eqref{eq:problem} through the Dirichlet form associated with the Kirchhoff Laplacian. In Subsection~\ref{subs:solutionclass}, we introduce the notions of classical and weak supersolutions.
Our main aim is to find conditions on the geometry of $\G$ and the potential $\sigma$ under which every nonnegative weak supersolution of \eqref{eq:problem} vanishes identically. We also examine the sharpness of these conditions.

On each open edge, \eqref{eq:problem} is an ordinary differential inequality. However, the least energy required for a function to equal one on a ball and vanish outside a larger ball depends
on how the edges of the graph are connected. We measure this energy by capacity, the infimum of the Dirichlet energy over compactly supported tests. Furthermore, we allow unbounded vertex degrees and edge lengths, as well as arbitrarily short edges. These features motivate the development of an approach based directly on the Dirichlet energy and the Kirchhoff structure of metric graphs. The main results use capacity and volume to exclude nonzero nonnegative weak supersolutions when each bounded ball in the chosen distance meets finitely many edges. The direct metric-graph proof establishes a finite-domain capacity estimate with the optimal coefficient $(q-1)/2$. 

The study of positive solutions to superlinear elliptic inequalities is closely related to nonlinear potential theory. In their fundamental work, Kalton and Verbitsky \cite{KV} developed a general framework connecting the solvability of nonlinear integral equations with weighted norm inequalities
for positive integral operators. On Riemannian manifolds, volume growth and potential theory for superlinear elliptic inequalities have been developed in \cite{GS,GSV,QS}. In particular, Grigor'yan,
Sun, and Verbitsky \cite{GSV} established existence results in terms of Green functions and the potential.

For infinite weighted graphs, Gu, Huang, and Sun \cite{GHS} established the nonexistence of positive supersolutions of $-\Delta u\geq u^q$ under the volume growth condition
\[
\mu(B(o,n))\lesssim
n^{\frac{2q}{q-1}}(\log n)^{\frac{1}{q-1}}
\]
for all sufficiently large $n$, assuming that the transition probabilities between neighboring vertices are uniformly bounded away from zero. By constructing counterexample on weighted homogeneous trees, they also showed that both exponents in the volume growth condition are sharp. 

Monticelli, Punzo, and Somaglia \cite{MPS} studied a general inequality $-\Delta u\geq\sigma u^q$ on graphs, where $\sigma>0$. Rather than working with the usual graph distance, they considered a pseudo-metric $d$ with finite balls and bounded jumps. More precisely, under their assumptions on the graph, if
\begin{align*}
	\bigl(\Delta d(o,\cdot)\bigr)(x)
	&\lesssim d(o,x)^{-\alpha}
	&&\text{for all sufficiently large }d(o,x),\\
	\sum_{x\in B_d(o,2R)\setminus B_d(o,R)}\mu(x)
	\sigma(x)^{-\frac{1}{q-1}}
	&\lesssim R^{\frac{(1+\alpha)q}{q-1}}
	&&\text{for all sufficiently large }R,
\end{align*}
for some $\alpha\in[0,1]$, then every nonnegative supersolution is identically zero. 

Chen, Hua, and Zhou \cite{CHZ} studied positive solutions of $-\Delta u=Qu^q$ on $\Z^d$, the discrete half-space, and a discrete quadrant-type domain, with homogeneous Dirichlet boundary conditions in the latter two cases. On the whole lattice $\Z^d$, their nonexistence result applies when $d\geq3$, $\alpha<2$, $Q(x)\gtrsim(1+|x|)^{-\alpha}$ for sufficiently large $|x|$, and $1<q\leq(d-\alpha)/(d-2)$. Gu, Hao, Huang, and Sun~\cite{GHHS} investigated the existence and nonexistence of positive solutions to $-\Delta u\geq\sigma u^q$ on general infinite weighted graphs. For a positive potential $\sigma$, they introduced the measure $\nu=\sigma\mu$ and considered balls $B_r$ with respect to a complete $\nu$-adapted path metric. They showed that under the sharp integral condition
\[
\int_1^\infty
\frac{r^{2q-1}}{\nu(B_r)^{q-1}}\,\dd r=\infty,
\]
there exists no positive solution. One of the key tools in their proof is the flow decomposition of the finite Green current into directed paths, which leads to the following estimate in terms of relative capacity:
\[
\sum_{x\in B_R}g_{B_R}(o,x)^q\nu(x)
\geq c_q\int_0^R r\,\Cap_{B_R}(B_r)^{1-q}\,\dd r.
\]
They further established a necessary and sufficient condition for the existence of positive supersolutions on a connected domain $\Omega$ admitting a finite Dirichlet Green function. Namely, a positive supersolution exists if and only if there are $o\in\Omega$ and $C>0$ such that
\[
G_\Omega\bigl(\sigma g_\Omega(o,\cdot)^q\bigr)(x)
\leq Cg_\Omega(o,x),\qquad x\in\Omega.
\]
The flow decomposition method can also be used to deal with $p$-Laplace inequalities \cite{GHHSpLap} and coupled Lane-Emden systems \cite{GHHSsystem} on weighted graphs under suitable integral volume growth conditions.

On compact metric graphs, Sato \cite{Sato} studied positive least-energy solutions of $-u''=u^p$ with Dirichlet-Kirchhoff conditions and showed that, as $p\to\infty$, after passing to a subsequence, they converge to
\[
\frac{G(\cdot,a_*)}{G(a_*,a_*)},
\qquad G(a_*,a_*)=\max_{a\in\G}G(a,a),
\]
where $G$ is the Dirichlet-Kirchhoff Green function. On noncompact metric graphs, related existence questions arise for the stationary Schr\"odinger equation $-u''+\lambda u=|u|^{p-2}u$. De Coster et al.~\cite{DDGST} used action levels at infinity to study the existence of ground states and nodal ground states. Using blow-up analysis, Carrillo et al.~\cite[Corollary~2.10]{CDGJT}
proved a Liouville theorem for bounded solutions with finite Morse index of $-u''=\rho(x)|u|^{p-2}u$ on Kirchhoff star graphs, under an edgewise lower-bound condition on the nonzero reaction coefficient.

For semilinear elliptic problems on metric graphs, Liu, Lin and Zhang \cite{LLZ19} studied the  inequality
\[
-\Delta_{\G}u\geq V|u|^q,
\]
where the Laplacian $\Delta_{\G}$ includes contributions from both the vertices and the edges. By constructing test functions based on a modified distance function, they established nonexistence results under growth conditions on the integrals of $V^{-1/(q-1)}$ over annuli. In a subsequent paper \cite{LLZ20}, they considered the parabolic and hyperbolic inequalities
\[
u_t\geq\Delta_{\G}u+h|u|^q,\qquad u_{tt}\geq\Delta_{\G}u+h|u|^q
\]
with the same Laplacian. More recently, the semilinear heat equation $u_t=u''+f(u)$ with Kirchhoff vertex conditions was considered in  \cite{Liu21}, where a modified distance function was used to construct a positive integrable weight for the study of finite-time blow-up.  In contrast to these works, for the elliptic problem \eqref{eq:problem}, our approach in this paper is based on Green functions and the Dirichlet energy. In particular, under the corresponding growth condition on the potential, Corollary~\ref{cor:llz-edge} provides an alternative proof of the nonexistence result in \cite[Theorem~3.1]{LLZ19} for nonnegative supersolutions when the Laplacian and the reaction term act only on the edges.

We first state our main result for the natural path metric $d$, in which we measure the length of a path using the physical lengths of its edge segments. There are several ways to define the solution: for example, classical supersolutions are required to be continuous at the vertices and to satisfy the Kirchhoff condition, whereas the weak formulation is based on the Dirichlet form and continuous, compactly supported Sobolev test functions. We give the precise definitions in Subsection~\ref{subs:solutionclass}.

Fix a vertex $o\in\V$. For the natural path distance $d$ and $r>0$, write
\[
B_d(o,r)=\{x\in\G:d(o,x)<r\},\qquad
\overline B_d(o,r)=\{x\in\G:d(o,x)\leq r\}.
\]
Throughout the paper, we define capacities in terms of the Dirichlet energy
\[
\mathfrak a(\varphi,\varphi)
=\sum_{e\in\E}\int_e|\varphi_e'|^2\,\dd m,
\]
where the derivative on each edge is taken with respect to its physical coordinate. We introduce the relative and global capacities in Subsection~\ref{subs:capacities}. In all capacity conditions, we adopt the convention $0^{1-q}=+\infty$.

\begin{theorem}\label{thm:main}
Assume that every closed finite-radius ball for $d$ meets finitely many edges and that $\sigma_e(x)\geq c>0$ on every edge $e$, with $c$ independent of $e$ and $x$. If \eqref{eq:problem} has a nonzero nonnegative weak supersolution, then
\begin{align}
 \int_1^\infty r\,\Cap_\G(\overline B_d(o,r))^{1-q}\dd r
 &<\infty,\label{eq:main-cap}\\
 \int_1^\infty
 \frac{r^{2q-1}}{m(B_d(o,r))^{q-1}}\dd r
 &<\infty.\label{eq:main-volume}
\end{align}
In particular, if either integral diverges, then the zero function is the only nonnegative weak supersolution of \eqref{eq:problem}.
\end{theorem}

Under the uniform positive lower-bound assumption on $\sigma$, the two necessary conditions above depend only on the capacity and volume of balls in the natural metric. As for the geometry of $\G$, we require only that every closed ball of finite radius meet finitely many edges. This assumption is strictly weaker than a uniform positive lower bound on the edge lengths. Indeed, as we show in Subsection~\ref{subs:adapted}, the condition $\inf_{e\in\E}\ell_e>0$ ensures that every natural ball of finite radius meets only finitely many edges. The converse fails even on a ray with successive edge lengths $\ell_{e_n}=1/(n+1)$, $n\geq0$.

We next consider positive potentials $\sigma$ that may approach zero along the graph. Here $\sigma>0$ means that $\sigma_e$ is strictly positive on each closed edge $[0,\ell_e]$. In the absence of a uniform positive lower bound on $\sigma$, we introduce a path metric depending on $\sigma$. For each $e\in\E$, choose $k_e\in C([0,\ell_e])$ such that
\[
0<k_e(x)\leq\sqrt{\sigma_e(x)}, \qquad 0\leq x\leq\ell_e.
\]
Let $d_\rho$ denote the path metric with length element $k_e(x)|\dd x|$ on each edge. For $r>0$, write
\[
B_r=B_\rho(o,r),\qquad\overline B_r=\{x\in\G:d_\rho(o,x)\leq r\},
\]
and set
\[
\dd\nu=\sigma\,\dd m,\qquad V_\nu(r)=\nu(B_r)=\int_{B_r}\sigma\,\dd m.
\]
We use the adapted metric $d_\rho$ to define the balls and the measure $\nu$ to compute their weighted volumes. Throughout the paper, we continue to take derivatives with respect to the
physical edge coordinate and compute capacities with respect to the original Dirichlet form.

\begin{theorem}\label{thm:adapted}
Let $\sigma>0$, and let $d_\rho$ be an adapted path metric as above. Suppose that every closed ball of finite radius in $(\G,d_\rho)$ meets only finitely many edges. If \eqref{eq:problem} admits a nonzero nonnegative weak supersolution, then
\begin{align}
 \int_1^\infty r\,\Cap_\G(\overline B_r)^{1-q}\dd r
 &<\infty,\label{eq:adapted-cap}\\
 \int_1^\infty \frac{r^{2q-1}}{V_\nu(r)^{q-1}}\dd r
 &<\infty.\label{eq:adapted-volume}
\end{align}
In particular, if either integral diverges, then every nonnegative weak supersolution of \eqref{eq:problem} vanishes identically.
\end{theorem}

Among all admissible choices of $k_e$, the choice $k_e=\sqrt{\sigma_e}$ defines the largest path metric, which we denote by $d_\sigma$. Indeed, for any admissible density $k$, we have $d_\rho\leq d_\sigma$ and $\overline B_{d_\sigma}(o,r)\subseteq\overline B_\rho(o,r)$. Thus, if a closed ball of finite radius in the metric $d_\sigma$ meets infinitely many edges, the same holds for every other admissible choice of $k$. In Remark~\ref{rem:adapted}, we construct such an example on a ray whose edges all have physical length one.

In Example~\ref{ex:decaying-potential}, we consider a decaying potential for which every adapted ball of finite radius meets only finitely many edges. For the canonical adapted metric $d_\sigma$, both integrals in \eqref{eq:adapted-cap} and \eqref{eq:adapted-volume} converge if and only if $q>3/2$. This is precisely the range of $q$ for which \eqref{eq:problem} admits a positive classical supersolution. However, the volume integral in \eqref{eq:main-volume}, computed in the natural metric, diverges for $3/2<q\leq2$. This example shows that we cannot drop the assumption that $\sigma$ is uniformly bounded away from zero in Theorem~\ref{thm:main}.

The following corollary provides a sufficient condition for nonexistence in terms of the growth of $V_\nu(r)$.
\begin{corollary}\label{cor:volume}
Suppose that $\G$, $\sigma$ and $d_\rho$ satisfy the assumptions of Theorem~\ref{thm:adapted}. Every nonnegative weak supersolution vanishes if, for some $C>0$,
\[
 V_\nu(r)\leq Cr^{\frac{2q}{q-1}}(\log r)^\theta\quad\text{for large }r,\qquad \theta\leq\frac{1}{q-1}.
\]
More generally, for a finite integer $s\geq1$, the same conclusion holds if
\[
 V_\nu(r)\leq Cr^{\frac{2q}{q-1}}
 \left(\prod_{j=1}^{s-1}(\log_j r)^{\frac{1}{q-1}}\right)
 (\log_s r)^\theta,\qquad \theta\leq\frac{1}{q-1},
\]
where $\log_j r$ denotes the $j$th iterated logarithm, with $\log_1 r=\log r$ and $\log_{j+1}r=\log(\log_j r)$ whenever $\log_j r>0$, evaluated for sufficiently large $r$, and an empty product equals one. Under the hypotheses of Theorem~\ref{thm:main}, both conclusions also hold with $V_\nu(r)$ replaced by $m(B_d(o,r))$.
\end{corollary}

The Nash-Williams inequality allows us to express the capacity condition \eqref{eq:adapted-cap} in terms of edge cutsets, yielding a convenient criterion for nonexistence.

\begin{corollary}\label{cor:cutsets}
Assume the hypotheses of Theorem~\ref{thm:adapted}. For some $r_0\geq1$ and every $r\geq r_0$, suppose there is a sequence of pairwise edge-disjoint cutsets $\{\Pi_j(r)\}_{j\geq1}$ for $\overline B_r$. Each cutset is a finite nonempty set of original edges whose interiors are disjoint from $\overline B_r$. Removing those interiors leaves the ball in a component with finitely many
vertices. Set
\[
 S(r)=\sum_{j\geq1}
 \left(\sum_{e\in\Pi_j(r)}\ell_e^{-1}\right)^{-1}.
\]
If $S$ is measurable and
\begin{equation}\label{cor:cutsets-condition}
 \int_{r_0}^\infty rS(r)^{q-1}\dd r=\infty,
\end{equation}
then every nonnegative weak supersolution of \eqref{eq:problem} is zero.
\end{corollary}

Let natural annuli be
\[
E_R=\{x\in\G:R\leq d(o,x)\leq 2R\}.
\]
As in \cite[(2.2) and (3.3)]{LLZ19}, integration over $E_R$ includes the portion of each edge lying in the annulus, so
\[
\int_{E_R}f\,\dd m=\sum_{e\in\E}\int_{e\cap E_R}f_e\,\dd m,
\qquad f\geq0\text{ measurable}.
\]
As a further application of the Green energy estimate, we obtain an edge-only Kirchhoff analogue of the nonexistence result in \cite[Theorem~3.1]{LLZ19}. 

\begin{corollary}\label{cor:llz-edge}
	Assume that $0<\ell_*:=\inf_e\ell_e\leq\sup_e\ell_e=:\ell^*<\infty$. Let $\sigma$ be positive and continuous on each closed edge, and suppose that for some $C>0$ and all sufficiently large $R$,
	\begin{equation}\label{eq:llz-edge-growth}
		\int_{E_R}\sigma^{-1/(q-1)}\dd m\leq CR^{q/(q-1)}.
	\end{equation}
Then every nonnegative weak supersolution of \eqref{eq:problem} vanishes identically. In particular, this holds for every nonnegative classical supersolution in the sense of Definition~\ref{def:solution}.
\end{corollary}

Theorems~\ref{thm:main} and~\ref{thm:adapted} and Corollaries~\ref{cor:volume}, \ref{cor:cutsets} and~\ref{cor:llz-edge} are proved in Subsection~\ref{subs:liouville}. The proof of Theorem~\ref{thm:adapted} compares upper and lower bounds for one finite-domain quantity. For a regular radius $R$, let $g_R=g_{B_R}(o,\cdot)$ be the Green function on $B_R$ with pole at $o$, satisfying the Dirichlet boundary condition $g_R=0$ on $\partial B_R$, and set
\[
M_R=\int_{B_R}\sigma g_R^q\dd m.
\]
The decomposition of the Green current in Lemma~\ref{lem:flow} and a sharp one-dimensional Hardy inequality in Lemma~\ref{lem:hardy} yield the lower estimate in Proposition~\ref{prop:lower}. If a nonzero nonnegative weak supersolution exists, Proposition~\ref{prop:upper} bounds $M_R$ uniformly along an exhaustion by regular balls. Combining these two estimates, we obtain
\[
\frac{q-1}{2}\int_0^R r\,\Cap_{B_R}(\overline B_r)^{1-q}\,\dd r\leq M_R\leq C
\]
along the exhaustion, where $C$ is independent of $R$. Letting $R\to\infty$ yields  \eqref{eq:adapted-cap}. For the volume condition, we estimate the relative capacity using a radial cutoff that equals one on $\overline B_r$ and vanishes outside $B_{qr}$, with $0<r\leq R/q$. We then let $R\to\infty$ in \eqref{eq:finite-volume}, which proves \eqref{eq:adapted-volume}. Finally, when $\sigma\geq c>0$, the function $c^{1/(q-1)}u$ is a weak supersolution of \eqref{eq:problem} with potential one. Taking $k_e\equiv1$ in Theorem~\ref{thm:adapted}, we obtain Theorem~\ref{thm:main}.

Two points in the proof deserve particular attention. First, the pole $o$ has zero arc-length measure, so its contribution alone cannot give a positive lower bound as in \cite[Lemma~4.2]{GHHS}. Instead, we integrate over a fixed segment on which $\sigma$ has positive mass. The slope bound $|g_R'|\leq1$ gives $M_{D_n}\geq b(g_{D_n}(o)-L)_+^q$ with $b,L>0$ independent of large $R$. A regularized Picone-type estimate gives $M_{D_n}\leq C g_{D_n}(o)^{q-1}$. Comparing the powers yields uniform bounds for both $M_{D_n}$ and $g_{D_n}(o)$. This argument works on any admissible exhaustion $\{D_n\}$ of $\G$, and it suffices to assume that $\sigma$ is nonnegative, continuous on each closed edge and not identically zero.

Second, we follow the first-exit argument in \cite[Section~6]{GHHS}. Along a directed path $\gamma$, the Green function decreases strictly, while the distance from $o$ may increase or decrease. We parametrize $\gamma$ by adapted arc length and apply a one-dimensional Hardy inequality with the optimal constant $(q-1)/2$. For each $0<r<R$, let $Z_r(\gamma)$ denote the value of the Green function at the first point where $\gamma$ meets the sphere $\{d_o=r\}$. By continuity, every path from $o$ to $\partial_aB_R$ meets this sphere, and the adapted length of the path up to this point is at least $r$. Applying the weighted Cauchy-Schwarz inequality along the remaining part of each path and taking expectations with respect to the probability measure associated with the Green current, we obtain
\[
\mathbb E\bigl[Z_r(\gamma)^{q-1}\bigr]\geq\Cap_{B_R}(\overline B_r)^{1-q}.
\]
The argument remains valid even if $\gamma$ returns to $B_r$ after its first visit to the sphere.

By working directly on the metric graph, we obtain the explicit constant $(q-1)/2$ in \eqref{eq:finite-cap}. In Proposition~\ref{prop:sharp-capacity}, we build a family of radial chains to show that this constant is optimal. Radial chains also allow us to characterize the existence of positive supersolutions and to examine the sharpness of the volume growth conditions at each finite logarithmic order. A radial chain $\G_N$ consists of vertices $v_0,v_1,\ldots$ and $N_n$ parallel edges of length one joining $v_n$ to $v_{n+1}$, where each $N_n$ is a positive integer. Taking $o=v_0$ as the root, we write
\[
r=d(o,x),\qquad N(r)=N_{\lfloor r\rfloor},
\]
where $r$ denotes the radial coordinate of $x$ and $N(r)$ is the number of parallel edges in the corresponding layer.

In fact, finite pumpkin chains have appeared in the spectral analysis of metric graphs \cite{KKMM}. For related one-dimensional reductions on infinite radial metric graphs, see \cite{KN-antitree}. Our next theorem establishes the existence of positive supersolutions on $\G_N$ in terms of the radial potential and the resistance from each layer to infinity. We impose no growth or monotonicity condition on the sequence $\{N_n\}$.

\begin{theorem}\label{thm:radial}
Let $\sigma:[0,\infty)\to[0,\infty)$ be continuous and not identically zero. We regard $\sigma$ as a radial potential on $\G_N$ by setting $\sigma(x)=\sigma(d(o,x))$ for every $x\in\G_N$. Define
\begin{equation}\label{eq:radial-R}
 R(r)=\int_r^\infty\frac{\dd s}{N(s)}.
\end{equation}
There exists a positive classical supersolution of \eqref{eq:problem} on $\G_N$ if and only if
\begin{equation}\label{eq:radial-classification}
 R(0)<\infty,\qquad
 M:=\int_0^\infty N(r)\sigma(r)R(r)^q\dd r<\infty.
\end{equation}
Necessity holds for every nonzero nonnegative weak supersolution, including nonradial ones. When the conditions in \eqref{eq:radial-classification} hold, define
\begin{equation}\label{eq:radial-H}
 H(r)=R(r)\int_0^rN(s)\sigma(s)R(s)^q\dd s
       +\int_r^\infty N(s)\sigma(s)R(s)^{q+1}\dd s.
\end{equation}
Then $u=AH(d(o,x))$ is a positive classical supersolution whenever $A>0$ and $A^{q-1}M^q\leq1$.
\end{theorem}

For nonnegative quantities, $A\asymp B$ stands for 
$$cB\leq A\leq CB$$  
for some constants $0<c\leq C<\infty$ independent of the variables under consideration. In what follows, we fix the notation that will be employed throughout the estimates. The following Theorem~\ref{thm:sharp} shows that the volume growth conditions in Corollary~\ref{cor:volume} are optimal at each finite logarithmic order, which is achieved by constructing radial chains with a sharp threshold for the existence of positive classical supersolutions.

\begin{theorem}\label{thm:sharp}
Fix $q>1$ and an integer $s\geq1$. For every $\theta\in\R$ there is a radial chain $\G_N$ whose volume satisfies, for sufficiently large $r$,
\begin{equation}\label{eq:sharp-volume}
 m(B_d(o,r))\asymp r^{\frac{2q}{q-1}}
 \left(\prod_{j=1}^{s-1}(\log_j r)^{\frac{1}{q-1}}\right)
 (\log_s r)^\theta.
\end{equation}
On this chain, $-u''\geq u^q$ has a positive classical supersolution exactly when $\theta>1/(q-1)$.
\end{theorem}

This paper is devoted to geometric necessary conditions for the existence of nonzero nonnegative supersolutions and to the sharpness of these conditions. In subsequent work \cite{PartII}, we will use the finite-domain results of this paper to characterize the existence of positive supersolutions
in terms of Green functions. We will also establish sufficient conditions for existence and examine the limitations of the volume and capacity growth conditions, and derive the global capacity and volume conditions from the corresponding results on weighted discrete graphs.

The rest of the paper is organized as follows. In Section~\ref{sec:setting}, we introduce the basic notions of analysis on metric graphs and construct Green functions on finite domains. In Section~\ref{sec:flow}, we establish uniform upper bounds and sharp lower bounds for the nonlinear Green energy and use them to prove the Liouville theorems. Finally, in Section~\ref{sec:radial}, we characterize the existence of positive supersolutions on radial chains and construct examples to show the sharpness of the capacity estimate and the logarithmic volume bounds. A statement on the use of AI tools is provided at the end of the paper.

\section{Metric graph calculus and finite Green functions}\label{sec:setting}

We begin by defining the function spaces for the inequality and its test functions. Throughout the proofs, we distinguish carefully between point values at vertices, derivatives along edges, and boundary conditions.

\subsection{The graph, its distances, and arc-length measure}

Let $\V$ and $\E$ be countable sets of vertices and edges. Each edge $e\in\E$ has a finite positive length $\ell_e$ and is parametrized by a coordinate $x\in[0,\ell_e]$. The endpoints $x=0$ and $x=\ell_e$ correspond to its initial vertex $i(e)$ and terminal vertex $j(e)$, respectively. Every edge links a pair of distinct vertices, and several edges can share the same two endpoints. In this paper, we assume that $\G$ is infinite, connected and locally finite. Local finiteness means
\[
 \deg(v):=\#\{e\in\E:e\ni v\}<\infty,\qquad\forall\ v\in\V.
\]
There is no requirement for a uniform bound on these vertex degrees or on the edge lengths. Taking $i(e)$ to be the zero point fixes the edge coordinate.

\begin{figure}[htbp]
\centering
\begin{tikzpicture}[x=1.05cm,y=1cm]
  \coordinate (a) at (0,0);
  \coordinate (b) at (3.45,0);
  \coordinate (c) at (1.25,-1.45);
  \coordinate (d) at (4.7,-0.95);
  \draw[black!65,semithick] (a) to[out=-70,in=175] (c)
    to[out=10,in=-115] (b) to[out=-27,in=150] (d);
  \draw[black!65,semithick] (a) to[out=-15,in=-165] (b);
  \draw[black!65,densely dashed] (a) to[out=180,in=25] (-0.8,-0.45)
    (d) to[out=12,in=210] (5.4,-0.65);
  \draw[blue!65!black,very thick]
    (a) .. controls (0.95,1.4) and (2.55,1.4) .. (b)
    coordinate[pos=.55] (p);
  \fill (a) circle (2pt) node[above left=2pt] {$i(e)$};
  \fill (b) circle (2pt) node[above right=2pt] {$j(e)$};
  \fill (c) circle (2pt);
  \fill (d) circle (2pt);
  \fill[blue!65!black] (p) circle (2pt) node[above=3pt] {$e(x)$};
  \draw[blue!65!black,very thick] (6.1,0) -- (9.2,0);
  \fill (6.1,0) circle (2pt) node[below=3pt] {$0$};
  \fill (9.2,0) circle (2pt) node[below=3pt] {$\ell_e$};
  \fill[blue!65!black] (7.805,0) circle (2pt) node[below=3pt] {$x$};
  \node at (7.65,.7) {$e\simeq[0,\ell_e]$};
\end{tikzpicture}
\caption{A portion of a metric graph and the coordinate interval of its highlighted edge. The arc and interval represent the same edge, with coordinate $x$ measured from $i(e)$.}
\label{fig:metric-graph}
\end{figure}
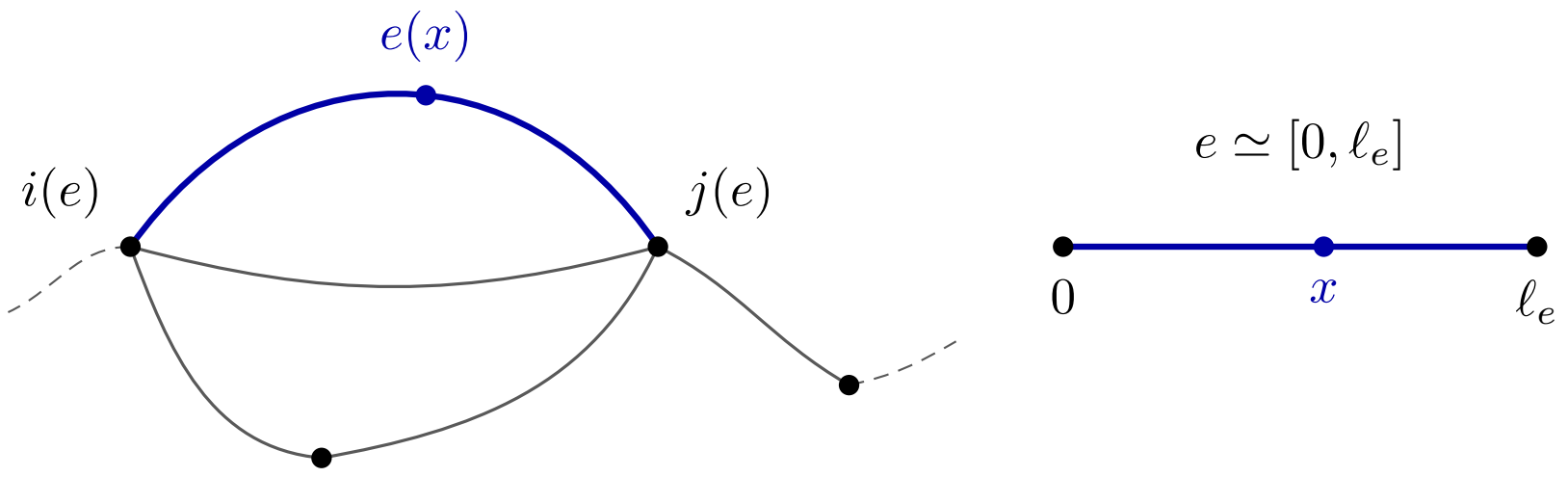

Figure~\ref{fig:metric-graph} shows an edge and its coordinate interval. A finite edge path need not fully cover its first and last edges; its physical length is the sum of the lengths of all its individual interval segments. The natural path distance is
\[
 d(x,y)=\inf\{\operatorname{length}(\gamma): \gamma\text{ is a finite edge path from }x\text{ to }y\}.
\]
Connectivity makes this infimum finite. The graph consists only of its vertices and the interiors of its edges, with no metric completion taken. Local finiteness ensures that the path-metric topology on $\G$ agrees with the topology obtained by gluing the edge endpoints. Each point has a neighborhood that meets only finitely many edges, so by a finite covering argument, every compact subset of $\G$ also meets only finitely many edges.

The arc-length measure $m$ assigns the Lebesgue measure to each open edge, while all vertices carry measure zero. Thus, for a nonnegative measurable function $f$,
\[
 \int_\G f\dd m=\sum_{e\in\E}\int_0^{\ell_e}f_e(x)\dd x,
 \]
 \[
 \|f\|_{L^p(\G)}^p =\sum_{e\in\E}\int_0^{\ell_e}|f_e(x)|^p\dd x,\quad\forall\ 1\leq p<\infty.
\]
For $L^p$ functions, we only care about their values almost everywhere on the edges.

\subsection{Sobolev functions, finite domains, and comparison}
The $H^1(0,\ell)$ setting on an open one-dimensional interval is standard. A function belongs to $H^1(0,\ell)$ if it is in $L^2$ and its distributional derivative is also an $L^2$ function. Without loss of generality, we always work with the absolutely continuous representative of such a function. For any $x,y\in(0,\ell)$, by the Cauchy-Schwarz inequality, we have
\begin{equation}\label{eq:edge-point-difference}
	|f(x)-f(y)|=\left|\int_y^x f'(s)\,\dd s\right|\leq |x-y|^{1/2}\left(\int_0^\ell |f'(s)|^2\,\dd s\right)^{1/2}.
\end{equation}
As $x$ and $y$ converge to the same endpoint, the right-hand side tends to zero. Therefore $f$ admits a finite limit at each endpoint, which we write as $f(0)$ and $f(\ell)$. Using these endpoint values, $f$ can be extended continuously to the closed interval $[0,\ell]$. Passing to the limit in \eqref{eq:edge-point-difference}, the same estimate holds for all $x,y\in[0,\ell]$.

To bound the pointwise value at $x$, fix $x\in[0,\ell]$. For any $y\in(0,\ell)$, by the estimate \eqref{eq:edge-point-difference}, and in view of $|x-y|\leq\ell$, we have
\[
|f(x)|^2\leq 2|f(y)|^2+2|f(x)-f(y)|^2\leq 2|f(y)|^2+2\ell\int_0^\ell |f'(s)|^2\,\dd s.
\]
Integrating in $y$ and dividing by $\ell$, we obtain
\begin{equation}\label{eq:edge-trace-bound}
	|f(x)|^2\leq \frac{2}{\ell}\int_0^\ell |f(s)|^2\,\dd s+2\ell\int_0^\ell |f'(s)|^2\,\dd s.
\end{equation}

We now give the relevant function spaces we shall use. A continuous function on $\G$ will be identified with its edgewise restrictions. For $v\in\V\cap e$, we write $f_e(v)$ for the endpoint value on $e$ at $v$. Thus
\[
C(\G)=\left\{f=(f_e)_{e\in\E}:\ f_e\in C([0,\ell_e]),\ \forall e\in\E,\ f_e(v)=f_{\tilde e}(v),\ \forall v\in\V,\ \forall e,\tilde e\ni v\right\}.
\]
The global and local Sobolev spaces are
\[
H^1(\G)=\left\{f\in C(\G):f_e\in H^1(0,\ell_e),\ \forall e\in\E,\ \sum_{e\in\E}\int_e\bigl(|f_e|^2+|f_e'|^2\bigr)\,\dd m<\infty\right\}
\]
and
\[
H^1_{\mathrm{loc}}(\G)=\left\{f\in C(\G): f_e\in H^1(0,\ell_e)\text{ for every }e\in\E\right\}.
\]
The compactly supported space is
\[
H^1_c(\G)=\left\{f\in H^1_{\mathrm{loc}}(\G):\operatorname{supp}f\text{ is compact}\right\}.
\]
We define the energy pairing as
\[
\en{f}{h}=\sum_{e\in\E}\int_e f_e'h_e'\,\dd m.
\]
In particular, the pairing is well-defined if both functions lie in $H^1(\G)$, or if one belongs to $H^1_c(\G)$ and the other to $H^1_{\mathrm{loc}}(\G)$.

\begin{definition}
	A connected open set $D\subset\G$ is an admissible finite domain if
	\[
	\overline D=\bigcup_{k=1}^{N} I_k,\qquad\partial_aD:=\overline D\setminus D,\qquad0<\#\partial_aD<\infty,\qquad\partial_aD\cap\V=\varnothing,
	\]
	where each $I_k$ is a closed segment of an original edge. We call $\partial_aD$ the artificial boundary.
\end{definition}

\begin{figure}[htbp]
	\centering
	\begin{tikzpicture}[x=1.2cm,y=0.9cm]
		\coordinate (a) at (-1.4,0);
		\coordinate (v) at (0,0);
		\coordinate (b) at (1.4,0);
		\coordinate (w) at (0,1.1);
		
		\draw[dashed] (-2.2,0) -- (a);
		\draw[dashed] (b) -- (2.2,0);
		\draw[thick] (a) -- (v) -- (b);
		\draw[thick] (v) -- (w);
		
		\draw[fill=white] (a) circle (2pt) node[below=3pt] {$a$};
		\draw[fill=white] (b) circle (2pt) node[below=3pt] {$b$};
		\fill (v) circle (1.6pt) node[below=3pt] {$v$};
		\fill (w) circle (1.6pt) node[above=3pt] {$w$};
	\end{tikzpicture}
	\caption{The solid segments make up $\overline D$, and the open circles indicate $\partial_aD=\{a,b\}$. This is an admissible finite domain. The original vertices $v$ and $w$ both belong to $D$, even though $w$ is of degree one.}
\end{figure}
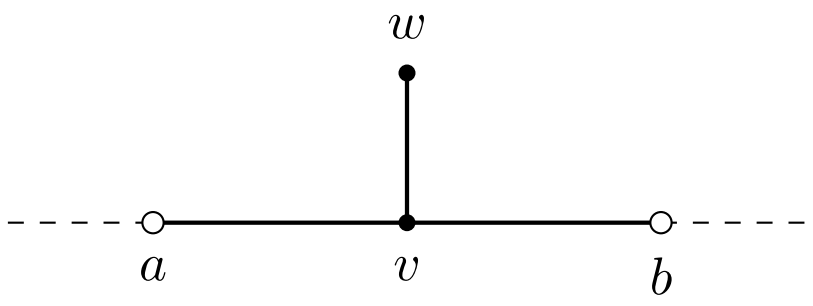

Any compact set $K\subset\G$ is contained in some admissible finite domain. To see this, noting that $K$ intersects only finitely many edges, we combine them into a finite connected subgraph $F$. At each vertex of $F$, we append a short initial segment of every incident edge not contained in $F$. The new outer endpoints constitute the artificial boundary, and deleting these points then  produces the desired domain. Moreover, by applying this construction repeatedly to successively larger finite subgraphs and the earlier closure, we obtain an exhaustion $D_n\Subset D_{n+1}$ satisfying $\bigcup_nD_n=\G$. Here, the notation $D_n\Subset D_{n+1}$ means that $\overline D_n$ is a compact subset of the open set $D_{n+1}$.

For an admissible finite domain $D$, we cut each original edge at the points of $\partial_aD$. Let $\mathcal S_D=\{I_1,\ldots,I_N\}$ be the collection of the closures of all connected components of $D\cap e^\circ$ as $e$ ranges over $\E$. It is obvious that the interiors of these selected segments are disjoint. For each $I_k=[a_k,b_k]$ taken in its edge coordinate, $H^1(I_k)$ denotes $H^1(a_k,b_k)$, and without loss of generality, we always use the absolutely continuous representative on $I_k$. We next define
\[
\begin{aligned}
 H^1(D)&=\left\{\varphi\in C(\overline D):
        \varphi|_{I_k}\in H^1(I_k)\ \text{for every }k\right\},\\
 H^1_0(D)&=\left\{\varphi\in H^1(D):\varphi|_{\partial_aD}=0\right\}.
\end{aligned}
\]
As $\varphi\in H^1_0(D)$ vanishes on the artificial boundary $\partial_aD$, its zero extension belongs to $H^1_c(\G)$. The weak derivative coincides with $\varphi'$ almost everywhere in $D$ and is zero outside $D$.

Set $L_D=m(D)$ as the total length of $D$, and let
\[
\mathfrak a_D(f,h)=\sum_{k=1}^N\int_{I_k} f'h'\,\dd m
\]
be the energy form restricted to $D$. 
\begin{lemma}\label{lem:finite-domain-estimates}
	Let $D$ be an admissible finite domain and put $L_D=m(D)$. For every $\varphi\in H^1_0(D)$, we have
	\begin{equation}\label{eq:finite-point-bound}
			|\varphi(x)|^2\leq L_D\,\mathfrak a_D(\varphi,\varphi),\quad\forall\ x\in\overline D,
	\end{equation}
	and
	\begin{equation}\label{eq:finite-poincare}
			\|\varphi\|_{L^2(D)}^2\leq L_D^2\,\mathfrak a_D(\varphi,\varphi).
	\end{equation}
\end{lemma}
\begin{proof}
	When $x\in\partial_aD$, the estimate \eqref{eq:finite-point-bound} holds because $\varphi(x)=0$. If instead $x\in D$, choose a simple path $\gamma\subset\overline D$ from some $b\in\partial_aD$ to $x$. Split $\gamma$ at each vertex along its path, and label the resulting sequence of points by
	\[
	x_0=b,\quad x_1,\ldots,x_{M-1},\quad x_M=x.
	\]
	Let $\gamma_j$ be the segment from $x_{j-1}$ to $x_j$, and set $L_j=m(\gamma_j)$. We parametrize $\gamma_j$ by arc length $s\in[0,L_j]$ from $x_{j-1}$ to $x_j$, and write $\varphi_j$ for the restriction of $\varphi$ in this coordinate. This parametrization follows the direction of traversal, which may coincide with or be opposite to the original edge coordinate. Then, we obtain
	\[
	\varphi(x_j)-\varphi(x_{j-1})=\varphi_j(L_j)-\varphi_j(0)=\int_0^{L_j}\varphi_j'(s)\,\dd s,\quad\forall\ j=1,\ldots,M.
	\]
	By continuity at each intermediate point $x_j$, it follows that $\varphi_j(L_j)=\varphi_{j+1}(0)$. Thus these intermediate values cancel when we sum the differences. Since $\varphi(b)=0$, we have
	\[
	\varphi(x)=\sum_{j=1}^M\bigl(\varphi(x_j)-\varphi(x_{j-1})\bigr)=\sum_{j=1}^M\int_0^{L_j}\varphi_j'(s)\,\dd s.
	\]
	By Cauchy-Schwarz inequality, we get
	\begin{align*}
		|\varphi(x)|&\leq \sum_{j=1}^M\int_0^{L_j}|\varphi_j'(s)|\,\dd s\\
		&\leq \sum_{j=1}^M L_j^{1/2}\left(\int_0^{L_j}|\varphi_j'(s)|^2\,\dd s\right)^{1/2}\\
		&\leq\left(\sum_{j=1}^M L_j\right)^{1/2}\left(\sum_{j=1}^M\int_0^{L_j}|\varphi_j'(s)|^2\,\dd s\right)^{1/2}.
	\end{align*}
	Since the path is simple, its segments have disjoint interiors. Hence, we deduce
	\[
	\sum_{j=1}^M L_j\leq L_D,\qquad\sum_{j=1}^M\int_0^{L_j}|\varphi_j'(s)|^2\,\dd s\leq\mathfrak a_D(\varphi,\varphi).
	\]
	Squaring implies \eqref{eq:finite-point-bound}. Integrating this estimate over $D$ yields
	\[
	\|\varphi\|_{L^2(D)}^2\leq L_D\,m(D)\,\mathfrak a_D(\varphi,\varphi)=L_D^2\,\mathfrak a_D(\varphi,\varphi),
	\]
	which proves \eqref{eq:finite-poincare}.
\end{proof}

By \eqref{eq:finite-point-bound}, if $\mathfrak a_D(\varphi,\varphi)=0$, then $\varphi(x)=0$ for every $x\in\overline D$. Thus $\mathfrak a_D$ is an inner product on $H^1_0(D)$, with norm
\[
\|\varphi\|_{\mathfrak a_D}:=\mathfrak a_D(\varphi,\varphi)^{1/2}.
\]
By the Poincar\'e estimate \eqref{eq:finite-poincare}, we obtain
\[
\|\varphi\|_{\mathfrak a_D}^2\leq \|\varphi\|_{H^1(D)}^2=\sum_{k=1}^N\|\varphi|_{I_k}\|_{H^1(I_k)}^2 \leq (1+L_D^2)\|\varphi\|_{\mathfrak a_D}^2.
\]
As a consequence, the energy norm $\|\cdot\|_{\mathfrak a_D}$ and the usual $H^1$ norm $\|\cdot\|_{H^1(D)}$ are equivalent on $H^1_0(D)$.

Next, we will explain that $H^1_0(D)$ is also a Hilbert space. In fact, if $\{\varphi_n\}$ is a Cauchy sequence with respect to the energy norm, then the norm equivalence implies that, for each $k$, the restrictions $\{\varphi_n|_{I_k}\}$ are also Cauchy in $H^1(I_k)$. Denote its limit by $g_k$. By \eqref{eq:edge-trace-bound}, we can also obtain the convergence of the endpoint values. Accordingly, the functions $g_k$ have the same values at the common endpoints and vanish on the boundary $\partial_aD$, so they together define a function $\varphi\in H^1_0(D)$. Since there are finitely many segments in $D$, by the convergence on each segment, we conclude 
\[
\|\varphi_n-\varphi\|_{\mathfrak a_D}^2 =\sum_{k=1}^N \int_{I_k}\bigl|(\varphi_n|_{I_k})'-g_k'\bigr|^2\,\dd m \longrightarrow 0.
\]
This shows that $H^1_0(D)$ is complete under the energy norm, and hence is a Hilbert space with inner product $\mathfrak a_D$.

 The positive part is given by 
\[
s_+=\max\{s,0\}.
\]
Next, we will provide the comparison principle under the energy form on the metric graph.
\begin{lemma}\label{lem:finite-comparison}
	Let $D$ be an admissible finite domain. Let $h,z\in H^1(D)$. If $h\leq z$ on $\partial_aD$ and
	\[
	\mathfrak a_D(h,\psi)\leq\mathfrak a_D(z,\psi)\qquad\text{for every }0\leq\psi\in H^1_0(D),
	\]
	then $h\leq z$ on $\overline D$.
\end{lemma}
\begin{proof}
	Firstly, we define $w=(h-z)_+$. Noting that $h\leq z$ on $\partial_aD$, we have $w=0$ on this boundary. Furthermore, since the positive part retains continuity and $H^1$ regularity on each segment, we know that $w\geq 0$ belongs to  $H^1_0(D)$ and can be used as a test function.
	
	On each segment, since $w'=(h'-z')\mathbf 1_{\{h>z\}}$ almost everywhere, we obtain
	\[
	0\leq \mathfrak a_D(w,w)=\int_{D\cap\{h>z\}}|h'-z'|^2\,\dd m=\mathfrak a_D(h-z,w)\leq 0.
	\]
	Together with the pointwise estimate \eqref{eq:finite-point-bound}, this implies $w(x)=0$ for all $x\in\overline D$. It then follows that $h\leq z$ on $\overline D$.
\end{proof}

For example, suppose that $h=0\leq z$ on $\partial_aD$ and that, for every nonnegative $\psi\in H^1_0(D)$,
\[
\mathfrak a_D(h,\psi)=\int_D f\psi\,\dd m\leq \mathfrak a_D(z,\psi).
\]
Then this lemma gives $h\leq z$ on $\overline D$. We shall use this form when comparing a Green potential to a supersolution.

\subsection{Vertex derivatives and the two supersolution classes}\label{subs:solutionclass}

In this subsection, we first introduce the outward normal derivative and Kirchhoff sum. For a function with one-sided first derivative traces, we adopt the following convention
\begin{equation}\label{eq:normal}
 \partial_{\nu_e}u(v)=
 \begin{cases}
 -u'_e(0),&v=i(e),\\
 u'_e(\ell_e),&v=j(e),
 \end{cases}
 \qquad
 \mathcal K(u)(v)=\sum_{e\ni v}\partial_{\nu_e}u(v).
\end{equation}
Here $\partial_{\nu_e}$ denotes the outward normal derivative relative to the edge interval $[0,\ell_e]$, and $\mathcal K(u)(v)$ is the Kirchhoff sum at vertex $v\in\V$.

To state \eqref {eq:problem} in its classical form, set
\begin{equation}\label{eq:workingspace}
	X_{\mathrm{cl}}(\G)
	=\left\{u\in C(\G):u_e\in C^2((0,\ell_e))\cap C^1([0,\ell_e]),\ u_e''\in L^\infty(0,\ell_e), \ \forall\ e\in\E\right\}.
\end{equation}

Fix $q>1$ and let $\sigma\geq0$ be continuous on each closed edge. We can now provide a definition of the classical supersolution.
\begin{definition}[Classical supersolution]\label{def:solution}
	A function $u\in X_{\mathrm{cl}}(\G)$ is a classical supersolution of \eqref{eq:problem} if $u\geq0$ and
	\[
	-u_e''\geq\sigma_e u_e^q\quad\text{on }(0,\ell_e),\qquad e\in\E,\qquad\mathcal K(u)(v)=0,\qquad v\in\V.
	\]
\end{definition}
At an original vertex of degree one, $\mathcal K(u)(v)=0$ reduces to the Neumann condition $\partial_{\nu_e}u(v)=0$. Let $u\in X_{\mathrm{cl}}(\G)$ and $\varphi\in H^1_{\mathrm{loc}}(\G)$. By integration by parts, we have
\[
 \int_0^{\ell_e}u'_e\varphi'_e\,\dd x=\int_0^{\ell_e}(-u''_e)\varphi_e\,\dd x+u'_e(\ell_e)\varphi(j(e))-u'_e(0)\varphi(i(e)).
\]
We perform the same computation on the retained segments of $D$ for $\varphi\in H^1(D)$. At each original vertex $v\in D$, the endpoint terms carry the common value $\varphi(v)$. Summing over all segments yields
\begin{equation}\label{eq:graph-integration-by-parts}
 \mathfrak a_D(u,\varphi)
 =\int_D(-u'')\varphi\,\dd m
  +\sum_{v\in\V\cap D}\mathcal K(u)(v)\varphi(v)
  +\sum_{b\in\partial_aD}\partial_{\nu_D}u(b)\varphi(b),
\end{equation}
where $\partial_{\nu_D}u(b)$ is the sum of the outward normal derivatives at $b$ over the retained segments incident to it. The formula also holds for functions $u$ that are $W^{2,1}$ on each retained segment of $D$.

Next, we will introduce the definition of weak supersolution. 
\begin{definition}[Weak supersolution]\label{def:weak}
	A function $u\in H^1_{\mathrm{loc}}(\G)$ is a weak supersolution of \eqref{eq:problem} if $u\geq0$ and for every nonnegative $\varphi\in H^1_c(\G)$
	\begin{equation}\label{eq:weak}
		\mathfrak a(u,\varphi)\geq \int_\G \sigma u^q\varphi\,\dd m.
	\end{equation}
\end{definition}
For the test function $\varphi$, since its support meets only finitely many edges, both sides of \eqref{eq:weak} are finite. Moreover, if $u$ is a classical supersolution of \eqref{eq:problem}, we claim that it is also a weak supersolution. Indeed, we take a nonnegative test $\varphi\in H^1_c(\G)$, and choose an admissible finite domain $D$ containing its support. Thus, $\varphi=0$ on $\partial_aD$ and $\mathcal K(u)=0$ at the original vertices. It then follows from \eqref{eq:graph-integration-by-parts} that
\[
\mathfrak a(u,\varphi)=\int_D(-u'')\varphi\,\dd m\geq\int_\G\sigma u^q\varphi\,\dd m.
\]
Since $X_{\mathrm{cl}}(\G)\subset H^1_{\mathrm{loc}}(\G)$, we confirm this assertion. The weak formulation also allows a nonnegative Kirchhoff sum at each vertex. Indeed, take a nonnegative $u\in X_{\mathrm{cl}}(\G)$ so that $-u_e''\geq\sigma_eu_e^q$ and $\mathcal K(u)(v)\geq0$ at every vertex. Then $u$ satisfies \eqref{eq:weak}, since both the edge and vertex terms in \eqref{eq:graph-integration-by-parts} carry the correct sign.

The following lemma establishes a result on the strict positivity of weak supersolutions.
\begin{lemma}\label{lem:positive}
If $\sigma\geq0$, and $u$ is a nonnegative weak supersolution of \eqref{eq:problem}, then it is either strictly positive at every point of $\G$ or identically zero.
\end{lemma}
\begin{proof}
	If $u$ is a nonnegative weak supersolution of \eqref{eq:problem}, on an edge $e$, we fix $0<x<y<\ell_e$. On that interval $I=(x,y)$, we next let $h$ be the chord interpolating the endpoint values of $u_e$, namely
	\[
	h(s)=\frac{y-s}{y-x}u_e(x)+\frac{s-x}{y-x}u_e(y),\quad\forall\ x\leq s\leq y.
	\]
	For every nonnegative $\psi\in H^1_0(I)$, in view of $\psi(x)=\psi(y)$, we have
	\[
	\mathfrak a_I(h,\psi)
	=h'\int_x^y\psi'(s)ds=h'\bigl(\psi(y)-\psi(x)\bigr)=0\leq\mathfrak a_I(u,\psi).
	\]
	Here, the last inequality follows from \eqref{eq:weak} with the zero extension of $\psi$. Since $h(x)=u(x)$ and $h(y)=u(y)$, by Lemma~\ref{lem:finite-comparison}, we have $h\leq u_e$ on $[x,y]$, which proves concavity of $u$ on the open edge.
	
	Now suppose $u_e(x_0)=0$ at an interior point of some edge $e$, and take any $x<x_0<y$ within the open edge. Then
	\[
	0=u_e(x_0)\geq h(x_0)=\frac{y-x_0}{y-x}u_e(x)+\frac{x_0-x}{y-x}u_e(y)\geq0.
	\]
	Since both coefficients are positive, $u_e(x)=u_e(y)=0$. Hence, by varying $x,y\in[0,\ell_e]$, we deduce that $u_e\equiv0$ on the entire edge, including its endpoints.
	
	On the other hand, we next suppose that $u(v)=0$ at vertex $v\in \mathcal V$. For each $e\ni v$, we choose $0<a_e<\ell_e$ and let $b_e$ be the point at distance $a_e$ from $v$ along the incident edge $e$. In the original edge coordinate, $b_e$ has coordinate $a_e$ if $v=i(e)$ and $\ell_e-a_e$ if $v=j(e)$. We then construct a hat function $\psi$. Specifically, set $\psi=0$ on edges not incident to $v$, and for every edge $e\ni v$, define
	\[
	\psi_e(x)=
	\begin{cases}
		(1-x/a_e)_+, & v=i(e),\\[2pt]
		\bigl(1-(\ell_e-x)/a_e\bigr)_+, & v=j(e).
	\end{cases}
	\]
	The function $\psi$ is continuous, equals one at $v$, and vanishes at every other vertex. Since $v$ has finite degree, $\psi\in H^1_c(\G)$. On each incident edge $e\ni v$, we have
	\[
	\int_0^{\ell_e}u_e'(x)\psi_e'(x)\,\dd x
	=
	\begin{cases}
		-\dfrac{1}{a_e}\displaystyle\int_0^{a_e}u_e'(x)\,\dd x,
		& v=i(e),\\[8pt]
		\dfrac{1}{a_e}\displaystyle\int_{\ell_e-a_e}^{\ell_e}
		u_e'(x)\,\dd x,
		& v=j(e)
	\end{cases}
	=\frac{u(v)-u(b_e)}{a_e}.
	\]
	Using $\psi$ in \eqref{eq:weak}, we obtain
	\[
	0\leq \int_\G \sigma u^q\psi\,\dd m\leq \mathfrak a(u,\psi)=-\sum_{e\ni v}\frac{u(b_e)}{a_e}\leq0.
	\]
	Hence $u(b_e)=0$ for every $e\ni v$. Each $b_e$ is an interior point of its edge, so the preceding argument verifies that $u$ vanishes identically on every edge incident to $v$. Finally, by connectivity, $u\equiv0$ on $\G$. We therefore find that $u$ is strictly positive at every point of $\G$, or else it vanishes everywhere.
\end{proof}

\subsection{Adapted lengths, completeness, and cut balls}\label{subs:adapted}
If the potential $\sigma$ has no positive lower bound, we introduce the adapted distance. For Theorem~\ref{thm:adapted}, assume $\sigma>0$ and choose, on each edge, a continuous function $0<k_e\in C([0,\ell_e])$ such that
\[
k_e^2\leq\sigma_e.
\]
The values of $k_e$ at a common vertex can differ across adjacent edges. For each $e\in\E$, define the adapted coordinate  via
\[
 s_e(x)=\int_0^x k_e(t)\,\dd t.
\]
The adapted length of edge $e$ is then $L_e^\rho=s_e(\ell_e)$. For a path $\gamma$ connecting two points $p$ and $q$ (for $p\ne q$, subdivide the edges at $p$ and $q$ if necessary), composed of segments from $a_j$ to $b_j$ lying on edges $e_j$, we set the adapted distance
\[
 d_\rho(p,q)=\inf_{\gamma:p\leadsto q} L_\rho(\gamma),
\]
with
$$L_\rho(\gamma)=\sum_j\bigl|s_{e_j}(b_j)-s_{e_j}(a_j)\bigr|.$$
This length function is additive under subdivision of an edge segment. It is easy to check that $d_\rho$ is a metric. In the coordinates $s_e$, this is the path metric with edge lengths $L_e^\rho$, which induces the graph topology. However, the energy and the measure $m$ refer to the physical coordinate $x$ throughout this paper.

Fix $o\in\V$ and write $d_o(z)=d_\rho(o,z)$. For $r>0$, we let
\[
 B_r=\{d_o<r\},\qquad \overline B_r=\{d_o\leq r\},\qquad \dd\nu=\sigma\,\dd m,\qquad V_\nu(r)=\nu(B_r).
\]
In our work, the adapted distance is required to satisfy
\begin{equation}\label{eq:finite-balls}
 \text{every closed finite-radius $d_\rho$-ball meets finitely many edges.}
\end{equation}
With this assumption in place, it follows that
\[
 V_\nu(r)\leq\sum_{e\cap\overline B_r\ne\varnothing}\int_e\sigma\,\dd m
  <\infty.
\]

For the canonical choice $k_e=\sqrt{\sigma_e}$, denote this distance by $d_\sigma$. Every allowed $k$ satisfies
\begin{equation}\label{eq:canonical-balls}
 k\leq\sqrt{\sigma}
 \quad\Longrightarrow\quad d_\rho\leq d_\sigma
 \quad\Longrightarrow\quad
 \overline B_{d_\sigma}(o,r)\subseteq\overline B_\rho(o,r).
\end{equation}
Consequently, there is an allowed density satisfying \eqref{eq:finite-balls} if and only if the canonical density does. For example, if $\sigma_e(x)\ge c>0$ uniformly over all edges, one may take $k_e\equiv\sqrt c$. Then $d_\rho=\sqrt c\,d$, and $\overline B_\rho(o,r)=\overline B_d(o,r/\sqrt c)$, so the adapted balls can be described directly in terms of natural balls. On the other hand, if $\overline B_{d_\sigma}(o,r)$ contains infinitely many edges for some finite $r$, then by \eqref{eq:canonical-balls} the ball $\overline B_\rho(o,r)$ also meets infinitely many edges for every admissible choice of $k$.

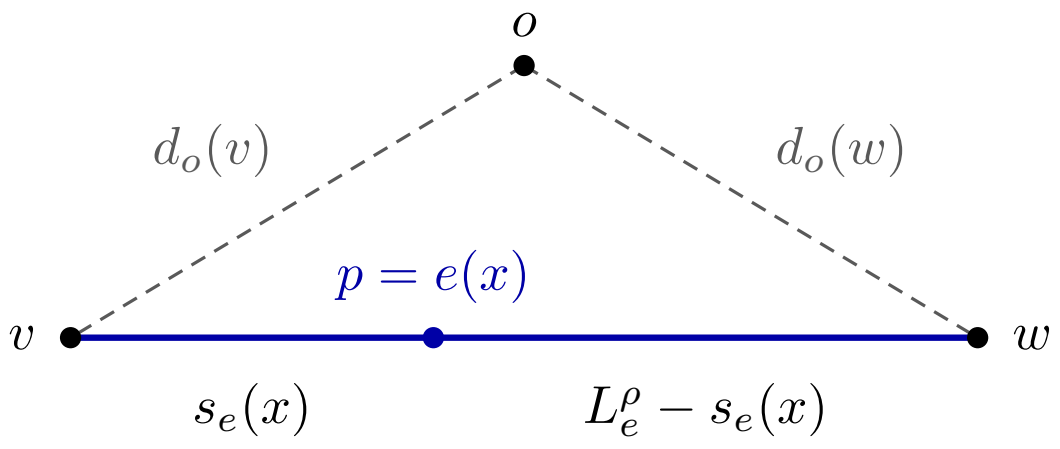
\begin{figure}[htbp]
\centering
\begin{tikzpicture}[x=1cm,y=1cm]
 \coordinate (o) at (3,1.8);
 \coordinate (v) at (0,0);
 \coordinate (w) at (6,0);
 \coordinate (p) at (2.4,0);
 \draw[black!65,densely dashed,semithick]
  (o) -- node[midway,above left=1pt] {$d_o(v)$} (v)
  (o) -- node[midway,above right=1pt] {$d_o(w)$} (w);
 \draw[blue!65!black,very thick] (v) -- (w);
 \path (v) -- node[midway,below=5pt] {$s_e(x)$} (p)
           -- node[midway,below=5pt] {$L_e^\rho-s_e(x)$} (w);
 \fill (o) circle (2pt) node[above=2pt] {$o$};
 \fill (v) circle (2pt) node[left=3pt] {$v$};
 \fill (w) circle (2pt) node[right=3pt] {$w$};
 \fill[blue!65!black] (p) circle (2pt) node[above=3pt] {$p=e(x)$};
\end{tikzpicture}
\caption{The dashed connections indicate the distances from the root $o$ to the endpoints of $e$. The labels below $e$ are the adapted lengths along the edge from those endpoints to $p$.}
\label{fig:adapted-edge-distance}
\end{figure}

The two endpoint branches of the natural distance and the corner where they meet are described in \cite[Section~3 and Figure~1]{LLZ19}. The same distance formula in intrinsic arc length appears in
\cite[proof of Proposition~2.21]{HaeselerThesis}. In the adapted coordinate $s_e$, for $v=i(e)$ and $w=j(e)$ we have
\begin{equation}\label{eq:adapted-distance-formula}
 d_o(e(x))=\min\{d_o(v)+s_e(x),\,d_o(w)+L_e^\rho-s_e(x)\}.
\end{equation}
Figure~\ref{fig:adapted-edge-distance} shows the two routes in the formula.

Indeed, let $p=e(x)$ with $0<x<\ell_e$, and write
\[
\lambda_v=s_e(x),\qquad \lambda_w=L_e^\rho-s_e(x)
\]
for the lengths of the segments of $e$ from $v$ and $w$ to $p$, respectively. Consider any path $\gamma$ from $o$ to $p$. Since $o$ is a vertex, $\gamma$ must pass through at least one of the endpoints of $e$. Let $u\in\{v,w\}$ be the last endpoint that $\gamma$ visits. We split $\gamma$ at this point into two parts $\gamma_1$ and $\gamma_2$. The first joins $o$ to $u$, while the second stays on $e$ and has length at least $\lambda_u$. Therefore, we have
\[
 L_\rho(\gamma)=L_\rho(\gamma_1)+L_\rho(\gamma_2)\geq d_o(u)+\lambda_u\geq\min\{d_o(v)+\lambda_v,\,d_o(w)+\lambda_w\}.
\]
Taking the infimum over all such paths, we obtain the lower bound in \eqref{eq:adapted-distance-formula}. For the reverse inequality, we can reach $p$ from either endpoint $u$ along the corresponding segment of $e$. Hence $d_\rho(u,p)\leq\lambda_u$, and the triangle inequality implies
\[
d_o(p)\leq d_o(u)+d_\rho(u,p)\leq d_o(u)+\lambda_u.
\]
Taking the minimum over $u\in\{v,w\}$ proves the upper bound. Moreover, this formula also holds at the endpoints. In fact, since
\[
 |d_o(v)-d_o(w)|\leq d_\rho(v,w)\leq L_e^\rho,
\]
we have
\[
 \min\{d_o(v),\,d_o(w)+L_e^\rho\}=d_o(v),\ \text{ at } x=0,\quad\min\{d_o(v)+L_e^\rho,\,d_o(w)\}=d_o(w),\ \text{ at }x=\ell_e.
\]

In the coordinate $s=s_e(x)$, write $h_e(s)=d_o(e(x))$. By \eqref{eq:adapted-distance-formula},
\[
h_e(s)=\min\{d_o(v)+s,\,d_o(w)+L_e^\rho-s\}.
\]
The two linear functions have slopes $1$ and $-1$, respectively. They agree at the unique point $s_e^*$ satisfying
\[
d_o(v)+s_e^*=d_o(w)+L_e^\rho-s_e^*,
\]
that is,
\[
s_e^*=\frac{d_o(w)+L_e^\rho-d_o(v)}{2}
\in[0,L_e^\rho].
\]
If $0<s_e^*<L_e^\rho$, $h_e$ thus has slope $1$ for $s<s_e^*$ and slope $-1$ for $s>s_e^*$. In particular, $s_e^*$ is the only possible point of nondifferentiability in the interior of the edge. Since $s_e'(x)=k_e(x)$, the chain rule implies
\begin{equation}\label{eq:distance-gradient}
	|(d_\rho(o,\cdot))'_e|\leq k_e
	\quad\text{almost everywhere in the physical coordinate.}
\end{equation}
Define the distance at the meeting point by
\[
 M_e:=h_e(s_e^*)=\max_{z\in e}d_o(z)=\frac{d_o(v)+d_o(w)+L_e^\rho}{2}.
\]
At the radius $r=M_e$, both sides of an interior meeting point lie locally in $B_r$. If $s_e^*$ is an endpoint, $M_e$ is a vertex distance. Define the exceptional set of radii by
\begin{equation}\label{eq:excr}
	 \mathcal R_{\mathrm{exc}}:=\{d_o(v):v\in\V\}\cup\{M_e:e\in\E,\ 0<s_e^*<L_e^\rho\}.
\end{equation}
This set is countable. We call $r>0$ a \emph{regular radius} if $r\notin\mathcal R_{\mathrm{exc}}$.

On a locally finite metric graph, the path metric is complete if and only if it is proper. In this case, any two points can be joined by a minimizing path, see \cite[Section~6.4.5 and Theorem~6.38]{KN}. For a criterion for completeness in terms of the lengths of infinite rays, see \cite[Proposition~1.17]{HaeselerThesis}. We prove these facts directly in the adapted coordinates and describe how the boundary of a ball of regular radius meets each edge.

\begin{lemma}\label{lem:proper}
The following three conditions are equivalent.
\begin{enumerate}[label=\textup{(\roman*)}]
\item $(\G,d_\rho)$ is complete.
\item $d_\rho$ is proper, that is, every closed ball of finite radius is compact.
\item Every closed ball of finite radius meets only finitely many edges, as in \eqref{eq:finite-balls}.
\end{enumerate}
If any of these conditions holds, then any two points of $\G$ can be joined by a minimizing path. Moreover, for every $r>0$, the ball $B_r$ is path connected and $\operatorname{cl} B_r=\overline B_r$. For each regular $r$, the ball $B_r$ is an admissible finite domain and $\partial_a B_r=\{d_o=r\}$. Near each cut point, the edge lies inside $B_r$ on one side and outside $B_r$ on the other. The same edge may have two distinct cut points.
\end{lemma}

\begin{proof}
\emph{Equivalence of (i)-(iii).}

We first show that, for any closed ball $C$,
\[
C\text{ is compact}\quad\Longleftrightarrow\quad C\text{ meets only finitely many edges}.
\]
Indeed, by local finiteness, every point of $C$ has a neighborhood that meets only finitely many edges. If $C$ is compact, finitely many of these neighborhoods cover $C$. Conversely, if $C$ meets only finitely many edges, then $C$ is a closed subset of a finite union of compact edges and is therefore compact. This proves (ii)$\Leftrightarrow$(iii). Since every proper metric space is
complete, (ii) implies (i).

To prove (i)$\Rightarrow$(iii), suppose that (iii) fails. Since
\[
 \overline B_\rho(p,r)\subseteq \overline B_{r+d_o(p)},
\]
we can choose $R>0$ such that $\overline B_R$ meets infinitely many edges. By \eqref{eq:adapted-distance-formula}, if an edge $e=[v,w]$ meets $\overline B_R$, then
\[
 \min\{d_o(v),d_o(w)\}\leq R.
\]
Since each vertex has finite degree, the set $\{v\in\V:d_o(v)\leq R\}$ is infinite. For each vertex in this set other than $o$, choose a path from $o$ to that vertex of adapted length less than $R+1$. By removing any cycles, we may assume that all these paths are simple.

Since only finitely many edges meet at $o$, infinitely many of the chosen paths start with the same edge $e_0=[o,v_1]$. Among these paths, at most one ends at $v_1$, as we chose only one path to each vertex. The remaining paths leave $v_1$ along one of finitely many edges. Thus infinitely many of them also share a second edge $e_1=[v_1,v_2]$. We repeat this argument at each successive vertex. At every step, infinitely many of the chosen paths share all the edges that we have selected so far. In this way, we construct an infinite path $v_0=o,e_0,v_1,e_1,\ldots$. Every finite initial segment of this path is part of a simple path. Hence no vertex occurs twice, and the path is a simple ray.

For each $N\geq1$, choose one of the paths $\gamma_N$ that starts with the first $N$ edges of the ray. Then
\[
 S_N:=\sum_{j=0}^{N-1}L_{e_j}^\rho\leq L_\rho(\gamma_N)<R+1.
\]
It follows that the ray has finite adapted length
\[
S:=\sum_{j=0}^\infty L_{e_j}^\rho=\lim_{N\to\infty}S_N\leq R+1.
\]
The length of the ray beyond $v_n$ is $S-S_n$. In particular, for any $m>n$,
\[
d_\rho(v_n,v_m)\leq\sum_{j=n}^{m-1}L_{e_j}^\rho=S_m-S_n\leq S-S_n.
\]
As $S_n\to S$, the sequence $\{v_n\}$ is Cauchy. By (i), it converges to some $p\in\G$. However, every neighborhood of $p$ must then contain infinitely many distinct vertices $v_n$, whereas
by local finiteness, $p$ has a neighborhood containing only finitely many vertices. This is a contradiction.

\smallskip
\emph{Minimizing paths and the closure of a ball.}
Assume (iii) and fix two distinct points $p,q\in\G$. Put $\delta=d_\rho(p,q)$. Every path $\gamma$ from $p$ to $q$ of adapted length less than $\delta+1$ lies entirely in $\overline B_\rho(p,\delta+1)$. By (iii), this ball meets only finitely many edges. If $p$ or $q$ lies in the interior of an edge, we subdivide that edge at the corresponding point. 

Choose a sequence of paths $\{\gamma_n\}$ from $p$ to $q$ such that
\[
L_\rho(\gamma_n)<\delta+1,\qquad L_\rho(\gamma_n)\longrightarrow\delta.
\]
Removing cycles from each $\gamma_n$ can only decrease its length, which remains at least $\delta$. We may therefore assume that each $\gamma_n$ is simple. Since the ball meets only finitely many edges, there are only finitely many possible sequences of edges for these simple paths. Consequently, one of them has length $\delta$, and hence
\[
d_\rho(p,q)=\min_{\gamma:p\leadsto q}L_\rho(\gamma).
\]

Now fix $z\in\overline B_r$ and let $\gamma:[0,d_o(z)]\to\G$ be a minimizing path from $o$ to $z$,
parametrized by adapted arc length. For every $0\leq t\leq d_o(z)$, we have
\[
d_o(\gamma(t))
\leq L_\rho\bigl(\gamma|_{[0,t]}\bigr)=t.
\]
If $d_o(z)<r$, then
\[
d_o(\gamma(t))\leq t\leq d_o(z)<r
\]
along the whole path. Thus we can join every point of $B_r$ to $o$ by a path in $B_r$, so $B_r$ is path connected.

If $d_o(z)=r$, then $\gamma(t)\in B_r$ for every $0\leq t<r$. Moreover,
\[
d_\rho(\gamma(t),z)\leq L_\rho\bigl(\gamma|_{[t,r]}\bigr)=r-t\longrightarrow0\qquad\text{as }t\uparrow r.
\]
Thus we can approach every point $z$ with $d_o(z)=r$ from within $B_r$. Since $d_o$ is continuous, we conclude that
\[
\operatorname{cl}_{\G}(B_r)=\{z\in\G:d_o(z)\leq r\}=\overline B_r.
\]

\smallskip
\emph{Regular cut balls.}
Let $r$ be a regular radius. To locate the cut points on an edge $e=[v,w]$, we write $s=s_e(x)$ and use \eqref{eq:adapted-distance-formula} to obtain
\[
e(x)\in B_r\quad\Longleftrightarrow\quad d_o(v)+s<r\ \text{or}\ d_o(w)+L_e^\rho-s<r.
\]
In other words, if we put
\[
a=r-d_o(v),\qquad b=L_e^\rho+d_o(w)-r,
\]
then
\[
e(x)\in B_r\quad\Longleftrightarrow\quad s<a\ \text{or}\ s>b,\qquad 0\leq s\leq L_e^\rho.
\]
If $r>M_e$, the whole edge lies in $B_r$. If $r<M_e$, then $a<b$. In this case, $s=a$ is a cut point whenever $a\in(0,L_e^\rho)$, and $s=b$ is a cut point whenever $b\in(0,L_e^\rho)$. Near each cut point, the edge lies inside $B_r$ on one side and outside $B_r$ on the other. If both $a$ and $b$ belong to $(0,L_e^\rho)$, the edge has two distinct cut points.

Since $\overline B_r$ meets only finitely many edges, the above description shows that $\overline B_r$ consists of finitely many closed edge segments and that $\partial B_r$ contains only finitely many cut points. By the regularity of $r$, all these points lie in edge interiors. Finally, $B_r$ is a nonempty proper open subset of the connected graph $\G$, so its boundary is nonempty. Thus $B_r$ is an admissible finite domain.
\end{proof}

Under \eqref{eq:finite-balls}, we can choose a sequence of regular radii $r_n$ with $r_n<r_{n+1}$ and $r_n\to\infty$. By Lemma~\ref{lem:proper},
\[
B_{r_n}\Subset B_{r_{n+1}},\qquad\bigcup_{n=1}^\infty B_{r_n}=\G.
\]

Liu-Lin-Zhang assume that every ball of finite radius in the natural metric meets only finitely many edges. They also assume that the physical edge lengths are uniformly bounded above and away from zero, see \cite[conditions~(3.1)(iv) and~(vi)]{LLZ19}. Here we impose the finite-edge condition \eqref{eq:finite-balls} on balls in the adapted metric $d_\rho$. In the proof of \cite[Proposition~4.1(ii)]{LLZ19}, the authors use the lower bound on the edge lengths to estimate the second derivatives of the smoothed distance function. For our energy estimates, we only
need to control the first derivatives of the cutoff functions. We use \eqref{eq:distance-gradient} for this purpose and \eqref{eq:finite-balls} to ensure that their supports meet only finitely many edges.

In the natural metric $d$, a uniform lower bound $\ell_*=\inf_e\ell_e>0$ already ensures that every ball of finite radius meets only finitely many edges. Indeed, for each vertex $v$ with $d(o,v)\leq R$, choose a simple path $\gamma$ from $o$ to $v$ of physical length less than $R+1$. If $N(\gamma)$ denotes the number of edges in $\gamma$, then
\[
 N(\gamma)\ell_*\leq\sum_{e\in\gamma}\ell_e=\operatorname{length}(\gamma)<R+1.
\]
Thus every such vertex can be reached from $o$ in fewer than $(R+1)/\ell_*$ edges. At each vertex we have only finitely many choices for the next edge, so $\overline B_d(o,R)$ contains only finitely many vertices. Moreover, by \eqref{eq:adapted-distance-formula} with $k_e\equiv1$, every edge that meets $\overline B_d(o,R)$ has at least one endpoint in the ball. Since each vertex has finite degree, only finitely many edges meet $\overline B_d(o,R)$. A closed ball about any other center is contained in a larger closed ball about $o$ by the triangle inequality. A uniform lower bound on the edge lengths is, however, unnecessary. Consider a ray with successive edge lengths
\[
\ell_{e_n}=\frac{1}{n+1},\qquad n\geq0,
\]
and take $\sigma=k=1$, so that $d_\rho=d$ and $\nu=m$. Although $\ell_{e_n}\to0$, the distance from the initial vertex to the $n$th vertex tends to infinity. Hence every ball of finite radius meets only finitely many edges.

Replacing $\ell_e$ by $L_e^\rho$ in the preceding argument, we see that
\[
\inf_{e\in\E}L_e^\rho>0
\]
is sufficient for \eqref{eq:finite-balls}. In particular, if $k_e\geq c>0$ on every edge and $\ell_*>0$, then
\[
L_e^\rho=\int_0^{\ell_e}k_e(x)\,dx \geq c\ell_e\geq c\ell_*>0.
\]
As the next example shows, \eqref{eq:finite-balls} may fail even when every edge has physical length one.

\begin{remark}\label{rem:adapted}
Consider a ray with vertices $v_0,v_1,\ldots$ and edges $e_n=[v_n,v_{n+1}]$ of length one. On each edge $e_n$, let $t\in[0,1]$ denote the physical distance from $v_n$. Then the
point $e_n(t)$ lies at distance $x=n+t$ from $v_0$ in the natural metric. Set
\[
 k_{*,e_n}(t)=(\log 2)\,2^{-(n+t)},\qquad\sigma_{e_n}(t)=k_{*,e_n}(t)^2.
\]
With $k=k_*$, the adapted coordinate on $e_n$ is
\[
s_{e_n}(t)=\int_0^t k_{*,e_n}(r)\,\dd r=2^{-n}(1-2^{-t}).
\]
In particular, the adapted length of $e_n$ is
\[
L_{e_n}^\rho=s_{e_n}(1)=2^{-(n+1)}.
\]
Write $S(z)=d_\rho(v_0,z)$ for the adapted distance from $v_0$ to $z$ along the ray. For $z=e_n(t)$, we have
\[
 S(e_n(t))=\sum_{j=0}^{n-1}L_{e_j}^\rho+s_{e_n}(t)=1-2^{-(n+t)}.
\]
Thus, in terms of the physical distance $x$ from $v_0$,
\[
S(z)=1-2^{-x},\qquad 0\leq x<\infty.
\]
As $x$ increases from $0$ to infinity, $S(z)$ increases strictly from $0$ to $1$ without reaching $1$. Hence $S$ maps $\G$ bijectively onto $[0,1)$. For any two points $p,q\in\G$, suppose that $p$ lies between $v_0$ and $q$. Every path from $p$ to $q$ must traverse the segment of the ray between them. The adapted length of this segment is $S(q)-S(p)$. It follows that $d_\rho(p,q)=|S(q)-S(p)|$. Thus $S$ is an isometry from $(\G,d_\rho)$ onto $[0,1)$ with the usual Euclidean metric. In particular,
\[
d_\rho(v_0,v_n)=1-2^{-n}\longrightarrow1,
\]
and $\{v_n\}$ is a Cauchy sequence with no limit in $\G$, as shown in Figure~\ref{fig:adapted-ray}.

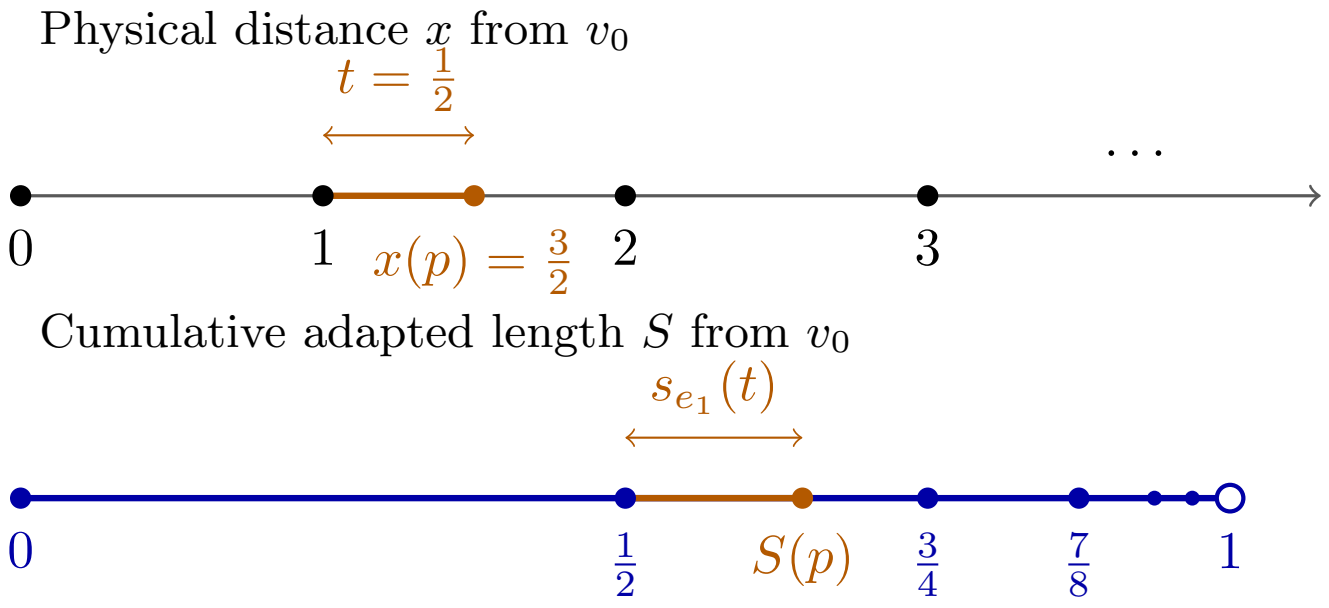
\begin{figure}[htbp]
  \centering
  \begin{tikzpicture}[x=1cm,y=1cm,local length/.style={orange!70!black}]
    \pgfmathsetmacro{\adaptedpoint}{8*(1-1/(2*sqrt(2)))}
    \node[anchor=west] at (0,3.08) {\small Physical distance $x$ from $v_0$};
    \draw[black!65,semithick,->] (0,2) -- (8.6,2);
    \draw[local length,very thick] (2,2) -- (3,2);
    \draw[local length,<->] (2,2.40) --
      node[above=1pt] {$t=\tfrac12$} (3,2.40);
    \foreach \i in {0,1,2,3} {
      \fill ({2*\i},2) circle (2pt) node[below=3pt] {$\i$};
    }
    \fill[local length] (3,2) circle (2pt) node[below=3pt] {$x(p)=\tfrac32$};
    \node[above=2pt] at (7.4,2) {$\cdots$};

    \node[anchor=west] at (0,1.08) {\small Cumulative adapted length $S$ from $v_0$};
    \draw[blue!65!black,very thick] (0,0) -- (8,0);
    \draw[local length,very thick] (4,0) -- (\adaptedpoint,0);
    \draw[local length,<->] (4,0.40) --
      node[above=1pt] {$s_{e_1}(t)$} (\adaptedpoint,0.40);
    \foreach \tickpos/\ticklabel in {0/0,4/{\frac12},6/{\frac34},7/{\frac78}} {
      \fill[blue!65!black] (\tickpos,0) circle (2pt)
        node[below=3pt] {$\ticklabel$};
    }
    \fill[local length] (\adaptedpoint,0) circle (2pt) node[below=3pt] {$S(p)$};
    \foreach \tickpos in {7.5,7.75} {
      \fill[blue!65!black] (\tickpos,0) circle (1.4pt);
    }
    \draw[blue!65!black,fill=white,thick] (8,0) circle (2.5pt)
      node[below=3pt] {$1$};
  \end{tikzpicture}
  \caption{Both axes show the same point $p=e_1(t)$ with $t=\tfrac12$. The highlighted segment from $v_1$ to $p$ has physical length $t$ and adapted length $s_{e_1}(t)$. Since the lower axis measures adapted distance from $v_0$, the coordinate of $p$ is $S(p)=S(v_1)+s_{e_1}(t)$. The open circle at $S=1$ marks the endpoint that does not belong to the ray.}
  \label{fig:adapted-ray}
\end{figure}

Recall that $k_*=\sqrt{\sigma}$, so the metric considered above is precisely $d_\sigma$. Now let $k$ be any allowed density and let $d_\rho$ denote the corresponding adapted metric. Since
$k\leq k_*$, we have, for every $z\in\G$,
\[
d_\rho(v_0,z)\leq d_\sigma(v_0,z)=S(z)<1.
\]
Consequently, $B_\rho(v_0,1)=\G$. This ball meets infinitely many edges. Hence no allowed choice of $k$ satisfies \eqref{eq:finite-balls}, even though all the physical edge lengths are equal to one.
\end{remark}

\subsection{Finite Green kernels and continuous-density potentials}\label{subs:green}

Let $D$ be an admissible finite domain. We use the pointwise estimate in Lemma~\ref{lem:finite-domain-estimates} to construct the Green function for a unit point source and the integral estimate to solve the Dirichlet problem for a source distributed along the
edges.

Fix $x\in D$. By \eqref{eq:finite-point-bound},
\[
 |\varphi(x)|\leq \sqrt{L_D}\,\|\varphi\|_{\mathfrak a_D}, \quad\forall\ \varphi\in H^1_0(D).
\]
Thus the map $\varphi\mapsto\varphi(x)$ defines a bounded linear functional on the Hilbert space $(H^1_0(D),\mathfrak a_D)$. By the Riesz representation theorem, there is a unique $g_D^x\in H^1_0(D)$ such that
\begin{equation}\label{eq:finite-green}
	\mathfrak a_D(g_D^x,\varphi)=\varphi(x), \quad\forall\ \varphi\in H^1_0(D).
\end{equation}
We write $g_D(x,y)=g_D^x(y)$ for the value at $y$ due to a unit source at $x$. For a vertex pole $o\in \V\cap D$, put $g_D=g_D(o,\cdot)$. By zero extension, the same identity reads
\begin{equation*}
 \en{g_D}\varphi=\varphi(o), \quad\forall\ \varphi\in H^1_0(D).
\end{equation*}

Write $\mathcal S_D=\{I_1,\ldots,I_N\}$ for the retained segments of $D$. For $x\in D$, define the segment family
\[
 \mathcal S_D(x)=
 \begin{cases}
  \mathcal S_D, & x\in\V\cap D,\\[2pt]
  (\mathcal S_D\setminus\{I_k\})\cup\{[a_k,x],[x,b_k]\},
     & x\in I_k^\circ,\quad I_k=[a_k,b_k].
 \end{cases}
\]
The endpoints of these segments that lie in $D$ form the set
\[
 \V_D(x)=(\V\cap D)\cup\{x\}.
\]
The remaining endpoints are the cuts in $\partial_aD$.

\begin{lemma}\label{lem:finite-green-properties}
Let $D$ be an admissible finite domain.
\begin{enumerate}[label=\textup{(\arabic*)},ref=\textup{(\arabic*)}]
\item\label{it:green-evaluation}
The kernel $g_D$ is symmetric and jointly continuous on $D\times D$. For every $x\in D$, $g_D(x,x)>0$ and
\begin{equation}\label{eq:evaluation-norm}
 \sup_{\varphi\in H^1_0(D),\mathfrak a_D(\varphi,\varphi)\leq1} |\varphi(x)|=\sqrt{g_D(x,x)}.
\end{equation}
\item\label{it:green-flux}
For each $x\in D$, the function $g_D^x$ is affine on each $I\in\mathcal S_D(x)$, vanishes on $\partial_aD$, and satisfies
\[
 \sum_{I\in\mathcal S_D(x),\,I\ni v}\partial_{\nu_I}g_D^x(v)=\mathbf1_{\{x\}}(v),\qquad v\in\V_D(x),
\]
where $\partial_{\nu_I}$ is the outward derivative of the interval $I$. In particular, for an original vertex pole $o$,
\begin{equation}\label{eq:green-source-flux}
 \mathcal K(g_D)(v)=\mathbf1_{\{o\}}(v), \quad\forall\ v\in\V\cap D.
\end{equation}
\item\label{it:green-positivity}
The kernel is strictly positive on $D\times D$. For an original vertex pole $o$,
\begin{equation}\label{eq:finite-green-maximum}
 0<g_D(o,y)\leq g_D(o,o)=\mathfrak a_D(g_D,g_D), \quad\forall\ y\in D.
\end{equation}
\item\label{it:green-domain-order}
Let $D_1\subset D_2$ be admissible finite domains and fix $x\in D_1$. If we extend $g_{D_1}(x,\cdot)$ by zero to $D_2$, then
\[
g_{D_1}(x,y)\leq g_{D_2}(x,y),\quad\forall\ y\in D_2.
\]
\end{enumerate}
\end{lemma}

\begin{proof}
(1)\enspace
For $x,y\in D$, we apply \eqref{eq:finite-green} with $g_D^x$ and $g_D^y$ as test functions. By the symmetry of $\mathfrak a_D$,
\[
 g_D(x,y)=\mathfrak a_D(g_D^y,g_D^x)=\mathfrak a_D(g_D^x,g_D^y)=g_D(y,x).
\]
Hence, the Green kernel $g_D$ is symmetric.

Fix $x\in D$. For each $v\in\V_D(x)$, set $\eta_v(v)=1$ and $\eta_v=0$ at all other segment endpoints, including the boundary cuts. We extend $\eta_v$ linearly along each segment. On $I=[a,b]\in\mathcal S_D(x)$ of length $\ell_I$, use the arc-length coordinate $s$ measured from $a$ and interpolate between the endpoint
values. Namely,
\begin{equation}\label{hat}
 \eta_v|_I(s)=\left(1-\frac{s}{\ell_I}\right)\mathbf1_{\{v\}}(a)+\frac{s}{\ell_I}\mathbf1_{\{v\}}(b), \qquad 0\leq s\leq\ell_I .
\end{equation}
This is the hat function at $v$. Its values agree where segments meet, each restriction is affine, and its boundary values are zero. Thus $\eta_v\in H^1_0(D)$. Taking $v=x$, we have
\[
 \mathfrak a_D(g_D^x,\eta_x)=\eta_x(x)=1.
\]
Hence $g_D^x\ne0$. Then testing \eqref{eq:finite-green} with $g_D^x$ gives
\begin{equation}\label{Kernal-positive}
g_D(x,x)=\mathfrak a_D(g_D^x,g_D^x)>0.
\end{equation}

By Cauchy-Schwarz,
\[
 |\varphi(x)|=|\mathfrak a_D(g_D^x,\varphi)|\leq\sqrt{g_D(x,x)}\,\|\varphi\|_{\mathfrak a_D},
\]
with equality for $\varphi=g_D^x/\sqrt{g_D(x,x)}$. This proves \eqref{eq:evaluation-norm}. Together with \eqref{eq:finite-point-bound} it follows that $\|g_D^x\|_{\mathfrak a_D}\leq\sqrt{L_D}$.

If simple paths in $D$ from $x$ to $z$ and from $y$ to $w$ have
physical lengths $L_{xz}$ and $L_{yw}$, by the path estimate in the proof of
Lemma~\ref{lem:finite-domain-estimates} and symmetry, we get
\begin{align*}
 |g_D(x,y)-g_D(z,w)|
 &\leq |g_D^y(x)-g_D^y(z)|+|g_D^z(y)-g_D^z(w)|\\
 &\leq \sqrt{L_{xz}}\,\|g_D^y\|_{\mathfrak a_D}
       +\sqrt{L_{yw}}\,\|g_D^z\|_{\mathfrak a_D}\\
 &\leq \sqrt{L_D}\bigl(\sqrt{L_{xz}}+\sqrt{L_{yw}}\bigr).
\end{align*}
As $z\to x$ and $w\to y$, the paths in $D$ can be chosen so that $L_{xz},L_{yw}\to0$. This proves joint continuity.

\smallskip
\noindent(2)\enspace
Write $g=g_D^x$. Since $g\in H^1_0(D)$, we have $g=0$ on $\partial D$. Fix a segment $I\in\mathcal S_D(x)$ and let $A_I$ be the affine function on $I$ that agrees with $g$ at both endpoints. Set $w=g-A_I$ on $I$ and extend $w$ by zero to the rest of $D$. Since $w$ vanishes at both endpoints of $I$, we have $w\in H^1_0(D)$. Moreover, $w(x)=0$ since $x\in\V_D(x)$. Taking $w$ as a test function in \eqref{eq:finite-green}, we obtain
\[
 0=\mathfrak a_D(g,w)=\sum_{J\in\mathcal S_D(x)}\int_Jg'w'\,\dd m=\int_I(A_I'+w')w'\,\dd m=\int_I|w'|^2\,\dd m,
\]
where in the last equality we used the fact that $A_I'$ is constant and $\int_I w'\,\dd m=0$. It follows that $w$ is constant on $I$. Since $w$ vanishes at both endpoints, we have $w=0$ on $I$. Hence $g$ is affine on each segment of $\mathcal S_D(x)$.

For each $v\in\V_D(x)$, take $\eta_v$ as in \eqref{hat}. Integrating by parts on each segment
$I=[a_I,b_I]\in\mathcal S_D(x)$, we have
\[
 \int_I g'\eta_v'\,\dd m=\int_I(-g'')\eta_v\,\dd m+\sum_{p\in\{a_I,b_I\}}\partial_{\nu_I}g(p)\,\eta_v(p).
\]
Noting that $g''=0$ on $I^\circ$ and $\eta_v(p)=\mathbf1_{\{v\}}(p)$ at each endpoint $p$, summing over all the segments and applying \eqref{eq:finite-green}, we obtain
\begin{align*}
 \mathbf1_{\{x\}}(v)=\eta_v(x)
 &=\mathfrak a_D(g,\eta_v)\\
 &=\sum_{I\in\mathcal S_D(x)}\int_I g'\eta_v'\,\dd m\\
 &=\sum_{I\in\mathcal S_D(x)}
   \sum_{p\in\{a_I,b_I\}}\partial_{\nu_I}g(p)\,\mathbf1_{\{v\}}(p)\\
 &=\sum_{I\in\mathcal S_D(x),\,I\ni v}\partial_{\nu_I}g(v).
\end{align*}
In particular, when $x=o\in\V\cap D$, the last sum is $\mathcal K(g_D)(v)$, which proves \eqref{eq:green-source-flux}.

\smallskip
\noindent(3)\enspace
We first show that $g\geq0$ in $D$. Set $g_-=(-g)_+$. Then $g_-\in H^1_0(D)$ and
\[
g_-'=
\begin{cases}
	-g', & \text{on }\{g<0\},\\
	0,   & \text{on }\{g\geq0\},
\end{cases}
\qquad\text{almost everywhere in }D.
\]
Taking $g_-$ as a test function in \eqref{eq:finite-green}, we deduce that
\[
 -\mathfrak a_D(g_-,g_-)=\mathfrak a_D(g,g_-)=g_-(x)\geq0.
\]
Hence $\|g_-\|_{\mathfrak a_D}=0$, so $g_-=0$ and $g\geq0$ in $D$.

We next prove that if $g$ vanishes at a vertex $v\in\V_D(x)\setminus\{x\}$, then it also vanishes at every neighbor point of $v$. Indeed, on each segment $I=[v,w]$ incident to $v$, the affine function $g$ satisfies
\[
\partial_{\nu_I}g(v)=\frac{g(v)-g(w)}{m(I)}.
\]
Since $v\ne x$ and $g(v)=0$, it follows from (2) that
\[
 0=\sum_{I\in\mathcal S_D(x),\,I\ni v}\partial_{\nu_I}g(v)=\sum_{I=[v,w]}\frac{g(v)-g(w)}{m(I)}=-\sum_{I=[v,w]}\frac{g(w)}{m(I)}.
\]
As $g(w)\geq0$ for each such $w$, every term in the last sum must vanish. Thus $g(w)=0$ at every neighbor $w$ of $v$. If $g(y)=0$ at a point $y\in I^\circ$ of a segment $I=[a,b]$, let $s$ denote the arc length from $a$ to $y$ along $I$. Since $g$ is affine on $I$, we have
\[
 0=g(y)=\left(1-\frac{s}{m(I)}\right)g(a)+\frac{s}{m(I)}g(b).
\]
Both coefficients are strictly positive, as $0<s<m(I)$. Together with $g(a),g(b)\geq0$, this implies that $g(a)=g(b)=0$.

Now suppose that $g(y)=0$ for some $y\in D$. Choose a simple path in $D$ from $y$ to $x$, and denote the successive vertices of $\V_D(x)$ along this path by $v_0,\ldots,v_N=x$. If $y\in\V_D(x)$, then $v_0=y$. Otherwise, $v_0$ is one of the endpoints of the segment containing $y$. In either case, the preceding argument shows that $g(v_0)=0$. For each $j=0,\ldots,N-1$, we have $v_j\ne x$, and $v_{j+1}$ is a neighbor of $v_j$. Hence
\[
 g(v_j)=0\ \Longrightarrow\ g(v_{j+1})=0,\qquad j=0,\ldots,N-1.
\]
Proceeding along the path, we obtain $g(x)=g(v_N)=0$, contradicting $g_D(x,x)>0$ in \eqref{Kernal-positive}. Therefore $g_D^x(y)>0$ for every $y\in D$. Since $x$ was arbitrary, the Green kernel $g_D$ is strictly positive on $D\times D$.

For \eqref{eq:finite-green-maximum}, let $h=g_D(o,o)>0$ and
$w=(g_D-h)_+$. Then $w\in H^1_0(D)$ and $w(o)=0$. Its derivative
equals $g_D'$ on $\{g_D>h\}$ and zero elsewhere, so
\[
 \mathfrak a_D(w,w)=\mathfrak a_D(g_D,w)=w(o)=0.
\]
Thus $w=0$ and $g_D\leq h$.

\smallskip
\noindent(4)\enspace
Set $g_1=g_{D_1}^x$ and $g_2=g_{D_2}^x$. For $\varphi\in H^1_0(D_1)$, let $\widetilde\varphi$ be its zero extension to $D_2$. Then
\[
 \mathfrak a_{D_1}(g_2,\varphi)=\mathfrak a_{D_2}(g_2,\widetilde\varphi)=\varphi(x)=\mathfrak a_{D_1}(g_1,\varphi).
\]
On $\partial_aD_1$, we have $g_1=0\leq g_2$.  Then Lemma~\ref{lem:finite-comparison} gives $g_1\leq g_2$ on $D_1$. The order holds after zero extension since $g_2\geq0$.
\end{proof}

In Section~\ref{sec:flow}, we use the flux identity in Lemma~\ref{lem:finite-green-properties}-\ref{it:green-flux} to construct a unit flow from $o$ to $\partial_aD$ and decompose it into paths. In the companion work, Lemma~\ref{lem:finite-green-properties}-\ref{it:green-domain-order} ensures that the kernels $g_{D_n}$ increase along an exhaustion $D_n\uparrow\G$. Their pointwise limit defines the minimal Green kernel.

Let $f\in L^2(D)$. By the Cauchy-Schwarz inequality and \eqref{eq:finite-poincare}, we have
\[
 \left|\int_D f\varphi\,\dd m\right|\leq\|f\|_{L^2(D)}\|\varphi\|_{L^2(D)}\leq L_D\|f\|_{L^2(D)}\|\varphi\|_{\mathfrak a_D}.
\]
Thus the map $\varphi\mapsto\int_D f\varphi\,\dd m$ defines a bounded linear functional on $(H^1_0(D),\mathfrak a_D)$. By the Riesz representation theorem, there exists a unique $H\in H^1_0(D)$ such that
\begin{equation}\label{eq:finite-potential-weak}
 \mathfrak a_D(H,\varphi)=\int_D f\varphi\,\dd m,\quad\forall\ \varphi\in H^1_0(D).
\end{equation}
For each $x\in D$, we take $H$ as a test function in \eqref{eq:finite-green} and $g_D^x$ as a test function in \eqref{eq:finite-potential-weak}. By the symmetry of $\mathfrak a_D$, we obtain
\begin{equation}\label{eq:finite-potential-definition}
 H(x)=\mathfrak a_D(g_D^x,H)=\mathfrak a_D(H,g_D^x)=\int_D g_D(x,y)f(y)\,\dd m(y)=:G_Df(x).
\end{equation}
We call $G_Df$ the Green potential of $f$ in $D$.

Suppose further that, on each retained segment $I$, there exists $f_I\in C(I)$ such that $f=f_I$ almost everywhere in $I^\circ$. We do not require these functions to agree at a common vertex. In what follows, we write
\[
a\wedge b=\min\{a,b\},\qquad a\vee b=\max\{a,b\}.
\]
Fix a segment $I=[v,w]$ of length $\ell$ and let $s\in[0,\ell]$ denote the arc length from $v$. For simplicity, we write $f$ for $f_I$ on this segment. We claim that
\begin{equation}\label{eq:finite-interval-representation}
 H(s)=\left(1-\frac{s}{\ell}\right)H(v)+\frac{s}{\ell}H(w)+\int_0^\ell K_\ell(s,t)f(t)\,\dd t, 
\end{equation}
where
\[
K_\ell(s,t)=\frac{(s\wedge t)[\ell-(s\vee t)]}{\ell}
\]
is the Dirichlet Green function on $(0,\ell)$. 

To see this, put
\[
J(s)=\int_0^\ell K_\ell(s,t)f(t)\,\dd t.
\]
Splitting the integral at $t=s$, we have
\[
J(s)=\frac{\ell-s}{\ell}\int_0^s tf(t)\,\dd t
+\frac{s}{\ell}\int_s^\ell(\ell-t)f(t)\,\dd t.
\]
Clearly, $J(0)=J(\ell)=0$. Differentiating with respect to $s$, we obtain
\begin{equation*}
 J'(s)=-\frac1\ell\int_0^s t f(t)\,\dd t+\frac1\ell\int_s^\ell(\ell-t)f(t)\,\dd t,\qquad J''(s)=-\frac{s}{\ell}f(s)
 -\frac{\ell-s}{\ell}f(s)=-f(s),
 \qquad 0<s<\ell.
\end{equation*}
Let $F$ be the right-hand side of \eqref{eq:finite-interval-representation}. Since $J$ vanishes
at both endpoints, we have
\[
F(0)=H(v),\qquad F(\ell)=H(w),\qquad F''=-f
\quad\text{in }(0,\ell).
\]
Set $\xi=H-F$ on $I$. Then $\xi\in H^1(I)$ and $\xi(0)=\xi(\ell)=0$. We extend $\xi$ by zero to the rest of $D$ and denote this extension by $\widetilde\xi$. Since $\widetilde\xi\in H^1_0(D)$, we may take it as a test function in \eqref{eq:finite-potential-weak}. Thus
\[
 \int_I H'\xi'\,\dd m=\mathfrak a_D(H,\widetilde\xi)=\int_D f\widetilde\xi\,\dd m=\int_I f\xi\,\dd m.
\]
On the other hand, integrating by parts on $I$, we have
\[
 \int_I F'\xi'\,\dd m=\int_I(-F'')\xi\,\dd m+\bigl[F'\xi\bigr]_0^\ell=\int_I f\xi\,\dd m.
\]
Subtracting the two identities, we obtain
\[
 \int_I|\xi'|^2\,\dd m=\int_I(H'-F')\xi'\,\dd m=0.
\]
Hence $\xi$ is constant on $I$, and its zero endpoint values imply $\xi=0$. This proves \eqref{eq:finite-interval-representation}. In particular, on each retained segment $I$,
\[
H|_I\in C^2(I^\circ)\cap C^1(I),\qquad(H|_I)''=-f_I\quad\text{in }I^\circ.
\]
As $f_I$ is continuous on the closed segment $I$, we have $(H|_I)''\in L^\infty(I^\circ)$. It follows that $(H|_I)'$ is Lipschitz continuous on $I$ and $H|_I\in W^{2,1}(I^\circ)$.

We next verify the Kirchhoff condition at each original vertex of $D$. Fix $v\in\V\cap D$ and let $\varphi_v$ be the function that is affine on each retained segment and satisfies
\[
 \varphi_v(w)=\mathbf1_{\{v\}}(w), \qquad w\in(\V\cap D)\cup\partial_aD.
\]
Clearly, $\varphi_v\in H^1_0(D)$. Since $-H''=f$ on each segment and $\varphi_v=0$ on $\partial_aD$, we deduce from  \eqref{eq:graph-integration-by-parts} that
\begin{align*}
 \mathfrak a_D(H,\varphi_v)=\int_D f\varphi_v\,\dd m+\sum_{w\in\V\cap D}\mathcal K(H)(w)\varphi_v(w)=\int_D f\varphi_v\,\dd m+\mathcal K(H)(v).
\end{align*}
Comparing this identity with \eqref{eq:finite-potential-weak}, we conclude that
\begin{equation}\label{eq:finite-potential-kirchhoff}
 \mathcal K(H)(v)=0,\quad\forall\ v\in\V\cap D.
\end{equation}

For any nonnegative $f\in L^2(D)$, the positivity of $g_D$ and \eqref{eq:finite-potential-definition} imply that $G_Df\geq0$ in $D$. Moreover, if $f>0$ on a set of positive measure, then $G_Df>0$ throughout $D$.

We also have the following comparison property. Suppose that $z\in H^1(D)$ satisfies $z\geq0$ on $\partial_aD$ and
\[
 \mathfrak a_D(z,\psi)\geq\int_D f\psi\,\dd m, \quad\forall\ 0\leq\psi\in H^1_0(D),
\]
By \eqref{eq:finite-potential-weak}, for every nonnegative $\psi\in H^1_0(D)$
\[
\mathfrak a_D(G_Df,\psi)=\int_D f\psi\,\dd m\leq\mathfrak a_D(z,\psi)
\]
Since $G_Df=0\leq z$ on $\partial_aD$, Lemma~\ref{lem:finite-comparison} implies that
\[
G_Df\leq z\qquad\text{on }\overline D.
\]
In subsequent work, we will use this comparison property together with \eqref{eq:finite-potential-kirchhoff} to construct classical supersolutions.

\subsection{Relative and global capacities}\label{subs:capacities}
Let $D$ be an admissible finite domain and let $K\Subset D$ be a nonempty compact set. We define the capacity of $K$ relative to $D$ by
\begin{equation}\label{eq:capacity}
 \Cap_D(K)=\inf\left\{\mathfrak a_D(\varphi,\varphi):\varphi\in H^1_0(D),\ \varphi\geq1\text{ on }K\right\}.
\end{equation}
Recall that every function in $H^1_0(D)$ vanishes on the artificial boundary $\partial_aD$. Thus $\Cap_D(K)$ measures the least energy needed for a function to take values at least one on $K$ and vanish on $\partial_aD$.

We first show that
\[
0<\Cap_D(K)<\infty.
\]
Let $d$ be the natural metric on $\G$ and put $\delta=d(K,\partial_aD)$. Since $K$ and $\partial_aD$ are disjoint compact sets, we have $\delta>0$. Consider the function
\[
\chi(x)=\left(1-\frac{d(x,K)}{\delta}\right)_+.
\]
Clearly, $\chi=1$ on $K$ and $\chi=0$ on $\partial_aD$. For any two points $x,y$ on the same retained segment $I$, the triangle inequality implies that
\[
|d(x,K)-d(y,K)|\leq d(x,y) \leq |s_x-s_y|,
\]
where $s_x$ and $s_y$ denote their arc-length coordinates on $I$. Consequently,
\[
|\chi(x)-\chi(y)|\leq\frac{|s_x-s_y|}{\delta}.
\]
Thus $\chi$ is Lipschitz continuous on each retained segment, with $|\chi'|\leq1/\delta$ almost everywhere. In particular, $\chi\in H^1_0(D)$, and hence
\[
\Cap_D(K)\leq\mathfrak a_D(\chi,\chi)=\int_D|\chi'|^2\,\dd m\leq\frac{L_D}{\delta^2}.
\]
For the lower bound, fix any $x\in K$. By \eqref{eq:finite-point-bound}, every admissible function
$\varphi$ in \eqref{eq:capacity} satisfies
\[
 1\leq|\varphi(x)|^2\leq L_D\,\mathfrak a_D(\varphi,\varphi).
\]
Taking the infimum over all such functions, we obtain
\[
0<\frac1{L_D}\leq\Cap_D(K)\leq\frac{L_D}{\delta^2}.
\]

For each admissible function $\varphi$, set $\widetilde\varphi=1\wedge(0\vee\varphi)$.
Then $\widetilde\varphi\in H^1_0(D)$ and $\widetilde\varphi=1$ on $K$. Moreover, since $|\widetilde\varphi'|\leq|\varphi'|$ almost everywhere on each segment, we have $\mathfrak a_D(\widetilde\varphi,\widetilde\varphi)\leq\mathfrak a_D(\varphi,\varphi)$. We may therefore restrict the infimum in \eqref{eq:capacity} to functions satisfying $0\leq\varphi\leq1$ on $\overline D$ and $\varphi=1$ on $K$.

\begin{lemma}\label{lem:equilibrium-potential}
There exists a unique function $P_{D,K}\in H^1_0(D)$ that attains the infimum in \eqref{eq:capacity}. Moreover, it satisfies $0\leq P_{D,K}\leq1$, $P_{D,K}=1$ on $K$, and
\[
 \mathfrak a_D(P_{D,K},\psi)=0 \quad\text{for every }\psi\in H^1_0(D)\text{ with }\psi=0\text{ on }K.
\]
In particular, $P_{D,K}$ is affine on each edge interval contained in $D\setminus K$ and satisfies the Kirchhoff condition at every vertex $v\in\V\cap(D\setminus K)$.
\end{lemma}
\begin{proof}
For simplicity, we write
\[
C=\Cap_D(K),\qquad E(\varphi)=\mathfrak a_D(\varphi,\varphi).
\]
Choose a sequence of admissible functions $\{\varphi_n\}$ such that $E(\varphi_n)\to C$. Since $(\varphi_n+\varphi_m)/2$ vanishes on $\partial_aD$ and is at least one on $K$, we know that its energy is at least $C$. Then
\begin{align*}
 E(\varphi_n-\varphi_m)
 &=2E(\varphi_n)+2E(\varphi_m)
   -4E\left(\frac{\varphi_n+\varphi_m}{2}\right)\\
 &\leq 2\bigl(E(\varphi_n)-C\bigr)+2\bigl(E(\varphi_m)-C\bigr)
 \longrightarrow0,
\end{align*}
as $m,n\to\infty$. Thus $\{\varphi_n\}$ is a Cauchy sequence in the energy norm. By the completeness of $H^1_0(D)$ in that norm, there is $P\in H^1_0(D)$ such that $E(\varphi_n-P)\to0$. Furthermore, by \eqref{eq:finite-point-bound},
\[
 \sup_{\overline D}|\varphi_n-P|^2
 \leq L_D E(\varphi_n-P)\longrightarrow0.
\]
Hence $\varphi_n$ converges uniformly to $P$ on $\overline D$. Since $\varphi_n\geq1$ on $K$ for every $n$, we also have $P\geq1$ on $K$. Moreover, $E(P)=\lim_{n\to\infty} E(\varphi_n)=C$, so $P$ attains the infimum in \eqref{eq:capacity}.

If $Q$ is another minimizer, then $(P+Q)/2$ is admissible. Applying the same midpoint estimate, we have
\[
E(P-Q)=2E(P)+2E(Q)-4E\left(\frac{P+Q}{2}\right)\leq 4C-4C=0.
\] 
Since $E^{1/2}$ is a norm on $H^1_0(D)$, we conclude that $P=Q$. We denote this unique minimizer by $P_{D,K}$. Recall that truncating $P$ to $[0,1]$ preserves admissibility and does not increase its energy. By uniqueness, $0\leq P\leq1$ on $\overline D$ and $P=1$ on $K$.

Now let $\psi\in H^1_0(D)$ with $\psi=0$ on $K$. For every $t\in\R$, the function $P+t\psi$ agrees with $P$ on $K$ and vanishes on $\partial_aD$. Hence
\[
 E(P+t\psi)=C+2t\,\mathfrak a_D(P,\psi)+t^2E(\psi)\geq C.
\]
As a function of $t$, the left-hand side attains its minimum
at $t=0$. Differentiating at $t=0$, we obtain
\[
0=\left.\frac{\dd}{\dd t}E(P+t\psi)\right|_{t=0}
=2\mathfrak a_D(P,\psi).
\]
Thus
\begin{equation}\label{eq:pre}
	\mathfrak a_D(P,\psi)=0.
\end{equation}

To show that $P$ is affine away from $K$, fix a closed interval $I=[a,b]$ in the interior of an edge such that $I\subset D\setminus K$. Let $A$ be the affine function on $I$ with $A(a)=P(a)$ and $A(b)=P(b)$. Set $w=P-A$ on $I$ and extend $w$ by zero to the rest of $D$. Since $w$ vanishes at both endpoints of $I$, we have $w\in H^1_0(D)$. Moreover, $w=0$ on $K$. Taking $\psi=w$ in \eqref{eq:pre} and using the fact that $A'$ is constant, we obtain
\[
 0=\mathfrak a_D(P,w)=\int_I (A'+w')w'\,\dd m
   =\int_I |w'|^2\,\dd m+A'\bigl(w(b)-w(a)\bigr)
   =\int_I |w'|^2\,\dd m.
\]
Thus $w$ is constant on $I$. Since $w(a)=w(b)=0$, we have $P=A$ on $I$. As $I$ was arbitrary, $P$ is affine on each edge interval contained in $D\setminus K$.

Finally, fix $v\in\V\cap(D\setminus K)$. Since $D\setminus K$ is open, we can choose, on each edge $e$ incident to $v$, a segment $I_e$ of length $0<a_e<\ell_e$ with one endpoint at
$v$ and $I_e\subset D\setminus K$. In the original coordinate on $e$, we have
\[
 I_e=
 \begin{cases}
 [0,a_e], & v=i(e),\\
 [\ell_e-a_e,\ell_e], & v=j(e).
 \end{cases}
\]
Let $\psi_v$ be affine on each $I_e$, with value one at $v$ and zero at the other endpoint of $I_e$. Set $\psi_v=0$ elsewhere in $D$. Then $\psi_v\in H^1_0(D)$ and $\psi_v=0$
on $K$, so $\mathfrak a_D(P,\psi_v)=0$. By the preceding argument and continuity of $P$ at $v$, the function $P$ is affine on each $I_e$. Hence $P_e'$ is constant on $I_e$, and
\[
 \int_{I_e}P_e'\psi_v'\,\dd x
 =\bigl[P_e'\psi_v\bigr]_{\inf I_e}^{\sup I_e}
 =\begin{cases}
   P_e'(0)(0-1)=-P_e'(0), & v=i(e),\\
   P_e'(\ell_e)(1-0)=P_e'(\ell_e), & v=j(e).
  \end{cases}
\]
By \eqref{eq:normal}, the last expression equals $\partial_{\nu_e}P(v)$ in either case. Summing over all edges incident to $v$, we conclude that
\[
 0=\mathfrak a_D(P,\psi_v)
  =\sum_{e\ni v}\int_{I_e}P_e'\psi_v'\,\dd x
  =\sum_{e\ni v}\partial_{\nu_e}P(v)=\mathcal K(P)(v).
\]
\end{proof}
We call $P_{D,K}$ the equilibrium potential of $K$ relative
to $D$.

For a nonempty compact set $K\subset\G$, we define its global capacity by
\begin{equation}\label{eq:global-capacity}
	 \Cap_\G(K)=\inf\left\{\en\varphi\varphi:
	\varphi\in H^1_c(\G),\ \varphi\geq1\text{ on }K\right\}.
\end{equation}
Here we allow the support of $\varphi$ to be any compact subset of $\G$. 

The global capacity of a nonempty compact set may vanish. For example, consider a ray with unit edges and initial vertex $o$. Write $x=d(o,\cdot)$ and take $K=\{o\}$. For each $T>0$, the function
\[
\varphi_T(x)=\left(1-\frac{x}{T}\right)_+
\]
belongs to $H^1_c(\G)$ and satisfies $\varphi_T(o)=1$. Thus
\[
0\leq\Cap_\G(\{o\})\leq\en{\varphi_T}{\varphi_T}=\int_0^T\frac1{T^2}\,\dd x=\frac1T.
\]
Letting $T\to\infty$, we obtain $\Cap_\G(\{o\})=0$.

We next examine how the relative capacity depends on the domain. Let $D_1\subset D_2$ be admissible finite domains with $K\Subset D_1$. For any $\varphi\in H^1_0(D_1)$ with $\varphi\geq1$ on $K$, let $\widetilde\varphi$ denote its zero extension to $D_2$. Since $\varphi$ vanishes on $\partial_aD_1$, we have $\widetilde\varphi\in H^1_0(D_2)$. Moreover, $\widetilde\varphi\geq1$ on $K$ and
\[
\mathfrak a_{D_2}(\widetilde\varphi,\widetilde\varphi)=\mathfrak a_{D_1}(\varphi,\varphi).
\]
It follows that
\[
\Cap_{D_2}(K)\leq\mathfrak a_{D_2}(\widetilde\varphi,\widetilde\varphi)=\mathfrak a_{D_1}(\varphi,\varphi).
\]
Taking the infimum over all admissible functions on $D_1$, we conclude that
\[
\Cap_{D_2}(K)\leq\Cap_{D_1}(K).
\]

Now let $\{D_n\}$ be an increasing exhaustion of $\G$ by admissible finite domains. Since $K$ is compact, we have $K\Subset D_n$ for all sufficiently large $n$. We claim that
\begin{equation}\label{eq:cap-limit}
	\Cap_{D_n}(K)\downarrow\Cap_\G(K).
\end{equation}
Indeed, extending each admissible function on $D_n$ by zero to $\G$, we have
\[
\Cap_\G(K)\leq\Cap_{D_n}(K).
\]
By the monotonicity just proved, the sequence $\bigl\{\Cap_{D_n}(K)\bigr\}$ decreases to a limit greater than or equal to $\Cap_\G(K)$.

Conversely, for any $\varepsilon>0$, choose $\varphi\in H^1_c(\G)$ with $\varphi\geq1$ on $K$ such that
\[
\en\varphi\varphi\leq\Cap_\G(K)+\varepsilon.
\]
Since $\varphi$ has compact support, we can choose $N$ sufficiently large so that $\operatorname{supp}\varphi\subset D_N$. In particular, $\varphi$ vanishes on $\partial_aD_N$, and its restriction to $D_N$ is admissible for $\Cap_{D_N}(K)$. Hence
\begin{equation*}
	\Cap_\G(K)\leq\lim_{n\to\infty}\Cap_{D_n}(K)\leq\Cap_{D_N}(K)\leq\mathfrak a_{D_N}(\varphi,\varphi)=\en\varphi\varphi\leq\Cap_\G(K)+\varepsilon.
\end{equation*}
Letting $\varepsilon\downarrow0$ proves \eqref{eq:cap-limit}.

We conclude this subsection with an upper bound for the relative capacity of a closed ball in terms of its weighted volume. Assume \eqref{eq:finite-balls} and fix a regular radius $R>0$. By Lemma~\ref{lem:proper}, $B_R$ is an admissible finite domain and $\overline B_r\Subset B_R$ whenever $0<2r\leq R$. Recall that $d_o(x)=d_\rho(o,x)$. For $0<2r\leq R$, define
\[
 \eta_r(x)=
 \begin{cases}
  1, & d_o(x)\leq r,\\
  2-\frac{d_o(x)}{r}, & r<d_o(x)<2r,\\
  0, & d_o(x)\geq2r.
 \end{cases}
\]
This cutoff is continuous and Lipschitz on each retained segment. Moreover, $\eta_r=1$ on $\overline B_r$. Since $d_o(x)=R\geq2r$ for every $x\in\partial_aB_R$, we have $\eta_r=0$ on $\partial_aB_R$. Thus $\eta_r\in H^1_0(B_R)$ and is admissible for $\Cap_{B_R}(\overline B_r)$.

Differentiating along each edge in the physical coordinate, we have $\eta_r'=-d_o'/r$ on $\{r<d_o<2r\}$ and $\eta_r'=0$ almost everywhere elsewhere. By \eqref{eq:distance-gradient}, 
\[
|\eta_r'|\leq\frac{k}{r}
\mathbf1_{\{r<d_o<2r\}}
\qquad\text{almost everywhere in }B_R.
\]
Using $k^2\leq\sigma$, we obtain
\begin{equation}\label{eq:radial-capacity-upper}
 \begin{aligned}
 \Cap_{B_R}(\overline B_r)
 &\leq\mathfrak a_{B_R}(\eta_r,\eta_r)
   =\int_{B_R}|\eta_r'|^2\,\dd m\\
 &\leq\frac1{r^2}\int_{B_{2r}}k^2\,\dd m
 \leq\frac1{r^2}\int_{B_{2r}}\sigma\,\dd m
 =\frac{V_\nu(2r)}{r^2}.
 \end{aligned}
\end{equation}

In Section~\ref{sec:flow}, we first establish an estimate for the Green function on $B_R$ in terms of the relative capacities $\Cap_{B_R}(\overline B_r)$. We then use \eqref{eq:cap-limit} to pass to the global capacity as $R\to\infty$. To derive the volume condition, we use the same cutoff as in \eqref{eq:radial-capacity-upper}, with $2r$ replaced by $\lambda r$, where $\lambda>1$ and $\lambda r\leq R$.

\section{Green functions, capacity estimates, and Liouville theorems}\label{sec:flow}

Fix a vertex $o\in\V$. For each admissible finite domain $D$ containing $o$, we use the Green kernel from Subsection~\ref{subs:green} and write
\begin{equation}\label{eq:defgh}
 g_D(x)=g_D(o,x),\qquad h_D=g_D(o,o),\qquad M_D=\int_D\sigma(x)g_D(x)^q\dd m(x),
\end{equation}
Here $g_D$ is the Green function with pole at $o$. By Lemma~\ref{lem:finite-green-properties}, $g_D$ attains its maximum $h_D$ at $o$. In the definition of $M_D$, we integrate with respect to the physical arc-length measure $m$.

In the next two subsections, we work on arbitrary admissible finite domains, without assuming \eqref{eq:finite-balls} or introducing an adapted distance. We first decompose the Green current into flows along simple paths and use this decomposition to show that $|g_D'|\leq1$ on each retained segment. If there exists a nonzero nonnegative weak supersolution, we prove in Proposition~\ref{prop:upper} that both $M_{D_n}$ and $h_{D_n}$ remain uniformly bounded along any admissible exhaustion $\{D_n\}$ of $\G$.

For the lower bounds, we assume the geometric hypotheses of Theorem~\ref{thm:adapted}. Recall that for every regular radius $R\notin\mathcal R_{\mathrm{exc}}$, where $\mathcal R_{\mathrm{exc}}$ is defined in \eqref{eq:excr}, the ball
\[
B_R=\{x\in\G:d_o(x)<R\}
\]
is an admissible finite domain. In Proposition~\ref{prop:lower}, we follow the directed paths from $o$ to $\partial_aB_R$ and consider the first point at which each path meets the sphere $\{d_o=r\}$. This allows us to derive lower bounds for $M_{B_R}$ in terms of the relative capacity $\Cap_{B_R}(\overline B_r)$ and the weighted volume $V_\nu(r)$.

\subsection{Directed paths in a finite domain}\label{subs:directed-paths}
Let $\mathcal S_D=\{I_1,\ldots,I_N\}$ denote the family of retained segments of $D$. Throughout this subsection, we use $e$ to denote a segment in $\mathcal S_D$ and write $\ell_e=m(e)$ for its physical length. The endpoints of these segments form the vertex set $(\V\cap D)\cup\partial_aD$.

By Lemma~\ref{lem:finite-green-properties}\ref{it:green-flux}, $g_D$ is affine on each segment. If $g_D$ takes different values at the two endpoints of $e$, we denote them by $e^-$ and $e^+$
so that
\[
g_D(e^-)>g_D(e^+).
\]
We orient $e$ from $e^-$ to $e^+$ and let $x_e\in[0,\ell_e]$ denote the physical arc length from $e^-$. This orientation may differ from the original orientation of the edge. We write $e(x_e)$ for the point on $e$ with coordinate $x_e$. Since $g_D$ is affine on $e$, we have
\begin{equation}\label{eq:current-expanded}
 J_e=\frac{g_D(e^-)-g_D(e^+)}{\ell_e}>0,\qquad g_D(e(x_e))=g_D(e^-)-J_e x_e.
\end{equation}
We call $J_e$ the current along $e$. If $g_D$ takes the same value at both endpoints, then $g_D$ is constant on $e$. In this case, we set $J_e=0$ and leave $e$ unoriented. Let $\E_D^+$ be the set of directed segments with positive current. When $D=B_R$, we write $\E_R^+$ for $\E_{B_R}^+$.

For each $e\in\E_D^+$, the derivative of $g_D$ with respect to $x_e$ is $-J_e$. By \eqref{eq:normal}, the outward normal derivatives at the two endpoints are
\begin{equation}\label{eq:outde}
	 \partial_{\nu_e}g_D(e^-)=-\left.\frac{\mathrm d}{\mathrm dx_e}g_D(e(x_e))\right|_{x_e=0}=J_e,\qquad \partial_{\nu_e}g_D(e^+)=\left.\frac{\mathrm d}{\mathrm dx_e}g_D(e(x_e))\right|_{x_e=\ell_e}=-J_e.
\end{equation}

On each segment with $J_e=0$, the function $g_D$ is constant, so both outward normal derivatives vanish. Summing \eqref{eq:outde} over all segments incident to $v\in\V\cap D$ and using \eqref{eq:green-source-flux}, we obtain
\begin{equation}\label{eq:flow-conservation-expanded}
\sum_{e\in\E_D^+,\,e^-=v}J_e-\sum_{e\in\E_D^+,\, e^+=v}J_e=\sum_{e\in\mathcal S_D,\,e\ni v}\partial_{\nu_e}g_D(v)=\mathcal K(g_D)(v)=\mathbf1_{\{o\}}(v)= \begin{cases}
	1, & v=o,\\
	0, & v\in(\V\cap D)\setminus\{o\}.
\end{cases}
\end{equation}
Thus, at every vertex other than $o$, the total incoming current equals the total outgoing current.

Since $g_D$ attains its maximum at $o$ by \eqref{eq:finite-green-maximum}, every directed segment incident to $o$ starts at $o$. Moreover, for each $e\in\E_D^+$, we have $g_D(e^-)>g_D(e^+)\geq0$. Since $g_D=0$ on $\partial_aD$, the initial endpoint $e^-$ must belong to $\V\cap D$. Therefore, by summing \eqref{eq:flow-conservation-expanded} over $\V\cap D$, we obtain
\begin{align}\label{eq:reach}
 \nonumber1
 &=\sum_{v\in\V\cap D}
 \left(\sum_{e\in\E_D^+,\,e^-=v}J_e
       -\sum_{e\in\E_D^+,\,e^+=v}J_e\right)\\
\nonumber &=\sum_{e\in\E_D^+}J_e
   -\sum_{e\in\E_D^+,\,e^+\in\V\cap D}J_e\\
 &=\sum_{e\in\E_D^+,\,e^+\in\partial_aD}J_e.
\end{align}
Indeed, each segment contributes $J_e$ at its initial endpoint $e^-$. If its terminal endpoint $e^+$ also belongs to $\V\cap D$, the two contributions cancel. Thus only the segments ending at $\partial_aD$ remain in the last sum. It then follows from \eqref{eq:flow-conservation-expanded} and \eqref{eq:reach} that
\begin{equation}\label{eq:floweq}
	\sum_{e\in\E_D^+,\,e^-=o}J_e=\sum_{e\in\E_D^+,\,e^+\in\partial_aD}J_e=1.
\end{equation}
Hence the current defines a unit flow from $o$ to $\partial_aD$. If several segments end at the same boundary point, we count each of them separately in the second sum.

Let $\Gamma_D$ be the set of all directed paths from $o$ to $\partial_aD$ along segments in $\E_D^+$. For each $\gamma\in\Gamma_D$, write
\[
 \gamma=(v_0,e_1,v_1,\ldots,e_N,v_N),\qquad v_0=o,\quad v_N\in\partial_aD,\quad N\geq1,
\]
where
\[
 e_j\in\E_D^+,\qquad e_j^-=v_{j-1},\qquad e_j^+=v_j,\qquad j=1,\ldots,N.
\]
By definition, no path in $\Gamma_D$ traverses a segment of zero current. Moreover, along each such path,
\[
g_D(v_0)>g_D(v_1)>\cdots>g_D(v_N)=0.
\]
In particular, no vertex occurs twice, so every path in $\Gamma_D$ is simple.

On the $j$th segment, the path $\gamma$ runs from $v_{j-1}$ to $v_j$ as the coordinate $x_{e_j}$ increases from $0$ to $\ell_{e_j}$. Since
\[
e_j(\ell_{e_j})=v_j=e_{j+1}(0), \qquad j=1,\ldots,N-1,
\]
the successive segments form a continuous path in $\overline D$.

We write $e\subset\gamma$ if $\gamma$ traverses the segment $e$ and $v\in\gamma$ if $\gamma$ passes through the vertex $v$. For a nonnegative measurable function $F$ on the retained segments, we define its integral along $\gamma\in\Gamma_D$ with respect to physical arc length by
\[
 \int_\gamma F\dd x:=\sum_{j=1}^N\int_0^{\ell_{e_j}}F_{e_j}\bigl(x_{e_j}\bigr)\dd x_{e_j}.
\]

Gu et al.\ \cite[Lemma~2.7]{GHHS} use a greedy algorithm to decompose a flow into paths.  For the path decomposition below, we follow the probabilistic construction of Lyons and Peres~\cite[Proposition~3.2]{LyonsPeres}.

\begin{lemma}\label{lem:flow}
The set $\Gamma_D$ is finite and admits a probability measure $\PP$ such that, for each $e\in\E_D^+$,
\begin{equation}\label{eq:marginal}
 \PP\bigl(\{\gamma\in\Gamma_D:e\subset\gamma\}\bigr)=J_e.
\end{equation}
For every nonnegative measurable function $F$ on the retained segments, the expectation $\EE$ with respect to $\PP$ satisfies
\begin{equation}\label{eq:flow-expectation-expanded}
 \EE\int_\gamma F\dd x=\sum_{e\in\E_D^+}J_e\int_eF\dd x.
\end{equation}
The derivatives in physical arc length also satisfy
\begin{equation}\label{eq:slope}
 |g_D'|\leq1\quad\text{on every retained segment.}
\end{equation}
\end{lemma}

\begin{proof}
Let $\alpha=(v_0,e_1,v_1,\ldots,e_N,v_N)$ be any finite directed path using segments of $\E_D^+$. By \eqref{eq:current-expanded},
\[
 g_D(v_{j-1})-g_D(v_j)=\ell_{e_j}J_{e_j}>0, \quad\forall\ 1\leq j\leq N.
\]
Consequently, for any $0\leq i<j\leq N$, we have $g_D(v_i)>g_D(v_j)$, which implies that $v_i\ne v_j$. Thus these $N+1$ vertices are distinct, and
\begin{equation}\label{eq:flow-path-bound}
 N+1\leq\#((\V\cap D)\cup\partial_aD).
\end{equation}
For a fixed $n$, there are at most $(\#\E_D^+)^n$ sequences of $n$ directed segments. Therefore
\[
 \#\Gamma_D\leq\sum_{n=1}^{\#((\V\cap D)\cup\partial_aD)-1}(\#\E_D^+)^n<\infty.
\]

For $v\in\V\cap D$, define
\[
 Q(v):=\sum_{e\in\E_D^+,\,e^-=v}J_e.
\]
By \eqref{eq:flow-conservation-expanded} and \eqref{eq:floweq}, we have $Q(o)=1$ and, for every $v\in(\V\cap D)\setminus\{o\}$,
\begin{equation}\label{eq:flow-q-balance}
Q(v)=\sum_{e\in\E_D^+,\,e^+=v}J_e.
\end{equation}
We now show that $\Gamma_D\ne\varnothing$. Since $Q(o)=1$, we can start at $o$ along a segment in $\E_D^+$. If we reach $v\in(\V\cap D)\setminus\{o\}$ along such a segment $e$,
then it follows from \eqref{eq:flow-q-balance} that
\[
 Q(v)=\sum_{f\in\E_D^+,\,f^+=v}J_f\geq J_e>0,
\]
so we can continue along another segment in $\E_D^+$. The bound \eqref{eq:flow-path-bound} forces this construction to end, and it cannot end at an internal vertex. Hence it reaches
$\partial_aD$, proving $\Gamma_D\ne\varnothing$.

For any finite directed path $\alpha$ as above, set
\[
 p_\alpha:=\prod_{f\in\alpha}\frac{J_f}{Q(f^-)}.
\]
The empty product is one. Every denominator is positive, since $Q(f^-)\geq J_f>0$. We use the notation
\[
\sum_{\alpha:x\leadsto\partial_aD}p_\alpha
:=\sum_{b\in\partial_aD}\sum_{\alpha:x\leadsto b}p_\alpha,
\]
where the inner sum runs over all directed paths from $x$ to $b$. We claim that
\begin{equation}\label{eq:flow-continuation}
	\sum_{\alpha:x\leadsto\partial_aD}p_\alpha=1
\end{equation}
for every $x\in\partial_aD$ and every $x\in\V\cap D$ with $Q(x)>0$.

If $x\in\partial_aD$, no directed segment starts at $x$. Thus the only path from $x$ to $\partial_aD$ is the empty path, whose weight is one. This proves \eqref{eq:flow-continuation} at every boundary point. We now proceed by induction over the interior vertices with $Q(x)>0$, in increasing order of $g_D(x)$. Fix such a vertex $x$ and suppose that \eqref{eq:flow-continuation} holds at every interior vertex $y$ with $Q(y)>0$ and $g_D(y)<g_D(x)$. For each $f\in\E_D^+$ with $f^-=x$, by \eqref{eq:current-expanded}, we have
\[
 g_D(f^+)=g_D(x)-\ell_fJ_f<g_D(x).
\]
If $f^+\in\V\cap D$, then $f^+\ne o$, since no directed segment ends at $o$. By \eqref{eq:flow-q-balance}, $Q(f^+)\geq J_f>0$. Hence the induction hypothesis applies at $f^+$. If
$f^+\in\partial_aD$, we have already proved
\eqref{eq:flow-continuation} there. In either case,
\[
\sum_{\beta:f^+\leadsto\partial_aD}p_\beta=1.
\] 
Every directed path $\alpha$ from $x$ to $\partial_aD$ consists of a first segment $f$ starting at $x$ and a directed path $\beta$ from $f^+$ to $\partial_aD$. By the definition of the path weights,
\[
p_\alpha=\frac{J_f}{Q(x)}p_\beta.
\]
Grouping the paths according to their first segment, we obtain
\begin{align*}
 \sum_{\alpha:x\leadsto\partial_aD}p_\alpha
 &=\sum_{f\in\E_D^+,\,f^-=x}\frac{J_f}{Q(x)}
      \underbrace{\sum_{\beta:f^+\leadsto\partial_aD}p_\beta}_{=1}\\
 &=\frac1{Q(x)}\sum_{f\in\E_D^+,\,f^-=x}J_f\\
 &=1.
\end{align*}
This completes the induction. There are finitely many vertices in $D$, so this induction proves \eqref{eq:flow-continuation} at every internal $x$ with $Q(x)>0$.

Starting at $o$, choose an outgoing segment $e$ at each reached internal vertex $v$ with probability $J_e/Q(v)$. For a path $\gamma\in\Gamma_D$ with segments $e_1,\ldots,e_N$, define
\begin{equation}\label{eq:flow-path-probability}
 \PP(\{\gamma\}):=
 \prod_{j=1}^N\frac{J_{e_j}}{Q(e_j^-)}=p_\gamma.
\end{equation}
Taking $x=o$ in \eqref{eq:flow-continuation}, we get
\[
 \sum_{\gamma\in\Gamma_D}\PP(\{\gamma\})=1.
\]
Thus $\PP$ is a probability measure on $\Gamma_D$. The probability that the chosen path traverses a segment $e\in\E_D^+$ is denoted by
\begin{equation}\label{eq:defofe}
	 \PP\{e\subset\gamma\}
	:=\PP\bigl(\{\gamma\in\Gamma_D:e\subset\gamma\}\bigr)
	=\sum_{\gamma\in\Gamma_D,\,e\subset\gamma}\PP(\{\gamma\}).
\end{equation}
Similarly, the probability that it visits a vertex $v$ is
\begin{equation}\label{eq:defofv}
	 \PP\{v\in\gamma\}
	:=\PP\bigl(\{\gamma\in\Gamma_D:v\in\gamma\}\bigr)
	=\sum_{\gamma\in\Gamma_D,\,v\in\gamma}\PP(\{\gamma\}).
\end{equation}

Fix $e\in\E_D^+$ and write $v=e^-$ and $w=e^+$. Let $\alpha:o\leadsto v$ run over all directed paths from $o$ to $v$. A complete path through $v$ consists of such an $\alpha$ followed
by a path from $v$ to $\partial_aD$. A complete path through $e$ consists of $\alpha$, then $e$, then a path from $w$ to $\partial_aD$. These decompositions are unique. Conversely, choose any directed paths $\alpha$ and $\beta$ with
\[
 \alpha:o\leadsto v,\qquad e:v\to w,\qquad\beta:w\leadsto b,\quad b\in\partial_aD.
\]
Since $g_D$ decreases along every directed segment,
\[
 g_D(z)\geq g_D(v)>g_D(w)\geq g_D(y),  \qquad z\in\alpha,\quad y\in\beta.
\]
Hence $\alpha$ and $\beta$ do not intersect. The values of $g_D$ inside $e$ lie strictly between $g_D(w)$ and $g_D(v)$, so $e$ meets $\alpha$ only at $v$ and $\beta$ only at $w$. The three parts therefore form a complete directed path without repeated vertices. For a continuation $\beta:v\leadsto b$, every point of $\alpha$ before $v$ has $g_D>g_D(v)$, while every point of $\beta$ after $v$ has $g_D<g_D(v)$. Thus these two paths share only $v$ and also concatenate to a complete path. Grouping the complete paths in \eqref{eq:defofe} and \eqref{eq:defofv}, and using \eqref{eq:flow-continuation} and  \eqref{eq:flow-path-probability}, we obtain
\begin{align*}
 \PP\{v\in\gamma\}
 &=\sum_{\gamma\in\Gamma_D,\,v\in\gamma}p_\gamma\\
 &=\sum_{\alpha:o\leadsto v}p_\alpha
      \sum_{\beta:v\leadsto\partial_aD}p_\beta\\
 &=\sum_{\alpha:o\leadsto v}p_\alpha.
\end{align*}
Similarly,
\begin{align}\label{eq:flow-transition2}
 \nonumber\PP\{e\subset\gamma\}
 &=\sum_{\gamma\in\Gamma_D,\,e\subset\gamma}p_\gamma\\
 \nonumber&=\sum_{\alpha:o\leadsto v}p_\alpha\frac{J_e}{Q(v)}
      \sum_{\beta:w\leadsto\partial_aD}p_\beta\\
 &=\PP\{v\in\gamma\}\frac{J_e}{Q(v)}.
\end{align}

We next prove \eqref{eq:marginal}. Since every path in $\Gamma_D$ starts at $o$, we have $\PP\{o\in\gamma\}=1$. Applying \eqref{eq:flow-transition2} to a segment $e$ starting at $o$, and using $Q(o)=1$, we deduce that
\[
 \PP\{e\subset\gamma\}=1\cdot\frac{J_e}{Q(o)}=J_e.
\]
Now let $v\in(\V\cap D)\setminus\{o\}$ with $Q(v)>0$. Suppose $\PP\{f\subset\gamma\}=J_f$ is known for every segment entering $v$. Since $v\ne o$, every path through $v$ reaches it along a segment $f$ with $f^+=v$. Since a path cannot use two different incoming segments at $v$, the paths through $v$ split into disjoint groups according to the segment by which they enter $v$. Using \eqref{eq:flow-q-balance}, \eqref{eq:defofe}, and \eqref{eq:defofv}, we obtain
\begin{align}\label{eq:inv}
 \nonumber\PP\{v\in\gamma\}&=\sum_{f\in\E_D^+,\,f^+=v}
       \sum_{\gamma\in\Gamma_D,\,f\subset\gamma}\PP(\{\gamma\})\\
  \nonumber     &=\sum_{f\in\E_D^+,\,f^+=v}\PP\{f\subset\gamma\}\\
       &=\sum_{f\in\E_D^+,\,f^+=v}J_f=Q(v).
\end{align}
Hence, for $e\in\E_D^+$ with $e^-=v$, it follows from \eqref{eq:flow-transition2} and \eqref{eq:inv} that
\[
 \PP\{e\subset\gamma\}=\PP\{v\in\gamma\}\frac{J_e}{Q(v)}=Q(v)\frac{J_e}{Q(v)}=J_e.
\]
Every segment in $\E_D^+$ can be reached from $o$ along directed segments. Indeed, if $v\ne o$ and $Q(v)>0$, then \eqref{eq:flow-q-balance} supplies a positive incoming segment at $v$. Following such segments backwards strictly increases $g_D$. This tracing cannot continue indefinitely by \eqref{eq:flow-path-bound}, and it cannot stop at an internal vertex other than $o$ by \eqref{eq:flow-q-balance}. It must therefore reach $o$. We start with the segments leaving $o$. Whenever all incoming probabilities at a vertex are known, the same calculation determines all outgoing probabilities. Since $D$ is finite and $g_D$ strictly decreases along directed segments, this recursion proves \eqref{eq:marginal} for every $e\in\E_D^+$.

Using the definition of the path integral and \eqref{eq:marginal}, we next obtain
\begin{align*}
 \EE\int_\gamma F\dd x
 &=\sum_{\gamma\in\Gamma_D}\PP(\{\gamma\})
       \sum_{e\subset\gamma}\int_eF\dd x\\
 &=\sum_{e\in\E_D^+}
   \left(\sum_{\gamma\in\Gamma_D,\,e\subset\gamma}
                 \PP(\{\gamma\})\right)\int_eF\dd x\\
 &=\sum_{e\in\E_D^+}J_e\int_eF\dd x.
\end{align*}
Finally, by \eqref{eq:marginal} and \eqref{eq:defofe}, we know $0<J_e\leq1$ on $\E_D^+$. This, together with \eqref{eq:current-expanded}, implies
\[
 |g_D'|=
 \begin{cases}
 J_e\leq1, & e\in\E_D^+,\\
 0, & J_e=0,
 \end{cases}
\]
which proves \eqref{eq:slope}.
\end{proof}

In the electrical network interpretation, $g_D$ is the voltage, $J_e$ is the current in the direction from $e^-$ to $e^+$, and $\ell_e$ is the resistance of the segment.

\begin{example}
The retained graph has five original vertices and two artificial boundary points:
\[
 \V\cap D=\{o,w,a,c,v\},\qquad \partial_aD=\{b,d\}.
\]
Write $xy$ for the segment joining $x$ and $y$, and take
\[
 \mathcal S_D=\{ow,oa,oc,av,cv,vb,vd,ac\}.
\]
Define $g\in C(\overline D)$ to be affine on each segment, with vertex values
\[
 g(o)=g(w)=3,\qquad g(a)=g(c)=2,\qquad g(v)=1,\qquad g(b)=g(d)=0.
\]
We will verify that $g=g_D$. The chosen physical lengths and the values of $J_e$, calculated as in \eqref{eq:current-expanded}, are listed below:
\[
 \renewcommand{\arraystretch}{1.5}
 \begin{array}{c|cccccccc}
 e      &ow&oa&oc&av&cv&vb&vd&ac\\ \hline
 \ell_e &1&\frac53&\frac52&\frac53&\frac52&\frac32&3&1\\
 J_e    &0&\frac35&\frac25&\frac35&\frac25&\frac23&\frac13&0
 \end{array}
\]
Since $g=0$ on $\partial_aD$, we have $g\in H^1_0(D)$. Using \eqref{eq:outde}, we obtain the Kirchhoff sums
\[
 \begin{aligned}
 \mathcal K(g)(o)&=\frac35+\frac25=1,
 &\mathcal K(g)(w)&=0,\\
 \mathcal K(g)(a)&=\frac35-\frac35=0,
 &\mathcal K(g)(c)&=\frac25-\frac25=0,\quad
 \mathcal K(g)(v)=\frac23+\frac13-\frac35-\frac25=0.
 \end{aligned}
\]
Since $g''=0$ on each segment and every $\varphi\in H^1_0(D)$ vanishes on $\partial_aD$, it follows from \eqref{eq:graph-integration-by-parts} that $\mathfrak a_D(g,\varphi)=\varphi(o)$. By uniqueness, $g=g_D$. We henceforth use $g_D$, with $h_D=g_D(o)=3$.

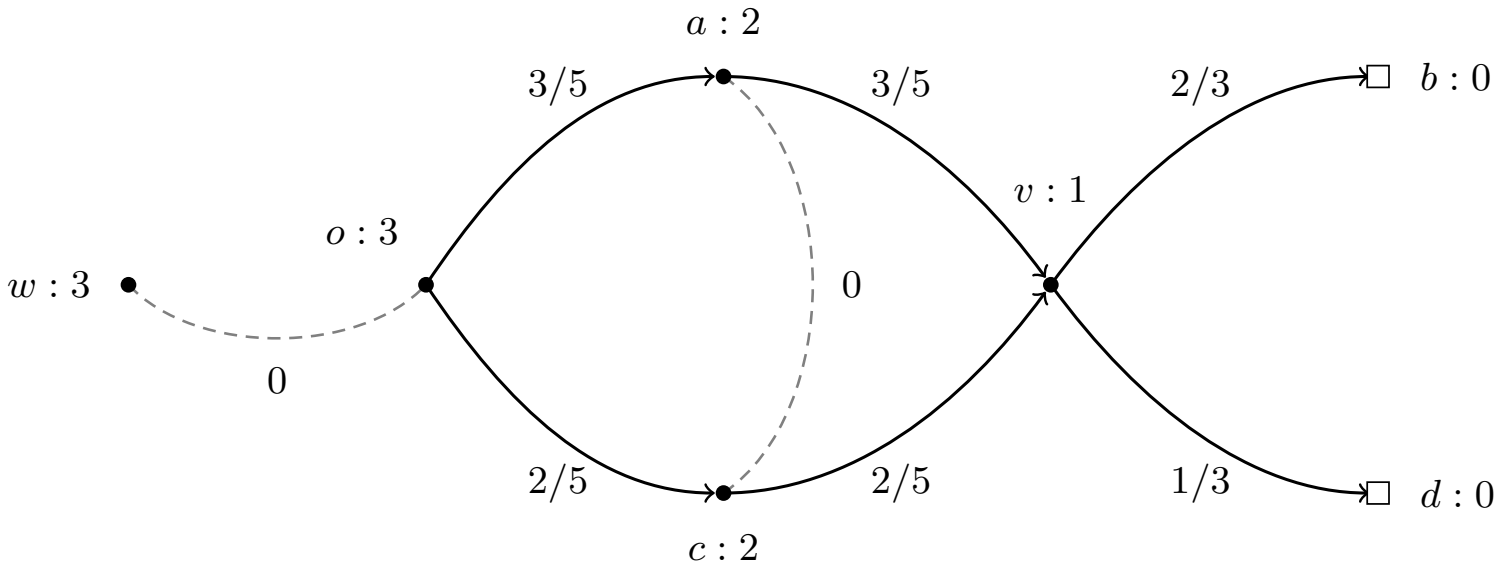
\begin{figure}[htbp]
\centering
\scalebox{0.82}{%
\begin{tikzpicture}[
 x=1.2cm,y=1.2cm,
 every node/.style={font=\small},
 current/.style={->,line width=.7pt,shorten >=2pt},
 zero/.style={densely dashed,gray,line width=.6pt}
]
\coordinate (w) at (-2,0);
\coordinate (o) at (0,0);
\coordinate (a) at (2,1.4);
\coordinate (c) at (2,-1.4);
\coordinate (v) at (4.2,0);
\coordinate (b) at (6.4,1.4);
\coordinate (d) at (6.4,-1.4);
\draw[current] (o) .. controls (.55,.82) and (1.15,1.4) ..
 (a) node[pos=.5,above=3pt] {$3/5$};
\draw[current] (a) .. controls (2.85,1.4) and (3.6,.82) ..
 (v) node[pos=.5,above=3pt] {$3/5$};
\draw[current] (o) .. controls (.55,-.82) and (1.15,-1.4) ..
 (c) node[pos=.5,below=3pt] {$2/5$};
\draw[current] (c) .. controls (2.85,-1.4) and (3.6,-.82) ..
 (v) node[pos=.5,below=3pt] {$2/5$};
\draw[current] (v) .. controls (4.8,.82) and (5.55,1.4) ..
 (b) node[pos=.5,above=3pt] {$2/3$};
\draw[current] (v) .. controls (4.8,-.82) and (5.55,-1.4) ..
 (d) node[pos=.5,below=3pt] {$1/3$};
\draw[zero] (w) .. controls (-1.55,-.48) and (-.45,-.48) ..
 (o) node[pos=.5,below=3pt,text=black] {$0$};
\draw[zero] (a) .. controls (2.8,.85) and (2.8,-.85) ..
 (c) node[pos=.5,right=3pt,text=black] {$0$};
\foreach \vertexname in {w,o,a,c,v}
 {\fill (\vertexname) circle (1.8pt);}
\node[rectangle,draw,fill=white,minimum size=5pt,inner sep=0pt] at (b) {};
\node[rectangle,draw,fill=white,minimum size=5pt,inner sep=0pt] at (d) {};
\node[anchor=east] at (-2.15,0) {$w:3$};
\node[anchor=south east] at (-.08,.17) {$o:3$};
\node[anchor=south] at (2,1.58) {$a:2$};
\node[anchor=north] at (2,-1.58) {$c:2$};
\node[anchor=south] at (4.2,.45) {$v:1$};
\node[anchor=west] at (6.58,1.4) {$b:0$};
\node[anchor=west] at (6.58,-1.4) {$d:0$};
\end{tikzpicture}%
}
\caption{A domain with seven marked points. Point labels give the name and the value of $g_D$; segment labels give $J_e$. Solid arrows show the directions of positive flow, and dashed curves have zero flow. The squares mark $\partial_aD=\{b,d\}$.}
\label{fig:current-paths}
\end{figure}

The sums of outgoing flow are
\[
 Q(o)=Q(v)=1,\qquad Q(a)=\frac35,\qquad Q(c)=\frac25,\qquad Q(w)=0.
\]
At $a$ and $c$, the only outgoing segments with $J_e>0$ are $av$ and $cv$, respectively, so these choices have probability one. At $o$, the choices $oa,oc$ have probabilities $3/5,2/5$; at $v$, the choices $vb,vd$ have probabilities $2/3,1/3$. Consequently, $\Gamma_D=\{\gamma_1,\gamma_2,\gamma_3,\gamma_4\}$, with the following directed paths, probabilities, and physical lengths:
\[
 \renewcommand{\arraystretch}{1.5}
 \begin{array}{c|c|c|c}
 &\text{directed path}&\PP(\{\gamma\})&\displaystyle\int_\gamma1\dd x\\ \hline
 \gamma_1&o\to a\to v\to b&\frac35\cdot\frac23=\frac25&\frac{29}6\\
 \gamma_2&o\to a\to v\to d&\frac35\cdot\frac13=\frac15&\frac{19}3\\
 \gamma_3&o\to c\to v\to b&\frac25\cdot\frac23=\frac4{15}&\frac{13}2\\
 \gamma_4&o\to c\to v\to d&\frac25\cdot\frac13=\frac2{15}&8
 \end{array}
\]
Their probabilities sum to one:
\[
 \sum_{\gamma\in\Gamma_D}\PP(\{\gamma\})= \frac25+\frac15+\frac4{15}+\frac2{15}=1.
\]
Neither $ow$ nor $ac$ occurs in these paths. For example, the geometric path $o\to a\to c\to v\to b$ is excluded from $\Gamma_D$ because it traverses $ac$, where $J_{ac}=0$.

We can now check \eqref{eq:marginal} on every segment in $\E_D^+=\{oa,oc,av,cv,vb,vd\}$:
\[
 \begin{aligned}
 \PP\{oa\subset\gamma\}=\PP\{av\subset\gamma\}&=\frac25+\frac15=\frac35, 
   \quad&\PP\{vb\subset\gamma\}=\frac25+\frac4{15}=\frac23,\\  
 \PP\{oc\subset\gamma\}=\PP\{cv\subset\gamma\}&=\frac4{15}+\frac2{15}=\frac25,
 \quad&\PP\{vd\subset\gamma\}=\frac15+\frac2{15}=\frac13.
 \end{aligned}
\]
For any nonnegative measurable $F$, we have
\[
 \begin{aligned}
 \EE\int_\gamma F\dd x
 =\frac35\left(\int_{oa}F\dd m+\int_{av}F\dd m\right)
   +\frac25\left(\int_{oc}F\dd m+\int_{cv}F\dd m\right)+\frac23\int_{vb}F\dd m+\frac13\int_{vd}F\dd m,
 \end{aligned}
\]
which is \eqref{eq:flow-expectation-expanded} for this graph. In particular, taking $F=1$, we can make the numerical check
\[
 \begin{aligned}
 \EE\int_\gamma1\dd x
 &=\frac25\cdot\frac{29}6+\frac15\cdot\frac{19}3
   +\frac4{15}\cdot\frac{13}2+\frac2{15}\cdot8=6,\\
 \sum_{e\in\E_D^+}J_e\ell_e&=2+2+1+1=6.
 \end{aligned}
\]
Finally,
\[
 \|g_D'\|_{L^\infty(D)}=\max_{e\in\mathcal S_D}J_e=\frac23<1,
\]
verifying \eqref{eq:slope}.

In Figure~\ref{fig:current-paths}, the leftmost segment $e=ow$ ends at the degree-one vertex $w\ne o$. By \eqref{eq:green-source-flux},
\[
\partial_{\nu_e}g_D(w)=0.
\]
As $g_D$ is affine on $e$ and the other endpoint of $e$ is $o$, we have $g_D=h_D$ throughout $e$. Thus the contribution of $e$ to $M_D$ is
\[
\int_e\sigma g_D^q\,\dd m=h_D^q\int_e\sigma\,\dd m.
\]
However, $J_e=0$, so no path in $\Gamma_D$ traverses $e$. Consequently, the path average in
\eqref{eq:flow-expectation-expanded} does not include this contribution.
\end{example}

\subsection{Uniform upper bounds for nonlinear Green energy}
Throughout this subsection, we assume that $\sigma\geq0$ is continuous on each closed edge and $\sigma\not\equiv0$. Let $\{D_n\}$ be an increasing sequence of admissible finite
domains such that
\[
o\in D_1,\qquad \bigcup_{n=1}^\infty D_n=\G.
\]
By compactness, every fixed finite path and every closed edge segment lie in $D_n$ for all sufficiently large $n$.

We first relate the nonlinear Green energy to the value of the Green function at its pole on each finite admissible domain. The following calculation is a weak, edgewise version of the identity in \cite[Lemma~4.1]{GV}.

\begin{lemma}\label{lem:picone}
If $u>0$ is a weak supersolution of \eqref{eq:problem}, then
\begin{equation}\label{eq:picone}
 M_D\leq\frac q{q-1}\left(\frac{h_D}{u(o)}\right)^{q-1}.
\end{equation}
\end{lemma}
\begin{proof}
Let $w=g_D/u$. Since $\min_{\overline D}u>0$, we have $w\in H^1_0(D)$ and $w\geq0$ on $\overline D$. For $\varepsilon>0$ and $t\geq0$, set
\[
 A_\varepsilon(t)=(t+\varepsilon)^{q-1}-\varepsilon^{q-1},\qquad B_\varepsilon(t)=q\int_0^t s(s+\varepsilon)^{q-2}\dd s.
\]
These functions are nonnegative, vanish at zero, and satisfy
\[
 A_\varepsilon'(t)=(q-1)(t+\varepsilon)^{q-2}>0,\qquad
 B_\varepsilon'(t)=qt(t+\varepsilon)^{q-2}\geq0.
\]
For fixed $\varepsilon$, it is easy to check that $A_\varepsilon(w),B_\varepsilon(w)$ belong to $H^1_0(D)$.

Since $g_D=uw$, on each retained segment, we obtain almost everywhere
	\begin{align}\label{eq:picone-identity}
		\nonumber&\frac q{q-1}g_D'\bigl(A_\varepsilon(w)\bigr)'
		-u'\bigl(B_\varepsilon(w)\bigr)'\\
		\nonumber&\quad=qg_D'(w+\varepsilon)^{q-2}w'
		-qu'w(w+\varepsilon)^{q-2}w'\\
		\nonumber&\quad=q(w+\varepsilon)^{q-2}(g_D'-u'w)w'\\
		&\quad=qu(w+\varepsilon)^{q-2}|w'|^2\geq0.
	\end{align}
Integrating \eqref{eq:picone-identity} on each retained segment and summing, we deduce
\begin{align*}
	&\frac q{q-1}\mathfrak a_D\bigl(g_D,A_\varepsilon(w)\bigr)
	-\mathfrak a_D\bigl(u,B_\varepsilon(w)\bigr)\\
	&\quad=\sum_{I\in\mathcal S_D}\int_I
	\left[
	\frac q{q-1}g_D'\bigl(A_\varepsilon(w)\bigr)'
	-u'\bigl(B_\varepsilon(w)\bigr)'
	\right]\dd m\\
	&\quad=q\int_Du(w+\varepsilon)^{q-2}|w'|^2\dd m
	\geq0.
\end{align*}
Thus,
\[
\mathfrak a_D\bigl(u,B_\varepsilon(w)\bigr)
\leq\frac q{q-1}
\mathfrak a_D\bigl(g_D,A_\varepsilon(w)\bigr).
\]
Testing \eqref{eq:weak} with the zero extension of $B_\varepsilon(w)$ and \eqref{eq:finite-green} with $A_\varepsilon(w)$, we have
\begin{align}\label{eq:dct}
	\int_D\sigma u^qB_\varepsilon(w)\dd m
	\nonumber&\leq\mathfrak a_D\bigl(u,B_\varepsilon(w)\bigr)\\
	\nonumber&\leq\frac q{q-1}
	\mathfrak a_D\bigl(g_D,A_\varepsilon(w)\bigr)\\
	&=\frac q{q-1}A_\varepsilon(w(o)).
\end{align}

To pass to the limit, note that for $s\geq0$ and $0<\varepsilon\leq1$,
\[
 0\leq qs(s+\varepsilon)^{q-2}
 =q\frac{s}{s+\varepsilon}(s+\varepsilon)^{q-1}
 \leq q(s+1)^{q-1}.
\]
By dominated convergence in the definition of $B_\varepsilon$, for every $t\geq0$, we have
\[
 A_\varepsilon(t)\longrightarrow t^{q-1},\qquad
 B_\varepsilon(t)\longrightarrow q\int_0^t s^{q-1}\dd s=t^q
 \quad\text{as }\varepsilon\downarrow0.
\]
Moreover,
\[
 0\leq B_\varepsilon(w)
 \leq\bigl(1+\|w\|_{L^\infty(D)}\bigr)^q.
\]
Since $\sigma u^q\in L^1(D)$, dominated convergence in \eqref{eq:dct} yields
\begin{equation*}
 M_D=\int_D\sigma g_D^q\dd m
  =\int_D\sigma u^qw^q\dd m\\\leq\frac q{q-1}w(o)^{q-1}\\=\frac q{q-1}\left(\frac{h_D}{u(o)}\right)^{q-1}.
\end{equation*}
\end{proof}

The uniform bound for $M_{D}$ in Lemma~\ref{lem:picone} also bounds $h_{D}$ through the slope estimate \eqref{eq:slope}. The latter bound will be used in the companion work \cite{PartII} to construct a finite minimal Green kernel.

\begin{proposition}\label{prop:upper}
If \eqref{eq:problem} admits a nonzero nonnegative weak supersolution, then along every exhaustion as above,
\begin{equation}\label{eq:upper}
	\sup_{n\geq1}h_{D_n}<\infty,\qquad \sup_{n\geq1}M_{D_n}<\infty.
\end{equation}
\end{proposition}
\begin{proof}
By Lemma~\ref{lem:positive}, the supersolution $u$ is strictly positive. By \eqref{eq:picone}, for any admissible exhaustion $\{D_n\}$, we have
\begin{equation}\label{eq:hmupper}
	M_{D_n}\leq\frac{q}{q-1}\left(\frac{h_{D_n}}{u(o)}\right)^{q-1}:=C_uh_{D_n}^{q-1},
\end{equation} 
where $C_u=q u(o)^{1-q}/(q-1)$.  Fix a closed edge segment $K$ of an edge such that $b:=\int_K\sigma\dd m>0$. Let $a$ be one of the endpoints of $K$ and choose a finite path $\gamma$ from $o$ to $a$. Put
\[
L:=\operatorname{length}(\gamma)+m(K).
\]
For every $x\in K$, we can reach $x$ from $o$ by following $\gamma$ to $a$ and then moving along $K$ from $a$ to $x$. The physical length of this path is at most $L$. Since $\gamma\cup K$ is compact, there exists $n_0\geq1$ such that
\[
\gamma\cup K\subset D_n,\quad \forall\ n\geq n_0.
\]

Fix $n\geq n_0$. Integrating $g_{D_n}'$ along each segment of $\gamma$ and using the slope estimate \eqref{eq:slope}, we have
\begin{align*}
	|g_{D_n}(x)-h_{D_n}|
	&\leq |g_{D_n}(x)-g_{D_n}(a)|
	+|g_{D_n}(a)-g_{D_n}(o)|\\
	&\leq\int_K|g_{D_n}'|\dd m
	+\int_\gamma|g_{D_n}'|\dd m\\
	&\leq m(K)+\operatorname{length}(\gamma)=L
\end{align*}
for every $x\in K$, where we used $g_{D_n}(o)=h_{D_n}$ in the first inequality. Combining this estimate with the nonnegativity of $g_{D_n}$, we have
\begin{equation*}
	g_{D_n}(x)\geq\max\{h_{D_n}-L,0\}	=(h_{D_n}-L)_+,	\quad\forall\ x\in K.
\end{equation*}
Since $K\subset D_n$ and $\sigma\geq0$, it follows from \eqref{eq:hmupper} that
\begin{align*}
 C_uh_{D_n}^{q-1}\geq M_{D_n}
 &\geq\int_K\sigma g_{D_n}^q\dd m\\
 &\geq\int_K\sigma(h_{D_n}-L)_+^q\dd m\\
 &=(h_{D_n}-L)_+^q\int_K\sigma\dd m\\
 &=b(h_{D_n}-L)_+^q.
\end{align*}
If $h_{D_n}\geq2L$, division by $h_{D_n}^{q-1}$ yields $h_{D_n}\leq 2^q C_u/b$. The constants $C_u$, $b$, and $L$ are independent of $n$, so $h_{D_n}\leq\max\{2L,2^q C_u/b\}$ for all sufficiently large $n$. Since the remaining finitely many terms are finite, we have $\sup_{n\geq1}h_{D_n}<\infty$. Finally, \eqref{eq:hmupper} gives the uniform bound of $M_{D_n}$.
\end{proof}

Extend each $g_{D_n}$ by zero outside $D_n$. By Lemma~\ref{lem:finite-green-properties}\ref{it:green-domain-order} and \eqref{eq:finite-green-maximum}, for any $x\in\G$ and $n\geq n_0$
\[
 0\leq g_{D_n}(x)\leq g_{D_{n+1}}(x)\leq \sup_n h_{D_n}<\infty.
\]
We therefore define the pointwise limit
\[
 g_o(x):=\lim_{n\to\infty}g_{D_n}(x), \quad\forall\ x\in\G.
\]
Since $\sigma g_{D_n}^q\uparrow\sigma g_o^q$ and $M_{D_n}\leq C$ by Proposition~\ref{prop:upper}, monotone convergence gives
\begin{equation*}
 \int_\G\sigma g_o^q\dd m=\lim_{n\to\infty}M_{D_n}\leq C<\infty.
\end{equation*}
The companion paper \cite{PartII} constructs the full kernel with two variable arguments and its potential operator.

\subsection{From path voltages to relative capacity}\label{subs:path-capacity}

We now impose the adapted geometry of Theorem~\ref{thm:adapted}. Write
$B_r=B_\rho(o,r)$, $\dd\nu=\sigma\dd m$, and $V_\nu(r)=\nu(B_r)$. The energy remains the physical energy $\int|\varphi'|^2\dd m$.

We integrate by parts on a truncated interval and then apply the Cauchy-Schwarz inequality on the full interval. For paths ending at zero, this improves the constant in \cite[Lemma~6.2]{GHHS} from $(q-1)/(4\log 2)$ to $(q-1)/2$.

\begin{lemma}\label{lem:hardy}
Let $0<L<\infty$ and let $v:[0,L]\to[0,\infty)$ be absolutely continuous, positive on $[0,L)$, with $v(L)=0$ and $-v'>0$ almost everywhere. For $q>1$,
\begin{equation}\label{eq:hardy}
 \int_0^L\frac{v(s)^q}{-v'(s)}\dd s \geq \frac{q-1}{2}\int_0^L s v(s)^{q-1}\dd s.
\end{equation}
\end{lemma}
\begin{proof}
Write 
$$A=\int_0^L \frac{v^q}{-v'}\dd s,\qquad B=\int_0^L s v^{q-1}\dd s.$$
Since $v$ is decreasing and continuous,
\[
 0<B\leq\int_0^L s v(0)^{q-1}\dd s=\frac{L^2v(0)^{q-1}}2<\infty.
\]
If $A=\infty$, the inequality follows. For $T<L$, by integration by parts, we have
\[
 \int_0^T s^2v^{q-2}(-v')\dd s=\frac{2\int_0^T s v^{q-1}\dd s-T^2v(T)^{q-1}}{q-1}.
\]
The chain rule is valid on $[0,T]$ because $v$ is positive there. Let $T\uparrow L$. By monotone convergence on the left and $T^2v(T)^{q-1}\to0$ on the right, we conclude
\[
 \int_0^L s^2v^{q-2}(-v')\dd s=\frac{2B}{q-1}.
\]
Finally, it follows from Cauchy-Schwarz that
\begin{equation*}
 B^2
 =\left(\int_0^L
      \sqrt{\frac{v^q}{-v'}}\sqrt{s^2v^{q-2}(-v')}\dd s\right)^2\leq A\int_0^L s^2v^{q-2}(-v')\dd s
 =\frac{2AB}{q-1}.
\end{equation*}
Since $B>0$, division by $B$ proves \eqref{eq:hardy}.
\end{proof}

On a metric graph, we parametrize each path $\gamma$ by adapted arc length from $o$. If $\gamma$ first meets the sphere $\{d_o=r\}$ at $\gamma(s)$, then
\[
r=d_o(\gamma(s))\leq s.
\]
This observation proves \eqref{eq:path-first-rad} directly and simplifies the first-exit argument on vertices in \cite[Lemma~6.3 and Proposition~6.8]{GHHS}.

\begin{proposition}\label{prop:lower}
Let $R$ be a regular radius, $D=B_R$, and $g_R=g_D(o,\cdot)$. For every $q>1$,
\begin{equation} \label{eq:finite-cap}
	 M_R:=\int_{B_R}\sigma g_R^q\dd m\geq c_H(q)\int_0^R
	r\,\Cap_{B_R}(\overline B_r)^{1-q}\dd r,\qquad c_H(q)=\frac{q-1}{2},
\end{equation}
\begin{equation} \label{eq:finite-volume}
	M_R\geq C_q\int_0^R
	\frac{r^{2q-1}}{V_\nu(r)^{q-1}}\dd r,
	\qquad C_q=\frac{(q-1)^{2q-1}}{2q^{2q}}.
\end{equation}
The constant $c_H(q)$ in \eqref{eq:finite-cap} is optimal, as shown in Proposition~\ref{prop:sharp-capacity}.
\end{proposition}
\begin{proof}
We divide the proof into four parts.

\smallskip
\emph{Part I. Parametrization of the directed paths.}
Fix a directed path $\gamma=(e_1,\ldots,e_N)\in\Gamma_{B_R}$ from $o$ to $\partial_aB_R$. Along this path, we traverse each segment $e_j\in\E_R^+$ from $e_j^-$ to $e_j^+$. In particular, $g_R$ decreases strictly along $\gamma$. We take expectations over $\Gamma_{B_R}$ with respect to the probability measure $\PP$ in Lemma~\ref{lem:flow}.

Recall from Subsection~\ref{subs:directed-paths} that on each segment $e$, we measure the physical arc length $x_e$ from $e^-$, so that $x_e=0$ at $e^-$ and $x_e=\ell_e$ at $e^+$. The coordinate $x_e$ may increase in the direction opposite to that of the original edge coordinate. More precisely, if $e$ corresponds to the interval $[a_e,b_e]$ in the original
coordinate $t$, then $\ell_e=b_e-a_e$ and
\[
 x_e=
 \begin{cases}
 t-a_e,&e^-\text{ has original coordinate }a_e,\\
 b_e-t,&e^-\text{ has original coordinate }b_e.
 \end{cases}
\]
We also write the density $k_e$ in terms of $x_e$. Denote by $k_e^{\mathrm{old}}$ its expression in the original
coordinate. Then
\[
 \widetilde k_e(x_e)=
 \begin{cases}
 k_e^{\mathrm{old}}(a_e+x_e),&e^-\text{ has original coordinate }a_e,\\
 k_e^{\mathrm{old}}(b_e-x_e),&e^-\text{ has original coordinate }b_e.
 \end{cases}
\]
We make the same change of coordinate for $\sigma$, $g_R$ and the test functions that appear below. This change preserves the values of these functions at each point, their integrals with respect to physical arc length, and the inequality $k^2\leq\sigma$. For simplicity, we continue to write $k_e$ for $\widetilde k_e$. When there is no ambiguity about the segment, we write $x=x_e$ and $k=k_e(x_e)$.

We now parametrize $\gamma$ by adapted arc length from $o$. For a point with coordinate $x_{e_j}$ on the $j$th segment, its adapted arc length from $o$ along $\gamma$ is
\[
 s=\sum_{i=1}^{j-1}\int_0^{\ell_{e_i}}k_{e_i}(t)\dd t+\int_0^{x_{e_j}}k_{e_j}(t)\dd t,
\]
where the sum is zero when $j=1$. In particular, the total adapted length of $\gamma$ is
\[L_\gamma=\sum_{i=1}^N\int_0^{\ell_{e_i}}k_{e_i}(t)\dd t.\]
Since $k_e>0$ on each segment, $s$ increases strictly as we move along $\gamma$ from $o$ to $\partial_aB_R$. We can therefore write
\[
 \gamma:[0,L_\gamma]\longrightarrow\overline{B}_R,\qquad  \gamma(0)=o,\qquad \gamma(L_\gamma)\in\partial_aB_R.
\]

Set
\[
 v_\gamma(s)=g_R(\gamma(s)),\qquad
 \lambda_\gamma(s)=-v_\gamma'(s).
\]
Whenever $\gamma(s)$ lies in the interior of a segment $e$, we have
\[
 \frac{\dd s}{\dd x_e}=k_e(x_e)>0.
\]
On the other hand, by \eqref{eq:current-expanded}, the derivative of $g_R$ with respect to this directed coordinate is $-J_e$. Hence, it follows from the chain rule that
\begin{equation}\label{eq:path-speed-expanded}
 v_\gamma'(s)=\frac{\dd}{\dd s}g_R(e(x_e(s)))
   =(-J_e)\frac{\dd x_e}{\dd s}
   =-\frac{J_e}{k_e(x_e(s))},
\end{equation}
which implies
\begin{equation}\label{eq:path-speed-expanded2}
	 \lambda_\gamma(s)=-v_\gamma'(s)
	=\frac{J_e}{k_e(x_e(s))}>0,
	\qquad \dd s=k_e(x_e)\dd x_e.
\end{equation}

Since $\gamma$ consists of finitely many segments and $k_e$ is continuous and strictly positive on each closed segment, there exist constants $c_\gamma,C_\gamma>0$ such that
\[
c_\gamma\leq k_e(x_e)\leq C_\gamma,\qquad 0\leq x_e\leq\ell_e,\quad e\subset\gamma.
\]
Thus the change of variables between $x_e$ and $s$ is valid on each segment. Moreover, by \eqref{eq:path-speed-expanded}, $v_\gamma$ has a bounded derivative in the interior of each segment. Since $v_\gamma$ is continuous at the finitely many vertices along $\gamma$, it is absolutely continuous on $[0,L_\gamma]$. At these vertices, the two one-sided derivatives of $v_\gamma$ need not agree. These parameter values form a finite set. 

Finally, $\gamma(s)\in B_R$ for every $0\leq s<L_\gamma$, since no directed segment starts at a boundary point. By the strict positivity of $g_R$ in $B_R$, its zero boundary values and \eqref{eq:path-speed-expanded2}, we have
\begin{equation}\label{eq:path-speed-expanded3}
 v_\gamma(s)>0,\quad\forall\ 0\leq s<L_\gamma,\qquad
 v_\gamma(L_\gamma)=0,\qquad
 -v_\gamma'=\lambda_\gamma>0\quad\text{almost everywhere on }(0,L_\gamma).
\end{equation}
Thus $v_\gamma$ satisfies the hypotheses of Lemma~\ref{lem:hardy}. By \eqref{eq:flow-expectation-expanded} and \eqref{eq:path-speed-expanded2}, we obtain
\begin{align} \label{eq:path-energy}
 \EE\int_0^{L_\gamma}\frac{v_\gamma^q}{\lambda_\gamma}\dd s
\nonumber &=\sum_{e\in\E_R^+}J_e
       \int_e\frac{g_R^q}{J_e/k_e}\,k_e\dd x\notag\\
 &=\sum_{e\in\E_R^+}\int_e k_e^2g_R^q\dd x
 \leq\int_{B_R}\sigma g_R^q\dd m=M_R.
\end{align}
Both the inequality $k^2\leq\sigma$ and the possible inactive edges are used in the last line. It then follows from Lemma~\ref{lem:hardy} path by path that
\begin{equation}\label{eq:expected-hardy}
 M_R\geq c_H(q)\EE\int_0^{L_\gamma}
 s v_\gamma(s)^{q-1}\dd s,
\end{equation}
where $c_H(q)=(q-1)/2$.

\smallskip
\emph{Part II. First hitting of an inner sphere.}
Fix $\gamma\in\Gamma_{B_R}$. Since we parametrize $\gamma$ by adapted arc length, the length of the portion of $\gamma$ between $\gamma(s)$ and $\gamma(t)$ is $|s-t|$. Thus, for
any $s,t\in[0,L_\gamma]$, we have
\[
|d_o(\gamma(s))-d_o(\gamma(t))|\leq d_\rho(\gamma(s),\gamma(t))\leq|s-t|.
\]
In particular, the function $s\mapsto d_o(\gamma(s))$ is continuous on $[0,L_\gamma]$. Taking $t=0$, we also have
\begin{equation}\label{eq:keypoint}
	d_o(\gamma(s))\leq s,\qquad 0\leq s\leq L_\gamma.
\end{equation}
Since $\gamma(L_\gamma)\in\partial_aB_R$, it follows that
\[
R=d_o(\gamma(L_\gamma))\leq L_\gamma.
\]

For each $0<r<R$, define
\[
 T_r(\gamma)=\min\{s:d_o(\gamma(s))=r\},\qquad Z_r(\gamma)=v_\gamma(T_r(\gamma)).
\]
Here $T_r(\gamma)$ denotes the first time that $\gamma$ meets the sphere $\{d_o=r\}$, and $Z_r(\gamma)$ is the value of $g_R$ at this point. Indeed, since
\[
d_o(\gamma(0))=0<r<R=d_o(\gamma(L_\gamma)),
\]
the intermediate value theorem ensures that $\gamma$ meets the sphere $\{d_o=r\}$. By continuity, the set of all such times is a nonempty compact subset of $[0,L_\gamma]$. Hence its minimum exists and satisfies
\begin{equation}\label{eq:first-hit}
	0<T_r(\gamma)<L_\gamma.
\end{equation}
By \eqref{eq:path-speed-expanded3}, we obtain $Z_r(\gamma)=v_\gamma(T_r(\gamma))>0$. Moreover, it follows from \eqref{eq:keypoint} that $T_r(\gamma)\geq r$. Since $v_\gamma$ decreases strictly along $\gamma$, we obtain
\begin{equation}\label{eq:path-first-rad}
	 v_\gamma(r)\geq v_\gamma(T_r(\gamma))=Z_r(\gamma)>0.
\end{equation}

Although the distance from $o$ need not increase along $\gamma$, the first hitting time $T_r(\gamma)$ increases strictly with $r$. In fact, let $0<r_1<r_2<R$. By the definition of $T_{r_2}(\gamma)$, we have
\[
d_o(\gamma(0))<r_1<r_2=d_o\bigl(\gamma(T_{r_2}(\gamma))\bigr).
\]
By continuity, there exists $s\in(0,T_{r_2}(\gamma))$ such that $d_o(\gamma(s))=r_1$. Hence
\[
T_{r_1}(\gamma)<T_{r_2}(\gamma).
\]
Thus $r\mapsto T_r(\gamma)$ is strictly increasing and therefore measurable. The continuity of $v_\gamma$ then implies that $r\mapsto Z_r(\gamma)$ is also measurable.

Recall that $L_\gamma\geq R$ for every $\gamma\in\Gamma_{B_R}$. Since the integrand in \eqref{eq:expected-hardy} is nonnegative, we may restrict the integral along each path to $[0,R]$. Moreover, by Lemma~\ref{lem:flow}, the set $\Gamma_{B_R}$ is finite, so we can expand the expectation with path probabilities $\PP(\{\gamma\})$ and interchange the finite sum with the integral.  Using \eqref{eq:expected-hardy}, we obtain
\begin{align}\label{eq:first-exit}
 \nonumber M_R
 &\geq c_H(q)\EE\int_0^R s v_\gamma(s)^{q-1}\dd s\\
 \nonumber&=c_H(q)\sum_{\gamma\in\Gamma_{B_R}}\PP(\{\gamma\})
                  \int_0^R s v_\gamma(s)^{q-1}\dd s\\
 \nonumber&=c_H(q)\int_0^R s
            \sum_{\gamma\in\Gamma_{B_R}}\PP(\{\gamma\})
                  v_\gamma(s)^{q-1}\dd s\\
 \nonumber&=c_H(q)\int_0^R r\,\EE[v_\gamma(r)^{q-1}]\dd r\\
 &\geq c_H(q)\int_0^R r\,\EE[Z_r^{q-1}(\gamma)]\dd r.
\end{align}
In the last equality, we simply renamed the integration variable $s$ as $r$. The last inequality follows from \eqref{eq:path-first-rad} and $q>1$. In particular, we do not need to make a change of variables involving $T_r(\gamma)$ or to assume that $d_o$ increases along $\gamma$.

\smallskip
\emph{Part III. An estimate for the inverse voltage.} Fix $0<r<R$ and let $\varphi\in H^1_0(B_R)$ be an admissible function for $\Cap_{B_R}(\overline B_r)$. Without loss of generality, we may assume $0\leq\varphi\leq1$ and $\varphi=1$ on $\overline B_r$. On each directed segment $e$, write $\varphi_e(x_e)=\varphi(e(x_e))$. For almost every $s$ such that $\gamma(s)=e(x_e(s))$, by the chain rule, we have
\begin{equation}\label{eq:der-phigamma}
 (\varphi\circ\gamma)'(s)
 =\frac{\dd}{\dd s}\varphi_e(x_e(s))
 =\varphi_e'(x_e(s))\frac{\dd x_e}{\dd s}
   =\frac{\varphi_e'(x_e(s))}{k_e(x_e(s))}.
\end{equation}

We now consider the portion of $\gamma$ from its first visit to the sphere $\{d_o=r\}$ to its endpoint on $\partial_aB_R$. By \eqref{eq:first-hit}, we have $\gamma(T_r(\gamma))\in\overline B_r$, then
\[
\varphi(\gamma(T_r(\gamma)))=1,\qquad
\varphi(\gamma(L_\gamma))=0.
\]
Integrating \eqref{eq:der-phigamma} along the remaining path $\gamma|_{[T_r(\gamma),L_\gamma]}$ in the directed physical coordinates, we obtain that
\begin{equation*}
	\int_{T_r(\gamma)}^{L_\gamma}(\varphi\circ\gamma)'(s)\dd s=\int_{\gamma|_{[T_r(\gamma),L_\gamma]}}\varphi_x'\dd x
	=\varphi(\gamma(L_\gamma))-\varphi(\gamma(T_r(\gamma)))=-1.
\end{equation*}
Similarly, by \eqref{eq:path-speed-expanded} and \eqref{eq:path-speed-expanded2},
\[	\int_{T_r(\gamma)}^{L_\gamma}\lambda_\gamma(s)\dd s
=-\int_{\gamma|_{[T_r(\gamma),L_\gamma]}}g_R'\dd x
=g_R(\gamma(T_r(\gamma)))-g_R(\gamma(L_\gamma))
=Z_r(\gamma).\]
Here the derivatives in the path integrals are taken with respect to the directed physical coordinate on each segment.

Since $\lambda_\gamma>0$ almost everywhere, we apply the Cauchy-Schwarz inequality to obtain
\begin{align*}
	1
	&=\left|\int_{T_r(\gamma)}^{L_\gamma}
	\frac{(\varphi\circ\gamma)'(s)}
	{\sqrt{\lambda_\gamma(s)}}
	\sqrt{\lambda_\gamma(s)}\dd s\right|^2\\
	&\leq\int_{T_r(\gamma)}^{L_\gamma}
	\frac{|(\varphi\circ\gamma)'(s)|^2}
	{\lambda_\gamma(s)}\dd s
	\int_{T_r(\gamma)}^{L_\gamma}
	\lambda_\gamma(s)\dd s\\
	&=Z_r(\gamma)\int_{T_r(\gamma)}^{L_\gamma}
	\frac{|(\varphi\circ\gamma)'(s)|^2}
	{\lambda_\gamma(s)}\dd s.
\end{align*}
Dividing both sides by $Z_r(\gamma)>0$ and taking expectations, we may extend the integral to the whole path since the integrand is nonnegative. Using \eqref{eq:flow-expectation-expanded} and \eqref{eq:path-speed-expanded2}, we obtain from \eqref{eq:der-phigamma} that
\begin{align}\label{eq:capandexp}
 \EE [Z_r^{-1}(\gamma)]
 \nonumber&\leq\EE\int_{T_r(\gamma)}^{L_\gamma}
       \frac{|(\varphi\circ\gamma)'|^2}{\lambda_\gamma}\dd s\\
\nonumber &\leq\EE\int_0^{L_\gamma}
       \frac{|(\varphi\circ\gamma)'|^2}{\lambda_\gamma}\dd s\\
\nonumber &=\sum_{e\in\E_R^+}J_e\int_0^{\ell_e}
       \frac{|\varphi_e'(x_e)/k_e(x_e)|^2}{J_e/k_e(x_e)}
       k_e(x_e)\dd x_e\\
\nonumber &=\sum_{e\in\E_R^+}\int_0^{\ell_e}|\varphi_e'(x_e)|^2\dd x_e\\
 &\leq\mathfrak a_{B_R}(\varphi,\varphi).
\end{align}
In the last inequality, we include the energy of the segments on which $J_e=0$. Taking the infimum over all admissible functions $\varphi$, we conclude that
\begin{equation}\label{eq:inverse-voltage-expanded}
\EE [Z_r^{-1}(\gamma)]\leq\Cap_{B_R}(\overline B_r).
\end{equation}
Observe that $\gamma$ may return to $B_r$ after its first visit to the sphere $\{d_o=r\}$. Such a return does not affect the preceding argument. Indeed, the integral of $(\varphi\circ\gamma)'$ over $[T_r(\gamma),L_\gamma]$ depends only on the values of $\varphi$ at the two endpoints. Moreover, since $\varphi=1$ on $\overline B_r$, we have $(\varphi\circ\gamma)'(s)=0$ almost everywhere on the portions of the path that lie in $B_r$. These portions therefore make no contribution to the energy integral in \eqref{eq:capandexp}.

For each fixed $0<r<R$, the set $\Gamma_{B_R}$ is finite and $Z_r(\gamma)>0$ for every $\gamma\in\Gamma_{B_R}$. Hence
\[
0<\EE[Z_r(\gamma)^{-1}]<\infty.
\]
Consider the function
\[
f(t)=t^{1-q},\quad\forall\ t>0.
\]
Since $q>1$, $f$ is decreasing and convex on $(0,\infty)$.  Recall from Lemma~\ref{lem:flow} that
\[
\PP(\{\gamma\})>0,\quad
\forall\,\gamma\in\Gamma_{B_R},\qquad
\sum_{\gamma\in\Gamma_{B_R}}\PP(\{\gamma\})=1.
\]
By Jensen's inequality, we have
	\begin{align}\label{eq:voltage-cap}
		\nonumber\EE [Z_r^{q-1}(\gamma)]
		&=\sum_{\gamma\in\Gamma_{B_R}}
		\PP(\{\gamma\})Z_r(\gamma)^{q-1}\\
		\nonumber&=\sum_{\gamma\in\Gamma_{B_R}}
		\PP(\{\gamma\})f\bigl(Z_r(\gamma)^{-1}\bigr)\\
		\nonumber&\geq f\left(
		\sum_{\gamma\in\Gamma_{B_R}}
		\PP(\{\gamma\})Z_r(\gamma)^{-1}\right)\\
		\nonumber&=\bigl(\EE [Z_r^{-1}(\gamma)]\bigr)^{1-q}\\
		&\geq\Cap_{B_R}(\overline B_r)^{1-q},
	\end{align}
where the last inequality follows from \eqref{eq:inverse-voltage-expanded} and the fact that $f$
is decreasing. Substituting \eqref{eq:voltage-cap} into \eqref{eq:first-exit}, we arrive at
$$M_R\geq c_H(q)\int_0^Rr\,\Cap_{B_R}(\overline B_r)^{1-q}\dd r,$$
which proves \eqref{eq:finite-cap}.

\smallskip
\emph{Part IV. An upper bound for the relative capacity.}
Fix $\lambda>1$. For each $0<r\leq R/\lambda$, define the following radial cutoff function on $\overline B_R$,
\[
 \varphi_r(x)=
 \begin{cases}
 1,&d_o(x)\leq r,\\[2pt]
 \displaystyle\frac{\lambda r-d_o(x)}{(\lambda-1)r},
     &r<d_o(x)<\lambda r,\\[6pt]
 0,&d_o(x)\geq\lambda r.
 \end{cases}
\]
Clearly, $\varphi_r=1$ on $\overline B_r$ and $\varphi_r=0$ on $\partial_aB_R$, by $\lambda r\leq R$. Moreover, $\varphi_r$ is continuous on $\overline B_R$. Differentiating with respect to the physical coordinate on each edge and using \eqref{eq:distance-gradient}, we obtain
\[
 |\varphi_{r,e}'(x)|
 \leq\frac{k_e(x)}{(\lambda-1)r}
       \mathbf1_{\{r<d_o(x)<\lambda r\}}
\qquad\text{for almost every }x.
\]
Thus $\varphi_r\in H^1_0(B_R)$ and is admissible for $\Cap_{B_R}(\overline B_r)$. Recalling that $k^2\leq\sigma$ and $\dd\nu=\sigma\dd m$, we have
 \begin{align}\label{eq:radial-capacity-expanded}
 \Cap_{B_R}(\overline B_r)
\nonumber &\leq\mathfrak a_{B_R}(\varphi_r,\varphi_r)\\
\nonumber &\leq\frac{1}{(\lambda-1)^2r^2}
       \int_{B_{\lambda r}\setminus\overline B_r}k^2\dd m\\
 &\leq\frac{V_\nu(\lambda r)}{(\lambda-1)^2r^2}.
 \end{align}

Since $1-q<0$, it follows from \eqref{eq:radial-capacity-expanded} that
\[
\Cap_{B_R}(\overline B_r)^{1-q}
\geq\frac{(\lambda-1)^{2(q-1)}r^{2(q-1)}}
{V_\nu(\lambda r)^{q-1}},
\qquad 0<r\leq R/\lambda.
\]
We restrict the integral in \eqref{eq:finite-cap} to
$(0,R/\lambda)$ and then make the change of variables
$t=\lambda r$. Thus
\begin{align*}
 M_R
 &\geq c_H(q)\int_0^{R/\lambda}
       r\,\Cap_{B_R}(\overline B_r)^{1-q}\dd r\\
 &\geq c_H(q)(\lambda-1)^{2(q-1)}
       \int_0^{R/\lambda}
       \frac{r^{2q-1}}{V_\nu(\lambda r)^{q-1}}\dd r\\
 &=c_H(q)\frac{(\lambda-1)^{2(q-1)}}{\lambda^{2q}}
       \int_0^R\frac{t^{2q-1}}{V_\nu(t)^{q-1}}\dd t.
\end{align*}
Finally, it remains to choose $\lambda>1$ to maximize the coefficient on the right-hand side. In fact, $(\lambda-1)^{2(q-1)}/\lambda^{2q}$ attains its maximum at $\lambda=q$. Thus, taking $\lambda=q$, and recalling that $c_H(q)=(q-1)/2$, we conclude that
$$	M_R\geq C_q\int_0^R
\frac{r^{2q-1}}{V_\nu(r)^{q-1}}\dd r,
\qquad C_q=\frac{(q-1)^{2q-1}}{2q^{2q}}.$$
This proves \eqref{eq:finite-volume}.
\end{proof}

\subsection{Liouville theorems and geometric consequences}\label{subs:liouville}

We now combine the uniform upper bound in Proposition~\ref{prop:upper} with the lower bounds in Proposition~\ref{prop:lower} and let the radii of the adapted balls tend to infinity.

\begin{proof}[Proof of Theorem~\ref{thm:adapted}]
	Let $\sigma>0$ and suppose that the adapted metric $d_\rho$ satisfies \eqref{eq:finite-balls}. Assume that \eqref{eq:problem} admits a nonzero nonnegative weak supersolution $u$.
	
	Choose a strictly increasing sequence of regular radii $\{R_n\}$ such that $R_1>1$ and $R_n\to\infty$. By Lemma~\ref{lem:proper}, each $B_{R_n}$ is an admissible	finite domain and
	\[
	B_{R_n}\Subset B_{R_{n+1}},
	\qquad
	\bigcup_{n=1}^\infty B_{R_n}=\G.
	\]
	Applying Proposition~\ref{prop:upper} to this exhaustion, we can choose $n_0\geq1$ and a constant $C_u>0$ independent of $n$ such that
	\begin{equation}\label{eq-bound}
		M_{R_n}\leq C_u,
		\quad\forall\ n\geq n_0.
	\end{equation}
	
	\smallskip
	\emph{(a) The volume condition.}
	For each $n\geq n_0$, we apply \eqref{eq:finite-volume} in Proposition~\ref{prop:lower} to $B_{R_n}$. Together with \eqref{eq-bound}, we obtain
	\begin{equation*}
		C_q\int_1^{R_n}
		\frac{r^{2q-1}}{V_\nu(r)^{q-1}}\dd r
		\leq C_q\int_0^{R_n}
		\frac{r^{2q-1}}{V_\nu(r)^{q-1}}\dd r
		\leq M_{R_n}\leq C_u,
		\quad\forall\ n\geq n_0.
	\end{equation*}
	Since the integrand is nonnegative and $R_n\to\infty$, the monotone convergence theorem implies that
	\[
	\int_1^\infty
	\frac{r^{2q-1}}{V_\nu(r)^{q-1}}\dd r
	=
	\lim_{n\to\infty}\int_1^{R_n}
	\frac{r^{2q-1}}{V_\nu(r)^{q-1}}\dd r
	\leq\frac{C_u}{C_q}<\infty.
	\]
	This proves \eqref{eq:adapted-volume}.
	
	\smallskip
	\emph{(b) The capacity condition.}
	Fix $r\geq1$. By Lemma~\ref{lem:proper}, $\overline B_r$ is compact, and $\overline B_r\Subset B_{R_n}$ for all sufficiently large $n$. It then follows from \eqref{eq:cap-limit} that
	\[
	\Cap_{B_{R_n}}(\overline B_r)
	\downarrow\Cap_\G(\overline B_r),
	\quad\text{ as }\ n\to\infty.
	\]
	Since $1-q<0$, we have
	\[
	r\,\Cap_{B_{R_n}}(\overline B_r)^{1-q}
	\uparrow r\,\Cap_\G(\overline B_r)^{1-q},\quad\text{ as }\ n\to\infty.
	\]
	The limit is understood as $+\infty$ when $\Cap_\G(\overline B_r)=0$.
	
	We define, for each $n\geq n_0$,
	\[
	F_n(r)=
	\begin{cases}
		r\,\Cap_{B_{R_n}}(\overline B_r)^{1-q},
		&1\leq r<R_n,\\
		0,&r\geq R_n.
	\end{cases}
	\]
	For fixed $n$, if $1\leq r_1<r_2<R_n$, then every admissible function for $\Cap_{B_{R_n}}(\overline B_{r_2})$ is also admissible for $\Cap_{B_{R_n}}(\overline B_{r_1})$. Thus
	\[
	\Cap_{B_{R_n}}(\overline B_{r_1})
	\leq\Cap_{B_{R_n}}(\overline B_{r_2}).
	\]
	In particular, the function $r\mapsto\Cap_{B_{R_n}}(\overline B_r)$ is nondecreasing on $[1,R_n)$ and therefore measurable. It follows that $F_n$ is measurable on $[1,\infty)$. 
	
	On the other hand, for $1\leq r<R_n$, the inclusion $B_{R_n}\subset B_{R_{n+1}}$ implies that
	\[
	\Cap_{B_{R_{n+1}}}(\overline B_r)
	\leq\Cap_{B_{R_n}}(\overline B_r).
	\]
	Since $1-q<0$, we have $F_n(r)\leq F_{n+1}(r)$ in this case. For $r\geq R_n$, the same inequality holds because $F_n(r)=0$ and $F_{n+1}(r)\geq0$. Consequently,
	\[
	0\leq F_n(r)\leq F_{n+1}(r),
	\qquad
	F_n(r)\uparrow r\,\Cap_\G(\overline B_r)^{1-q},
	\]
	for every $r\geq1$.
	
	Moreover, using \eqref{eq:finite-cap} and \eqref{eq-bound}, for any $n\geq n_0$, we have
	\begin{equation*}
		\int_1^\infty F_n(r)\dd r
		=\int_1^{R_n}
		r\,\Cap_{B_{R_n}}(\overline B_r)^{1-q}\dd r\leq\frac{M_{R_n}}{c_H(q)}
		\leq\frac{C_u}{c_H(q)}.
	\end{equation*}
	Finally, applying the monotone convergence theorem once more, we conclude
	\[
	\int_1^\infty
	r\,\Cap_\G(\overline B_r)^{1-q}\dd r
	=
	\lim_{n\to\infty}\int_1^\infty F_n(r)\dd r
	\leq\frac{C_u}{c_H(q)}<\infty,
	\]
	This proves \eqref{eq:adapted-cap}.
	
	We have thus shown that both integrals in \eqref{eq:adapted-cap} and \eqref{eq:adapted-volume} converge whenever \eqref{eq:problem} admits a nonzero nonnegative weak supersolution. Therefore, if either integral diverges, every nonnegative weak supersolution vanishes identically.
\end{proof}

When $\sigma$ is uniformly bounded away from zero, a simple rescaling of $u$ reduces the problem to the case of constant potential $\sigma\equiv1$.

\begin{proof}[Proof of Theorem~\ref{thm:main}]
Suppose that $\sigma\geq c>0$ and that $u$ is a nonzero nonnegative weak supersolution of \eqref{eq:problem}. Set
\[
v=c^{1/(q-1)}u.
\]
For every nonnegative $\psi\in H^1_c(\G)$, we have from \eqref{eq:weak} that
\begin{align*}
 \mathfrak a(v,\psi)
 &=c^{1/(q-1)}\mathfrak a(u,\psi)\\
 &\geq c^{1/(q-1)}\int_\G\sigma u^q\psi\dd m\\
 &\geq c^{q/(q-1)}\int_\G u^q\psi\dd m
 =\int_\G v^q\psi\dd m.
\end{align*}
Thus $v$ is a nonzero nonnegative weak supersolution of \eqref{eq:problem} with $\sigma\equiv1$. 

Taking $k_e\equiv1$ on every edge, we have
\[
d_\rho=d,\qquad \nu=m,\qquad V_\nu(r)=m(B_d(o,r)).
\]
By assumption, every closed ball of finite radius in the natural metric $d$ meets only finitely many edges. Hence \eqref{eq:finite-balls} holds. Applying Theorem~\ref{thm:adapted} to $v$, we obtain \eqref{eq:main-cap} and \eqref{eq:main-volume} from \eqref{eq:adapted-cap} and \eqref{eq:adapted-volume}, respectively.
\end{proof}

We next show that the logarithmic volume growth bounds in Corollary~\ref{cor:volume} imply the divergence of the integral in \eqref{eq:main-volume} or \eqref{eq:adapted-volume}.

\begin{proof}[Proof of Corollary~\ref{cor:volume}]
Since the first volume bound is a special case of the second with $s=1$, it suffices to consider the latter. Choose $R_0\geq1$ sufficiently large so that $\log_s R_0\geq1$ and
\[
V_\nu(r)\leq Cr^{\frac{2q}{q-1}}
\left(\prod_{j=1}^{s-1}\log_j r\right)^{\frac1{q-1}}
(\log_s r)^\theta,\qquad r\geq R_0.
\]
Since $q>1$, we obtain
\[
 \frac{r^{2q-1}}{V_\nu(r)^{q-1}}
 \geq \frac{C^{1-q}}
 {r\left(\prod_{j=1}^{s-1}\log_j r\right)(\log_s r)^{\theta(q-1)}}.
\]
We make the change of variables $t=\log_s r$. By the chain rule,
\[
 \frac{\mathrm dt}{\mathrm dr}
 =\frac{1}{r\prod_{j=1}^{s-1}\log_j r}.
\]
Recall that $\theta(q-1)\leq1$. Since $t\geq\log_s R_0\geq1$, we have
\[
t^{-\theta(q-1)}\geq\frac1t.
\]
Thus, for every $T>R_0$,
\begin{align*}
 \int_{R_0}^T\frac{r^{2q-1}}{V_\nu(r)^{q-1}}\dd r
 &\geq C^{1-q}\int_{\log_s R_0}^{\log_s T}
                 t^{-\theta(q-1)}\dd t\\
 &\geq C^{1-q}\log\!\left(\frac{\log_s T}{\log_s R_0}\right)
 \longrightarrow+\infty
 \qquad\text{as }T\to\infty.
\end{align*}
By Theorem~\ref{thm:adapted}, every nonnegative weak supersolution of \eqref{eq:problem} must vanish identically.

Under the assumptions of Theorem~\ref{thm:main}, we repeat the above calculation with $m(B_d(o,r))$ in place of $V_\nu(r)$. In this case, the integral in \eqref{eq:main-volume} diverges, and the same conclusion follows from Theorem~\ref{thm:main}.
\end{proof}

For example, when $q=2$, the volume growth condition
\[
V_\nu(r)\leq Cr^4\log r
\]
for all sufficiently large $r$ ensures that every nonnegative weak supersolution vanishes identically. When $\sigma=k=1$, we recover the usual Kirchhoff setting considered in \cite{Liu21}. It is natural to ask whether the convergence of the volume integral alone ensures the existence of a positive supersolution. In subsequent work, we will establish sufficient geometric conditions for existence and construct examples showing that the convergence of the volume integral alone
does not suffice.

In deriving the volume criterion, we used a radial cutoff to estimate the relative capacity of a ball. Another way to estimate the capacity is to examine how the ball is connected to infinity. Indeed, if every infinite simple path starting in $\overline B_r$ must cross one of a prescribed set of edges, we can bound $\Cap_\G(\overline B_r)$ from above in terms of the lengths of these edges. Since $1-q<0$, such an upper bound provides a lower bound for the integrand in \eqref{eq:adapted-cap}. This leads to a nonexistence criterion in terms of edge cutsets.

We first recall the notion of a cutset on a metric graph. To cut an edge $e$, we remove its open interior $e^\circ$ and retain both endpoints. For a fixed $r>0$, we call a finite nonempty set $\Pi\subseteq\E$ of original edges a \emph{cutset} for $\overline B_r$ if the following two conditions hold.
\begin{enumerate}[label=\textup{(\roman*)}]
 \item $e^\circ\cap\overline B_r=\varnothing$ for every $e\in\Pi$.
 \item the component of $\G\setminus\bigcup_{e\in\Pi}e^\circ$ containing $\overline B_r$ has finitely many vertices.
\end{enumerate}
By Lemma~\ref{lem:proper}, we can join every point of $\overline B_r$ to $o$ by a minimizing path contained in $\overline B_r$. By (i), removing the interiors of the edges in $\Pi$ leaves all these paths intact. Hence $\overline B_r$ lies in a single connected component of the remaining graph, as required in (ii).

Since $\G$ is locally finite, every connected component with infinitely many vertices contains an infinite simple path starting at any prescribed vertex of that component. Thus, under (i), condition (ii) is equivalent to requiring that every infinite simple path starting in $\overline B_r$ traverse at least one edge of $\Pi$.

\begin{figure}[!htbp]
 \centering
 \begin{tikzpicture}[
  x=1cm,y=1cm,line cap=round,
  every node/.style={font=\small},
  graph edge/.style={draw=black!75,semithick},
  ball edge/.style={draw=black!23,line width=5.5pt},
  first cut/.style={draw=red!65!black,line width=1.65pt},
  second cut/.style={draw=blue!65!black,line width=1.5pt,densely dashed},
  continuation/.style={draw=black!60,thick,densely dotted}
 ]
  \begin{scope}
   \node[anchor=west] at (0,1.33) {\textup{(a)} A ray};
   \coordinate (o) at (0,0);
   \coordinate (a) at (1.05,0);
   \coordinate (b) at (2.55,0);
   \coordinate (c) at (3.85,0);
   \draw[ball edge] (o)--(a);
   \draw[graph edge] (o)--(a);
   \draw[first cut] (a) to[bend left=10] (b);
   \draw[graph edge] (b)--(c);
   \draw[continuation] (c)--(4.44,0);
   \node[anchor=west] at (4.48,0) {$\infty$};
   \node[above] at (1.8,0.18) {$\Pi$};
   \foreach \v in {o,a,b}
    \fill (\v) circle (1.65pt) node[below=3pt] {$\v$};
   \fill (c) circle (1.65pt);
  \end{scope}
  \begin{scope}[shift={(6.02,0)}]
   \node[anchor=west] at (0,1.33) {\textup{(b)} Two branches};
   \coordinate (o) at (0,0);
   \coordinate (a) at (1.02,0.57);
   \coordinate (b) at (1.02,-0.57);
   \coordinate (c) at (2.42,0.57);
   \coordinate (d) at (2.42,-0.57);
   \coordinate (e) at (3.92,0.57);
   \coordinate (f) at (3.92,-0.57);
   \draw[ball edge] (a)--(o)--(b);
   \draw[graph edge] (a)--(o)--(b);
   \draw[first cut] (a)--(c) (b)--(d);
   \draw[second cut] (c)--(e) (d)--(f);
   \draw[continuation] (e)--(4.55,0.57) (f)--(4.55,-0.57);
   \node[anchor=west] at (4.59,0.57) {$\infty$};
   \node[anchor=west] at (4.59,-0.57) {$\infty$};
   \node[above] at (1.72,0.57) {$\Pi_1$};
   \node[above] at (3.17,0.57) {$\Pi_2$};
   \foreach \v in {o,a,b,c,d,e,f}
    \fill (\v) circle (1.65pt) node[below=3pt] {$\v$};
  \end{scope}
  \begin{scope}[shift={(2.45,-3.10)}]
   \node[anchor=west] at (0,1.02)
    {\textup{(c)} A cycle};
   \coordinate (o) at (0,0);
   \coordinate (a) at (1.07,0);
   \coordinate (b) at (4.6,0);
   \coordinate (z) at (2.8,-0.92);
   \coordinate (c) at (5.63,0);
   \draw[ball edge] (o)--(a);
   \draw[graph edge] (o)--(a) (b)--(c);
   \draw[first cut] (a)--(b);
   \draw[first cut] (a) to[out=-50,in=180] (z);
   \draw[graph edge] (z) to[out=0,in=228] (b);
   \draw[continuation] (c)--(6.23,0);
   \node[anchor=west] at (6.27,0) {$\infty$};
   \foreach \v in {o,a,b}
    \fill (\v) circle (1.65pt) node[above=3pt] {$\v$};
   \fill (z) circle (1.65pt) node[below=3pt] {$z$};
   \fill (c) circle (1.65pt);
  \end{scope}
 \end{tikzpicture}
 \caption{Three examples of edge cutsets. In each panel, the shaded region represents $\overline B_r$, and the dotted lines indicate that the graph continues to infinity. The thick solid edges form a cutset for $\overline B_r$. In (b), the thick dashed edges form a second cutset. The two cutsets share vertices but have no edges in common.}
 \label{fig:cutset-examples}
\end{figure}
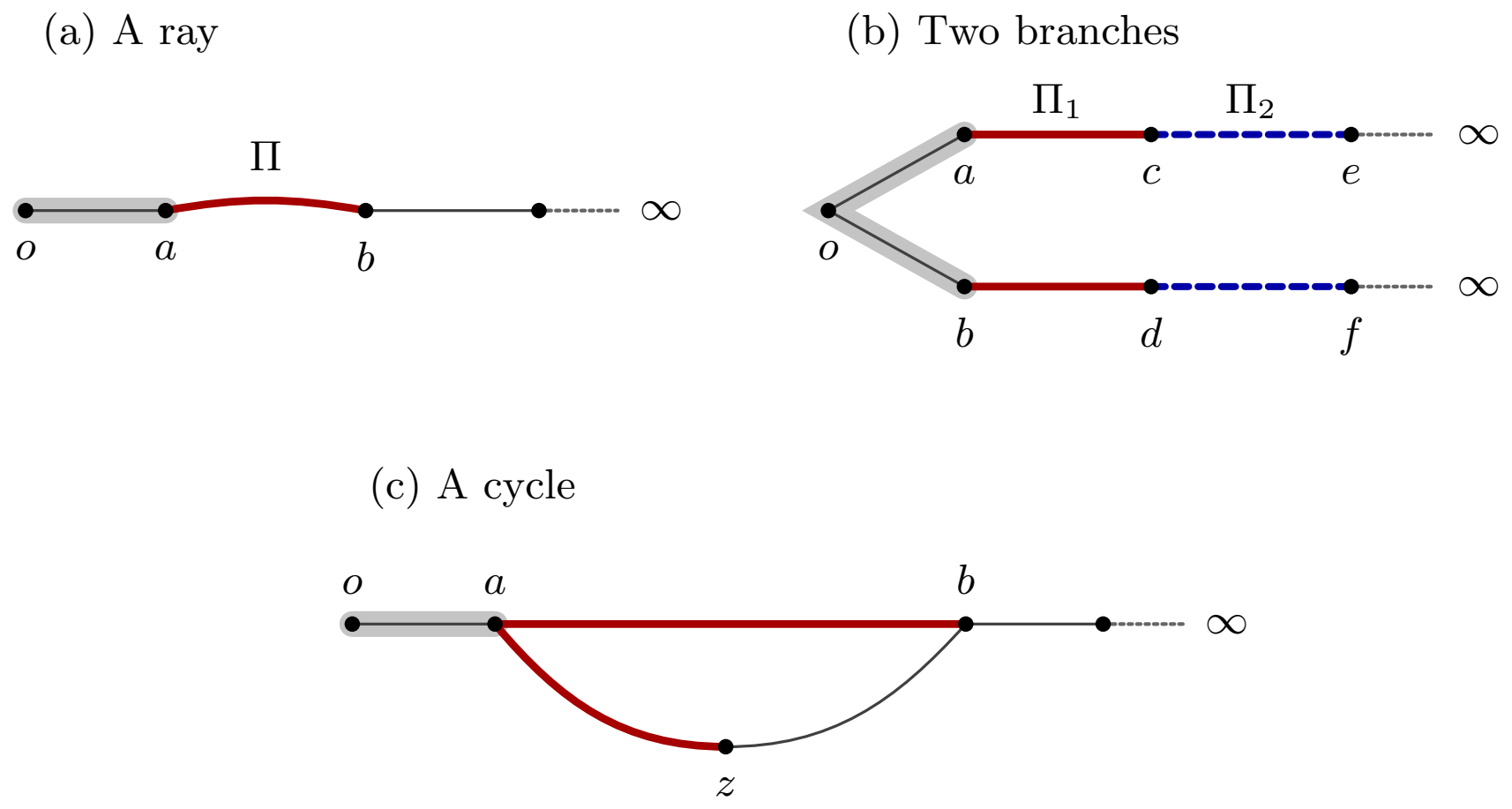

When we consider a family of cutsets $\{\Pi_j\}$, we require each $\Pi_j$ to satisfy (i) and (ii) separately. We say that these cutsets are \emph{pairwise edge-disjoint} if
\[
\Pi_i\cap\Pi_j=\varnothing,\qquad i\ne j.
\]
Edges belonging to different cutsets may still share a common endpoint, as illustrated in Figure~\ref{fig:cutset-examples}(b).

We illustrate the definition with the three examples in Figure~\ref{fig:cutset-examples}.
\begin{enumerate}[label=\textup{(\alph*)}]
 \item In Figure~\ref{fig:cutset-examples}(a), removing the interior of the edge $ab$ separates $\overline B_r$ from infinity. Thus $\Pi=\{ab\}$ is a cutset. Each subsequent edge along the ray also forms a cutset by itself.

\item In Figure~\ref{fig:cutset-examples}(b), both $\Pi_1=\{ac,bd\}$ and $\Pi_2=\{ce,df\}$ separate $\overline B_r$ from infinity, since each contains one edge from each branch. Although the two cutsets share the vertices $c$ and $d$, they have no edge in common. Removing $ac$ alone does not suffice, as we can still reach infinity along the lower branch.

\item In Figure~\ref{fig:cutset-examples}(c), removing $ab$ alone leaves a path from $a$ to $b$ through $z$. By removing both $ab$ and $az$, we disconnect $a$ from $b$ and hence separate $\overline B_r$ from infinity. Thus $\Pi=\{ab,az\}$ is a cutset.
\end{enumerate}

We now relate the lengths of the edges in these cutsets to the capacity of $\overline B_r$. For each $r\geq r_0$, let $\{\Pi_j(r)\}_{j\geq1}$ be a sequence of pairwise edge-disjoint cutsets for $\overline B_r$. Set
\[
C_j(r)=\sum_{e\in\Pi_j(r)}\frac1{\ell_e},\qquad S(r)=\sum_{j=1}^\infty\frac1{C_j(r)},
\]
where $\ell_e$ denotes the physical length of $e$. Regarding $1/\ell_e$ as the conductance of $e$, we interpret $C_j(r)$ as the total conductance of the cutset $\Pi_j(r)$.

The proof of Corollary~\ref{cor:cutsets} relies on the Nash-Williams inequality \cite[Section~2.5]{LyonsPeres}. We give a direct proof of this inequality on metric graphs by constructing piecewise affine test functions associated with the cutsets. The resulting criterion extends the graph-distance shell criterion in \cite[Corollary~6.17]{GHHS} to balls in the adapted metric.

\begin{proof}[Proof of Corollary~\ref{cor:cutsets}]
Fix $r\geq r_0$ and $N\geq1$. For each $1\leq j\leq N$, let $K_j$ be the connected component of $\G\setminus\bigcup_{e\in\Pi_j(r)}e^\circ$ containing $\overline B_r$. We first construct a function $\eta_j$ that equals one on $K_j$ and whose derivative vanishes outside the edges of $\Pi_j(r)$. At each vertex $v\in\V$,  set
\[
 \eta_j(v)=
 \begin{cases}
  1,& v\in\V\cap K_j,\\
  0,& v\in\V\setminus K_j.
 \end{cases}
\]
We extend $\eta_j$ linearly along each edge. More precisely, on each edge $e$, use its original coordinate $x$, with $e(0)=i(e)$ and $e(\ell_e)=j(e)$, and set
\[
 \eta_j(e(x))
  =\frac{\ell_e-x}{\ell_e}\,\eta_j(i(e))
   +\frac{x}{\ell_e}\,\eta_j(j(e)),
 \qquad 0\leq x\leq\ell_e.
\]
Every edge in $K_j$ has both endpoint values equal to $1$, so $\eta_j=1$ on $K_j$ and hence on $\overline B_r$. Moreover,
\[
 \operatorname{supp}\eta_j
 \subseteq\bigcup_{v\in\V\cap K_j}\ \bigcup_{e\ni v}e .
\]
The union is finite because $K_j$ has finitely many vertices of finite degree. Thus $\eta_j$ is continuous, edgewise affine, and compactly supported, so $\eta_j\in H^1_c(\G)$.

We next estimate the energy of $\eta_j$.  If $e\notin\Pi_j(r)$, then its endpoints remain connected by $e$ after we remove the interiors of the edges in $\Pi_j(r)$. Hence either both endpoints
belong to $K_j$ or neither does. In either case, $\eta_j(i(e))=\eta_j(j(e))$. By the interpolation formula,
\[
 (\eta_j|_e)'=\frac{\eta_j(j(e))-\eta_j(i(e))}{\ell_e},
 \qquad 0<x<\ell_e.
\]
In particular, $(\eta_j|_e)'=0$ whenever $e\notin\Pi_j(r)$. Since $\eta_j$ takes only the values zero and one at the vertices, we obtain
\begin{equation}\label{eq:upperboundofenergy}
	 \mathfrak a(\eta_j,\eta_j)
	=\sum_{e\in\Pi_j(r)}
	\frac{|\eta_j(j(e))-\eta_j(i(e))|^2}{\ell_e}
	\leq\sum_{e\in\Pi_j(r)}\frac1{\ell_e}=C_j(r).
\end{equation}

We now use the fact that the cutsets are pairwise edge-disjoint. Fix $i\ne j$ and consider any edge $e\in \E$. If $e\notin\Pi_i(r)$, then $(\eta_i|_e)'=0$. Otherwise, $e\in\Pi_i(r)$, so $e\notin\Pi_j(r)$ and $(\eta_j|_e)'=0$. Thus at least one of the two functions is constant on $e$. It follows that
\[
 \mathfrak a(\eta_i,\eta_j)
 =\sum_{e\in\E}\int_0^{\ell_e}(\eta_i|_e)'(x)\,(\eta_j|_e)'(x)\dd x=0,\qquad i\ne j.
\]
Notice that this argument allows edges from different cutsets to share a common endpoint.

Let $a_1,\ldots,a_N$ be nonnegative numbers satisfying $\sum_{j=1}^N a_j=1$, and put
\[
\varphi=\sum_{j=1}^N a_j\eta_j.
\]
Clearly, $\varphi\in H^1_c(\G)$. Since each $\eta_j$ equals one on $\overline B_r$, we have
\[
\varphi(x)=\sum_{j=1}^N a_j=1,\quad \forall\ x\in\overline B_r.
\]
Thus $\varphi$ is admissible in \eqref{eq:global-capacity}. Expanding its energy and using \eqref{eq:upperboundofenergy}, we obtain
\begin{align*}
 \Cap_\G(\overline B_r)
 &\leq\mathfrak a(\varphi,\varphi)\\
 &=\sum_{j=1}^N a_j^2\mathfrak a(\eta_j,\eta_j)
   +2\sum_{1\leq i<j\leq N}a_i a_j\mathfrak a(\eta_i,\eta_j)\\
 &=\sum_{j=1}^N a_j^2\mathfrak a(\eta_j,\eta_j)
 \leq\sum_{j=1}^N C_j(r)a_j^2.
\end{align*}

It remains to choose the coefficients $a_j$ so as to minimize the last sum. Put $A_N=\sum_{j=1}^N C_j(r)^{-1}$. By the Cauchy-Schwarz inequality,
\[
 1=\left(\sum_{j=1}^N a_j\right)^2
 \leq A_N\sum_{j=1}^N C_j(r)a_j^2,
\]
with equality for $a_j=C_j(r)^{-1}/A_N$. Consequently,
\[
\Cap_\G(\overline B_r)
\leq\frac1{A_N}
=\left(\sum_{j=1}^N\frac1{C_j(r)}\right)^{-1}.
\]
 Letting $N\to\infty$, we deduce that
\[
 \Cap_\G(\overline B_r)\leq S(r)^{-1},
\]
with $S(r)^{-1}=0$ if $S(r)=\infty$. 

Finally, since $1-q<0$, by \eqref{cor:cutsets-condition}, we conclude that
\[
 \int_{r_0}^\infty r\Cap_\G(\overline B_r)^{1-q}\dd r
 \geq\int_{r_0}^\infty rS(r)^{q-1}\dd r=\infty.
\]
It follows from Theorem~\ref{thm:adapted} that every nonnegative weak supersolution of \eqref{eq:problem} vanishes identically.
\end{proof}

For example, in Figure~\ref{fig:cutset-examples}(b), suppose that both edges in $\Pi_1$ have length one and both edges in $\Pi_2$ have length two. Then
\[
C_1(r)=1+1=2,\qquad C_2(r)=\frac12+\frac12=1.
\]
Using only these two cutsets, we obtain
\[
\Cap_\G(\overline B_r)\leq\left(\frac1{C_1(r)}+\frac1{C_2(r)}\right)^{-1}=\left(\frac12+1\right)^{-1}=\frac23.
\]

We can also formulate a nonexistence criterion in terms of the relative capacity of concentric balls. Indeed, for every $r>0$ such that $2r$ is a regular radius, we have $\overline B_r\Subset B_{2r}$. By \eqref{eq:cap-limit},
\[
\Cap_\G(\overline B_r)
\leq\Cap_{B_{2r}}(\overline B_r).
\]
To justify measurability when both radii vary, choose a countable dense set $\mathcal A$ of positive regular radii. For $2r$ regular,
\[
\Cap_{B_{2r}}(\overline B_r)
=\inf_{\substack{t\in\mathcal A\\ r<t<2r}}\Cap_{B_t}(\overline B_r).
\]
Domain monotonicity gives the inequality from left to right. Conversely, take an admissible $\varphi$ on $B_{2r}$ with $0\leq\varphi\leq1$. For $0<\varepsilon<1$, the function $(\varphi-\varepsilon)_+/(1-\varepsilon)$ equals one on $\overline B_r$ and has compact support in $B_{2r}$ because $\varphi$ is continuous and vanishes on the boundary. Its support lies in some $B_t$ with $t\in\mathcal A$ and $r<t<2r$. Its energy is at most $(1-\varepsilon)^{-2}\mathfrak a_{B_{2r}}(\varphi,\varphi)$. Letting $\varepsilon\downarrow0$ and taking the infimum over $\varphi$ proves the reverse inequality.

For fixed $t$, the capacity on the right is nondecreasing in $r$ on $(t/2,t)$. Extending it by $+\infty$ outside this interval gives a measurable function. The countable infimum is measurable, and we set the integrand below equal to zero at the countably many radii for which $2r$ is exceptional. Recall that $1-q<0$. Thus, if \eqref{eq:problem} admits a nonzero nonnegative weak supersolution, then \eqref{eq:adapted-cap} implies that
\begin{equation}\label{eq:annular-criterion}
 \int_1^\infty r\,\Cap_{B_{2r}}(\overline B_r)^{1-q}\dd r
 \leq \int_1^\infty r\,\Cap_\G(\overline B_r)^{1-q}\dd r<\infty.
\end{equation}
In particular, the divergence of the first integral in \eqref{eq:annular-criterion} forces every nonnegative weak supersolution of \eqref{eq:problem} to vanish identically. This criterion is useful when we can estimate the capacity of $\overline B_r$ relative to $B_{2r}$ directly from the geometry of the annulus $B_{2r}\setminus\overline B_r$.

Finally, we prove Corollary~\ref{cor:llz-edge} for weak supersolutions. This also gives the edge-only Kirchhoff conclusion corresponding to \cite[Theorem~3.1]{LLZ19} for classical supersolutions. In this case, neither the vertex Laplacian nor the reaction term at the vertices contributes to the weak formulation, while we retain the Kirchhoff condition at each vertex.

\begin{proof}[Proof of Corollary~\ref{cor:llz-edge}]
Suppose that $u$ is a nonzero nonnegative weak supersolution of \eqref{eq:problem}. Fix an admissible exhaustion $\{D_n\}$ with $o\in D_1$. By Proposition~\ref{prop:upper}, there exist $C_0>0$ and $n_0$ such that
\[
 M_{D_n}\leq C_0,\quad\forall\ n\geq n_0.
\]

Choose $R\geq4\ell^*$ sufficiently large so that \eqref{eq:llz-edge-growth} holds. Since the edge lengths are uniformly bounded away from zero, the closed ball $\overline B_d(o,2R)$ is compact. We may therefore choose $n\geq n_0$ such that $\overline B_d(o,2R)\subset D_n$. For simplicity, write $D=D_n$.

We define a radial cutoff function by
\[
 \eta_R(x)=
 \begin{cases}
 1,&d(o,x)\leq R+\ell^*,\\
 \dfrac{2R-\ell^*-d(o,x)}{R-2\ell^*},&R+\ell^*<d(o,x)<2R-\ell^*,\\
 0,&d(o,x)\geq2R-\ell^*.
 \end{cases}
\]
Clearly, $\eta_R$ is Lipschitz continuous on each edge and
\begin{equation}\label{eq:eta}
|(\eta_R)'_e|\leq \frac{1}{R-2\ell^*}\leq\frac2R\qquad\text{for almost every }x\in(0,\ell_e),
\end{equation}
where the last inequality follows from $R\geq4\ell^*$. Moreover, since $\eta_R$ is continuous on $\overline D$ and vanishes on $\partial_aD$, we have $\eta_R\in H^1_0(D)$. 

Let
\[
F_R=\bigcup\{e\in\E:e\subseteq E_R\}
\]
denote the union of all original edges contained in $E_R$. The choice of the transition interval $(R+\ell^*,2R-\ell^*)$ ensures that every edge on which $\eta_R$ varies lies entirely in $E_R$, as illustrated in Figure~\ref{fig:annular-cutoff}.

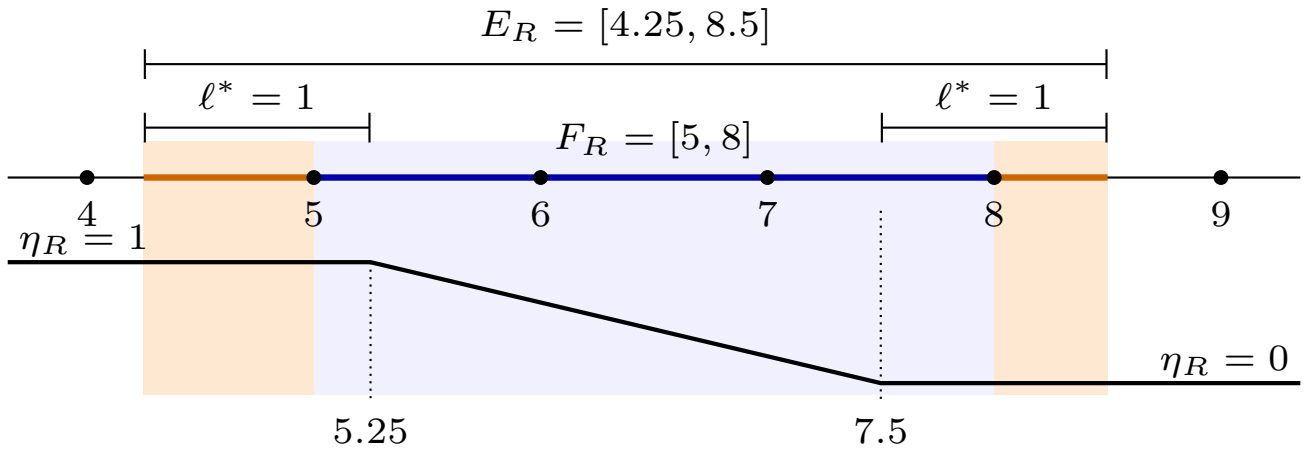
\begin{figure}[htbp]
\centering
\begin{tikzpicture}[x=1.5cm,y=1cm,font=\scriptsize]
  \fill[orange!18] (4.25,-.2) rectangle (5,1.48);
  \fill[blue!6] (5,-.2) rectangle (8,1.48);
  \fill[orange!18] (8,-.2) rectangle (8.5,1.48);
  \draw[|-|] (4.25,1.99) -- node[above] {$E_R=[4.25,8.5]$} (8.5,1.99);
  \draw[|-|] (4.25,1.57) -- node[above] {$\ell^*=1$} (5.25,1.57);
  \draw[|-|] (7.5,1.57) -- node[above] {$\ell^*=1$} (8.5,1.57);
  \draw (3.65,1.24) -- (9.35,1.24);
  \draw[orange!80!black,very thick] (4.25,1.24) -- (5,1.24);
  \draw[blue!65!black,very thick] (5,1.24) -- (8,1.24);
  \draw[orange!80!black,very thick] (8,1.24) -- (8.5,1.24);
  \node[above] at (6.5,1.24) {$F_R=[5,8]$};
  \foreach \v in {4,...,9}
    \fill (\v,1.24) circle (1.4pt) node[below=1pt] {$\v$};
  \draw[densely dotted] (5.25,.68) -- (5.25,-.23);
  \draw[densely dotted] (7.5,1.02) -- (7.5,-.23);
  \draw[thick] (3.65,.68) -- (5.25,.68) -- (7.5,-.12) -- (9.35,-.12);
  \node[above right,inner sep=1pt] at (3.67,.68) {$\eta_R=1$};
  \node[above left,inner sep=1pt] at (9.33,-.12) {$\eta_R=0$};
  \node[below] at (5.25,-.23) {$5.25$};
  \node[below] at (7.5,-.23) {$7.5$};
\end{tikzpicture}
\caption{The unit-edge ray with $R=4.25$. The cutoff decreases only for $5.25<d(o,x)<7.5$. It is constant on both edges $[4,5]$ and $[8,9]$ that cross the boundary of the annulus.}
\label{fig:annular-cutoff}
\end{figure}

Indeed, suppose that an edge $e$ contains a point $x$ with
\[
R+\ell^*<d(o,x)<2R-\ell^*.
\]
For every $y\in e$, we have
\[
|d(o,y)-d(o,x)|\leq d(x,y)\leq\ell_e\leq\ell^*.
\]
Hence
\[
R<d(o,x)-\ell^*\leq d(o,y)\leq d(o,x)+\ell^*<2R.
\]
Thus $e\subseteq E_R$ and hence $e\subseteq F_R$.

It follows that on every edge $e\not\subseteq E_R$, $\eta_R$ takes only the values zero and one and is therefore constant by continuity. Since the vertices have zero arc-length measure, we deduce from \eqref{eq:eta} that
\begin{equation}\label{eq:eta2}
	|\eta_R'|\leq\frac{1}{R-2\ell^*}\mathbf1_{F_R}
	\qquad\text{almost everywhere in }D.
\end{equation}

On each $e\subseteq F_R$, $g_D=g_D(o,\cdot)$ is nonnegative and affine by Lemma~\ref{lem:finite-green-properties}. Thus
\begin{equation}\label{eq:greenintegral}
	 \int_e |g_D'|\dd m=|g_D(j(e))-g_D(i(e))|\leq g_D(j(e))+g_D(i(e))=\frac{2}{\ell_e}\int_e g_D\dd m\leq\frac{2}{\ell_*}\int_e g_D\dd m.
\end{equation}
Using $\eta_R(o)=1$ and \eqref{eq:finite-green}, combining \eqref{eq:eta2} and \eqref{eq:greenintegral}, we obtain 
\begin{equation*}
 1=\mathfrak a_D(g_D,\eta_R)\leq\frac{1}{R-2\ell^*}\int_{F_R}|g_D'|\dd m\leq\frac{2}{\ell_*(R-2\ell^*)}\int_{F_R}g_D\dd m,
\end{equation*}
which implies that $\int_{F_R}g_D\dd m\geq \ell_*R/4$ due to $R\geq 4\ell^*$. Since $F_R\subseteq E_R$, by the growth assumption \eqref{eq:llz-edge-growth}, we have
\[
 \int_{F_R}\sigma^{-1/(q-1)}\dd m
 \leq \int_{E_R}\sigma^{-1/(q-1)}\dd m
 \leq CR^{q/(q-1)}.
\]
H\"older's inequality applied to $g_D=(\sigma g_D^q)^{1/q}\sigma^{-1/q}$ then gives
\begin{equation}\label{eq:lowerboundofM}
	 \int_{F_R}\sigma g_D^q\dd m
	\geq
	\frac{\bigl(\int_{F_R}g_D\dd m\bigr)^q}
	{\bigl(\int_{F_R}\sigma^{-1/(q-1)}\dd m\bigr)^{q-1}}
	\geq C^{1-q}\left(\frac{\ell_*}{4}\right)^q.
\end{equation}

Finally, choose $R_0\geq4\ell^*$ sufficiently large so that \eqref{eq:llz-edge-growth} holds for all $R\geq R_0$, and set 
\[
R_j=3^jR_0,\qquad j\geq1.
\]
Since $2R_j<R_{j+1}$, the annuli $E_{R_j}$ are pairwise disjoint, and so are their subsets $F_{R_j}$. Fix $N\geq1$. By the compactness of $\overline B_d(o,2R_N)$, we can choose $n\geq n_0$ such that
\[
\overline B_d(o,2R_j)
\subseteq\overline B_d(o,2R_N)\subset D_n,
\qquad j=1,\ldots,N.
\]
We may therefore apply \eqref{eq:lowerboundofM} at each radius $R_j$ with the same Green function $g_{D_n}$. Summing over the pairwise disjoint sets $F_{R_j}$ and using Proposition~\ref{prop:upper}, we obtain
\begin{align*}
	C_0\geq M_{D_n}
	&=\int_{D_n}\sigma g_{D_n}^q\dd m\\
	&\geq\sum_{j=1}^N
	\int_{F_{R_j}}\sigma g_{D_n}^q\dd m\\
	&\geq NC^{1-q}\left(\frac{\ell_*}{4}\right)^q.
\end{align*}
Although the choice of $n$ depends on $N$, the constant $C_0$ is independent of $n$. Since $C^{1-q}(\ell_*/4)^q>0$ is also independent of $N$, letting $N\to\infty$ leads to a contradiction. Hence $u\equiv0$.
\end{proof}

\section{Radial chains and sharp geometric examples}\label{sec:radial}

In the preceding section, we established necessary conditions for the existence of nonzero nonnegative supersolutions in terms of the capacity and volume of balls. It is natural to ask how sharp these conditions are and, in particular, whether we can improve the constant $(q-1)/2$ in \eqref{eq:finite-cap}. To address these questions, we consider a class of metric graphs for which we can compute the Green function and the capacity of balls explicitly.

Recall that a radial chain consists of a sequence of vertices $v_0,v_1,\ldots$ with $N_n$ parallel edges of length one joining $v_n$ to $v_{n+1}$. Each layer contributes $N_n$ to the total length of the graph and $1/N_n$ to the resistance between its two endpoints. Thus, by varying the sequence
$\{N_n\}$, we can prescribe the growth of the volume and determine the corresponding behavior of the Green function and the capacity.

We first establish a necessary and sufficient condition for the existence of positive supersolutions for arbitrary layer multiplicities and radial potentials. We then compute the capacity of balls and construct examples to show that the constant $(q-1)/2$ in \eqref{eq:finite-cap} is optimal. Finally, we examine the sharpness of the volume growth conditions at each finite logarithmic order. Unless otherwise specified, all balls in this section are taken with respect to the natural metric $d$.

\subsection{Existence of supersolutions and ball capacity}

The radial chains considered here are infinite pumpkin chains with unit edge lengths. In the study of compact metric graphs, pumpkin chains have been used to obtain estimates for the spectral gap \cite{KKMM}. On infinite metric antitrees, Kostenko and Nicolussi \cite{KN-antitree} used radial symmetry to reduce the study of Kirchhoff Laplacians to that of one-dimensional Sturm-Liouville operators.

For the Lane-Emden inequality, the radial structure allows us to express the Green function with pole at the root in terms of the number of edges in each layer. We begin by deriving this formula on finite balls and then use it to prove Theorem~\ref{thm:radial}.

\begin{figure}[!htbp]
	\centering
	\begin{tikzpicture}[x=1.13cm,y=1.02cm,every node/.style={font=\small},
		edge/.style={line width=.65pt},
		marked/.style={blue!65!black,line width=.95pt}]
		\coordinate (v0) at (0,0);
		\coordinate (v1) at (2.55,0);
		\coordinate (v2) at (5.10,0);
		\coordinate (v3) at (7.65,0);
		\draw[edge] (v0) to[bend left=26] (v1)
		(v0) to[bend right=26] (v1)
		(v1) -- (v2)
		(v1) to[bend right=26] (v2)
		(v2) to[bend left=26] (v3)
		(v2) to[bend right=26] (v3);
		\draw[marked] (v1) to[bend left=26]
		node[midway,circle,fill=blue!65!black,inner sep=1.8pt] (point) {} (v2);
		\node[above=3pt,text=blue!65!black] at (point)
		{$x=e_{1,1}(\tfrac12)$};
		\draw[edge,dotted] (v3) -- (8.45,0);
		\foreach \n in {0,1,2,3} {\fill (v\n) circle (1.6pt);}
		\node[below=3pt] at (v0) {$o=v_0$};
		\node[below=3pt] at (v1) {$v_1$};
		\node[below=3pt] at (v2) {$v_2$};
		\node[below=3pt] at (v3) {$v_3$};
		\node at (1.275,1.23) {$N_0=2$};
		\node at (3.825,1.23) {$N_1=3$};
		\node at (6.375,1.23) {$N_2=2$};
		\draw[black!65,->] (0,-1.22) -- (8.55,-1.22)
		node[right] {$r$};
		\foreach \t/\lab in {0/0,2.55/1,5.10/2,7.65/3}
		{\draw[black!65] (\t,-1.16) -- (\t,-1.28)
			node[below,black] {$\lab$};}
		\fill[blue!65!black] (3.825,-1.22) circle (1.6pt)
		node[below=2pt] {$\tfrac32$};
		\draw[blue!65!black] (2.55,-2.03) -- (5.10,-2.03);
		\node[right,text=blue!65!black] at (5.10,-2.03)
		{$s$ on $e_{1,1}$};
		\foreach \t/\lab in {2.55/0,3.825/{\frac12},5.10/1}
		{\fill[blue!65!black] (\t,-2.03) circle (1.25pt)
			node[below=2pt] {$\lab$};}
	\end{tikzpicture}
	\caption{The first three layers of a radial chain with unit edge lengths. The upper axis shows the radial coordinate $r$ measured from $o$, and the lower axis shows the physical coordinate $s$ measured from $v_1$ along the highlighted edge $e_{1,1}$. At the marked point $x$, we have $s=\tfrac12$ and $r=1+s=\tfrac32$.}
	\label{fig:radial-chain}
\end{figure}
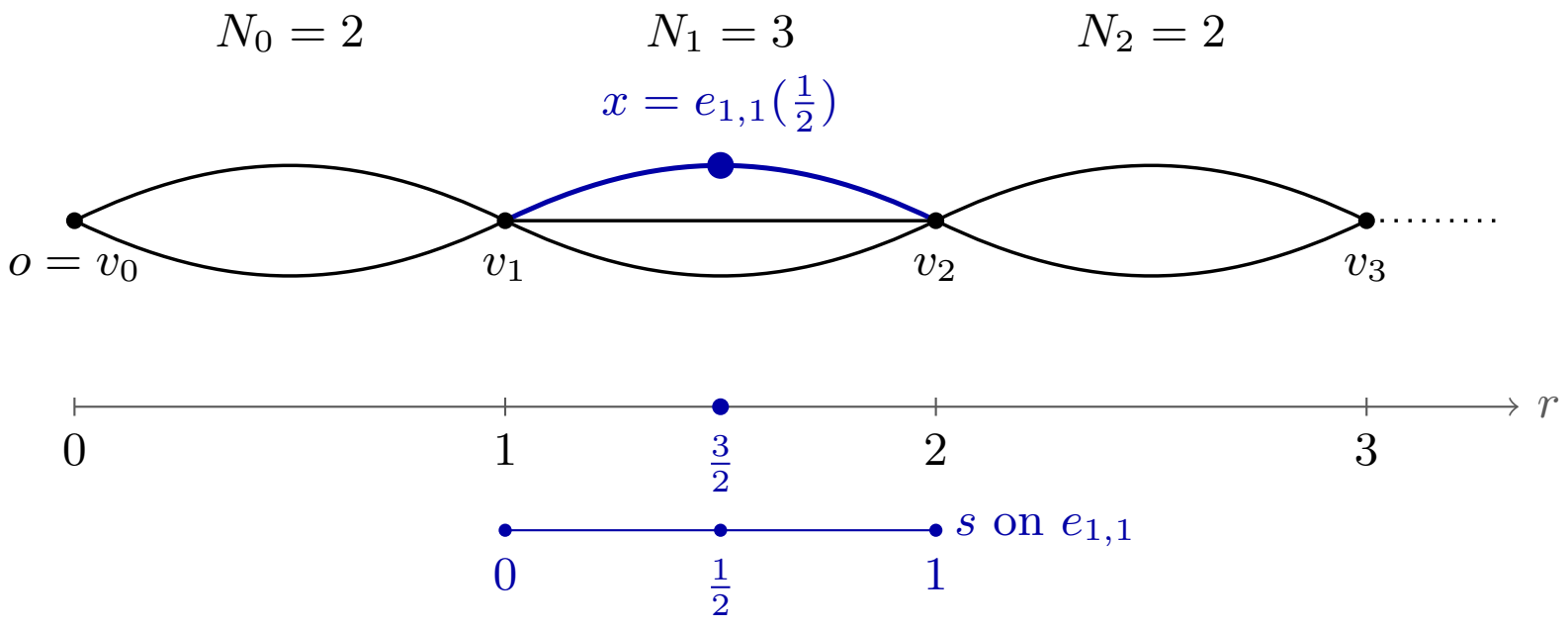

Let $\{N_n\}_{n\geq0}$ be a sequence of positive integers. The radial chain $\G_N$ has vertices $v_0,v_1,\ldots$ and root $o=v_0$. For each $n\geq0$, we join $v_n$ to $v_{n+1}$ by $N_n$ distinct edges $e_{n,1},\ldots,e_{n,N_n}$ of length one. These edges have disjoint interiors, and we call their union the $n$th layer of $\G_N$. On each edge $e_{n,j}$, we measure the physical arc length $s$ from $v_n$ to $v_{n+1}$, so that
\[
 \ell_{e_{n,j}}=1,\qquad
 e_{n,j}(0)=v_n,\qquad e_{n,j}(1)=v_{n+1}
 \qquad (1\leq j\leq N_n).
\]
In particular,
\[
\deg(o)=N_0,\qquad
\deg(v_n)=N_{n-1}+N_n,\quad n\geq1.
\]
Figure~\ref{fig:radial-chain} illustrates the first three layers of a radial chain with $N_0=2$, $N_1=3$ and $N_2=2$.

Every path from $o$ to $v_n$ must cross each of the layers $0,\ldots,n-1$. Since all edges have length one, such a path has length at least $n$. Conversely, by choosing one edge from each of these layers, we can join $o$ to $v_n$ by a path of length $n$. Hence
\[
d(o,v_n)=n,\qquad n\geq0.
\]
For a point $x=e_{n,j}(s)$, we apply \eqref{eq:adapted-distance-formula} with $k_e\equiv1$ to obtain
\begin{align*}
	r:=d(o,x)
	&=\min\{d(o,v_n)+s,\,d(o,v_{n+1})+1-s\}\\
	&=\min\{n+s,\,n+2-s\}\\
	&=n+s,
\end{align*}
where the last equality follows from $0\leq s\leq1$. Thus the radial coordinate $r$ increases from $n$ to $n+1$ as $s$ increases from $0$ to $1$ along each edge in the $n$th layer.

In particular, if $\overline B_d(o,T)$ meets the $n$th layer, then $n\leq T$. Since each layer contains only finitely many edges, every closed ball of finite radius centered at $o$ meets only finitely many edges. The same holds for any other center $p\in\G_N$, since
\[
\overline B_d(p,T)
\subseteq\overline B_d(o,T+d(o,p)).
\]

For each $n<r<n+1$, the sphere $\{x\in\G_N:d(o,x)=r\}$ consists of exactly $N_n$ points, one on each edge of the $n$th layer. We write
\[
N(r)=N_{\lfloor r\rfloor},\qquad r\geq0.
\]
We call a function $f$ on $\G_N$ \emph{radial} if it takes the same value at all points at the same distance from $o$. For simplicity, we denote this common value by $f(r)$. In particular,
\[
f(e_{n,j}(s))=f(n+s),\qquad 0\leq s\leq1,\quad 1\leq j\leq N_n.
\]

Let $f$ be a nonnegative measurable or integrable radial function on $\G_N$. Since $r=n+s$ on each edge of the $n$th layer, we have
\[
\int_{e_{n,j}}f\dd m=\int_0^1 f(n+s)\dd s=\int_n^{n+1}f(r)\dd r.
\]
All $N_n$ edges in the same layer contribute equally to the integral. Summing over the layers, we obtain
	\begin{align}\label{eq:integralofradial}
		\int_{\G_N}f\dd m
		\nonumber&=\sum_{n=0}^\infty\sum_{j=1}^{N_n}
		\int_0^1 f(n+s)\dd s\\
		\nonumber&=\sum_{n=0}^\infty N_n
		\int_n^{n+1}f(r)\dd r\\
		&=\int_0^\infty N(r)f(r)\dd r.
	\end{align}
In particular, taking $f=\mathbf1_{B_d(o,T)}$, we have
\[
m(B_d(o,T))=\int_0^T N(r)\dd r.
\]

Suppose further that $f$ is continuous on $\G_N$ and belongs to $H^1$ on each edge. Differentiating the identity $f(e_{n,j}(s))=f(n+s)$ with respect to $s$, we have
\[
f_{e_{n,j}}'(s)=f'(n+s)\qquad\text{for almost every }s\in(0,1).
\]
Hence, by the same change of variables,
	\begin{align}\label{eq:integralofradialder}
		\int_{\G_N}|f'|^2\dd m
		\nonumber&=\sum_{n=0}^\infty\sum_{j=1}^{N_n}
		\int_0^1|f'(n+s)|^2\dd s\\
		\nonumber&=\sum_{n=0}^\infty N_n
		\int_n^{n+1}|f'(r)|^2\dd r\\
		&=\int_0^\infty N(r)|f'(r)|^2\dd r.
	\end{align}
Notice that at an integer radius $r=n$, the sphere consists of the single vertex $v_n$, whereas $N(n)=N_n$ denotes the number of edges in the layer starting at $v_n$. Since the vertices have zero arc-length measure, the values of $N(r)$ at integer radii do not affect either \eqref{eq:integralofradial} or \eqref{eq:integralofradialder}.

\begin{proof}[Proof of Theorem~\ref{thm:radial}]
	We divide the proof into three steps.
	
	\medskip
	\noindent\textit{Step 1. The Green function on a finite radial chain.} 
	Fix $T>0$ with $T\notin\mathbb N$ and let
	\[
	D_T=B_d(o,T).
	\]
	Write $k=\lfloor T\rfloor$. Since $d(o,v_n)=n$ and $d(o,e_{n,j}(s))=n+s$, the ball $D_T$ contains the vertices $v_0,\ldots,v_k$, all the edges in layers $0,\ldots,k-1$ and the initial portion of length $T-k$ of each edge in layer $k$. In particular,
	\[
	\partial_aD_T=\{e_{k,j}(T-k):1\leq j\leq N_k\}.
	\]
	Thus the boundary of $D_T$ consists of $N_k$ points in the interiors of the edges of layer $k$. Since each layer has only finitely many edges, $D_T$ is an admissible finite domain.
	
	We claim that the Green function on $D_T$ with pole at $o$ has the explicit form
\begin{equation}\label{eq:radial-finite-green}
	g_{D_T}(o,x)=\int_r^T\frac{\dd s}{N(s)},
	\qquad r=d(o,x),\quad x\in D_T.
\end{equation}
    To see this, consider the function
	\[
	G_T(r):=\int_r^T\frac{\dd s}{N(s)}, \qquad 0\leq r\leq T.
	\]
	We regard $G_T$ as a radial function on $\overline D_T$ by setting $G_T(x)=G_T(d(o,x))$.  Clearly, $G_T$ is continuous on $[0,T]$ and $G_T(T)=0$. Moreover, since $N(r)=N_n$ for $n<r<n+1$, we have
	\[
	G_T(r)=G_T(n)-\int_n^r\frac{\dd s}{N(s)}
	=G_T(n)-\frac{r-n}{N_n},
	\qquad n\leq r\leq\min\{n+1,T\}.
	\]
	It follows that
	\begin{equation}\label{eq:radder}
		G_T'(r)=-\frac1{N_n},\qquad G_T''(r)=0,
		\qquad n<r<\min\{n+1,T\}.
	\end{equation}
	As the radial coordinate and the physical coordinate on $e_{n,j}$ satisfy $r=n+s$, we also have
	\[
	\frac{\mathrm d}{\mathrm ds}G_T(e_{n,j}(s))=G_T'(n+s)=-\frac1{N_n}.
	\]
	Thus $G_T$ is affine on each retained segment of $D_T$ and belongs to $H^1_0(D_T)$.
	
	We next verify the Kirchhoff condition at each vertex $v_n\in D_T$ with $n\geq1$.  Recall that $v_n$ is the terminal endpoint of the $N_{n-1}$ edges in layer $n-1$ and the initial endpoint of the $N_n$ edges in layer $n$. By \eqref{eq:normal} and \eqref{eq:radder}, the outward normal derivative at $v_n$ along each edge in layer $n-1$ is
	\[
	\partial_{\nu_{e_{n-1,j}}}G_T(v_n)
	=G_T'(n-)=-\frac1{N_{n-1}},
	\qquad 1\leq j\leq N_{n-1},
	\]
	whereas along each edge in layer $n$ it is
	\[
	\partial_{\nu_{e_{n,j}}}G_T(v_n)
	=-G_T'(n+)=\frac1{N_n},
	\qquad 1\leq j\leq N_n.
	\]
	Summing over all edges incident to $v_n$, we obtain
	\begin{align*}
		\mathcal K(G_T)(v_n)
		&=N_{n-1}G_T'(n-)-N_nG_T'(n+)\\
		&=N_{n-1}\left(-\frac1{N_{n-1}}\right)
		-N_n\left(-\frac1{N_n}\right)\\
		&=-1+1=0.
	\end{align*}
	
	At the root $o=v_0$, all $N_0$ incident edges start at $o$. Hence
	\[
	\mathcal K(G_T)(o)
	=\sum_{j=1}^{N_0}\partial_{\nu_{e_{0,j}}}G_T(o)
	=-N_0G_T'(0+)
	=-N_0\left(-\frac1{N_0}\right)=1.
	\]
	Combining the two cases, we have
	\begin{equation}\label{eq:Kirofrad}
		\mathcal K(G_T)(v)=\mathbf1_{\{o\}}(v),
		\qquad \forall\,v\in\V\cap D_T.
	\end{equation}
		
	Now take any $\varphi\in H^1_0(D_T)$. Applying the integration by parts formula \eqref{eq:graph-integration-by-parts} on $D_T$, we obtain
	\begin{align*}
		\mathfrak a_{D_T}(G_T,\varphi)
		&=\int_{D_T}(-G_T'')\varphi\dd m
		+\sum_{v\in\V\cap D_T}
		\mathcal K(G_T)(v)\varphi(v)\\
		&\quad+\sum_{b\in\partial_aD_T}
		\partial_{\nu_{D_T}}G_T(b)\varphi(b).
	\end{align*}
	The first term on the right vanishes by \eqref{eq:radder}, and the last sum vanishes since $\varphi=0$ on $\partial_aD_T$. Thus, by \eqref{eq:Kirofrad},
	\[
	\mathfrak a_{D_T}(G_T,\varphi)=\sum_{v\in\V\cap D_T}\mathbf1_{\{o\}}(v)\varphi(v)=\varphi(o).
	\]
	By the uniqueness of the Green function in \eqref{eq:finite-green}, we conclude that
	\[
	g_{D_T}(o,x)=G_T(r)=\int_r^T\frac{\dd s}{N(s)},\qquad r=d(o,x).
	\]
	This proves \eqref{eq:radial-finite-green}.
	
	In particular, taking $x=o$ in \eqref{eq:radial-finite-green}, we have
	\begin{equation}\label{eq:radial-finite-pole}
		h_{D_T}=g_{D_T}(o,o)
		=\int_0^T\frac{\dd s}{N(s)}.
	\end{equation}
	Since both $\sigma$ and $g_{D_T}(o,\cdot)$ are radial, we can also express the nonlinear Green energy as a one-dimensional integral. Indeed, by \eqref{eq:integralofradial} and \eqref{eq:radial-finite-green}, we obtain
	\begin{align}\label{eq:radial-finite-energy}
		M_{D_T}
		\nonumber&=\int_{D_T}\sigma(x)g_{D_T}(o,x)^q\dd m(x)\\
		\nonumber&=\int_0^T N(r)\sigma(r)G_T(r)^q\dd r\\
		&=\int_0^T N(r)\sigma(r)
		\left(\int_r^T\frac{\dd s}{N(s)}\right)^q\dd r.
	\end{align}

	\medskip
	\noindent\textit{Step 2. Necessity.} Suppose that $u$ is a nonzero nonnegative weak
	supersolution of \eqref{eq:problem} on $\G_N$. By Lemma~\ref{lem:positive}, we have $u>0$ on $\G_N$.
	
	Choose an increasing sequence $\{T_k\}_{k=1}^\infty$ such that $T_k\notin\mathbb N$ and $T_k\to\infty$ as $k\to\infty$. Then $\{D_{T_k}\}_{k=1}^\infty$	is an admissible exhaustion of $\G_N$. By Proposition~\ref{prop:upper}, we can choose
	$k_0\geq1$ and two positive constants $C_1,C_2$, independent of $k$, such that
	\begin{equation}\label{eq:radial-uniform-bounds}
		h_{D_{T_k}}\leq C_1,\qquad
		M_{D_{T_k}}\leq C_2,
		\quad \forall\ k\geq k_0.
	\end{equation}
     
     By \eqref{eq:radial-finite-pole} and \eqref{eq:radial-uniform-bounds}, we have
     \[
     \int_0^{T_k}\frac{\dd s}{N(s)}=h_{D_{T_k}}\leq C_1,\quad \forall\ k\geq k_0.
     \]
     Letting $k\to\infty$ and applying the monotone convergence theorem, we obtain
     \[
     R(0)=\int_0^\infty\frac{\dd s}{N(s)}
     =\lim_{k\to\infty}\int_0^{T_k}\frac{\dd s}{N(s)}
     =\lim_{k\to\infty}h_{D_{T_k}}
     \leq C_1<\infty,
     \]
     where $R$ is defined in \eqref{eq:radial-R}. This proves the first condition in \eqref{eq:radial-classification}.
	
	To prove the second condition, we extend $G_{T_k}$ by zero outside $[0,T_k]$, namely, set
	\[
	G_{T_k}(r)=
	\begin{cases}
		\displaystyle\int_r^{T_k}\frac{\dd s}{N(s)},
		&0\leq r<T_k,\\[6pt]
		0,  &r\geq T_k.
	\end{cases}
	\]
	Since $T_k<T_{k+1}$ and $N(s)>0$, we have
	\[
	0\leq G_{T_k}(r)\leq G_{T_{k+1}}(r),\quad \forall\ r\geq0.
	\]
	Moreover, for each fixed $r\geq0$, we have $r<T_k$ for all sufficiently large $k$. Hence
	\[
	\lim_{k\to\infty}G_{T_k}(r)
	=\lim_{k\to\infty}\int_r^{T_k}\frac{\dd s}{N(s)}
	=\int_r^\infty\frac{\dd s}{N(s)}
	=R(r).
	\]
	Recall that $\sigma\geq0$. It follows that
	\[
	N(r)\sigma(r)G_{T_k}(r)^q
	\uparrow N(r)\sigma(r)R(r)^q
	\qquad\text{as }k\to\infty.
	\]
	On the other hand, by \eqref{eq:radial-finite-energy} and \eqref{eq:radial-uniform-bounds}, for each $k\geq k_0$, we have
	\begin{equation*}
		\int_0^\infty N(r)\sigma(r)G_{T_k}(r)^q\dd r
		=\int_0^{T_k}N(r)\sigma(r)
		\left(\int_r^{T_k}\frac{\dd s}{N(s)}\right)^q
		\dd r=M_{D_{T_k}}
		\leq C_2.
	\end{equation*}
Applying the monotone convergence theorem once more, we obtain
\begin{align*}
	M
	&=\int_0^\infty N(r)\sigma(r)R(r)^q\dd r\\
	&=\lim_{k\to\infty}
	\int_0^\infty N(r)\sigma(r)G_{T_k}(r)^q\dd r\\
	&=\lim_{k\to\infty}M_{D_{T_k}}
	\leq C_2<\infty.
\end{align*}
Thus both conditions in \eqref{eq:radial-classification}
hold.
	
	Notice that we have used the radial symmetry of $\sigma$ and the Green function in Step~1, but we have made no symmetry assumption on $u$. Hence the necessity of \eqref{eq:radial-classification} holds for every nonzero nonnegative weak supersolution. In particular, it holds for every positive classical supersolution, since each classical supersolution is also a weak supersolution.
	
	\medskip
	\noindent\textit{Step 3. Sufficiency.} Suppose now that both conditions in \eqref{eq:radial-classification} hold. We shall construct a positive radial function $H$ satisfying
	\[
	-H''(r)=\sigma(r)R(r)^q,\qquad n<r<n+1,
	\]
	together with the Kirchhoff condition at every vertex. We will then show that a suitable positive multiple of $H$ is a classical supersolution of \eqref{eq:problem}.
	
	Recall that
	\[
	R(r)=\int_r^\infty\frac{\dd s}{N(s)}.
	\]
	Since $R(0)<\infty$ and $N(s)\geq1$, we have
	\[
	0<R(r)\leq R(0)<\infty,\quad \forall\ r\geq0.
	\]
	Moreover, for any $0\leq r_1<r_2$, we have
	\[
	0<R(r_1)-R(r_2)
	=\int_{r_1}^{r_2}\frac{\dd s}{N(s)}
	\leq r_2-r_1.
	\]
	Thus $R$ is continuous and strictly decreasing on $[0,\infty)$. Since $\sigma$ is nonnegative, continuous and not identically zero, it is positive on some interval of positive length. Consequently,
	\[
	0<M=\int_0^\infty N(r)\sigma(r)R(r)^q\dd r<\infty.
	\]
	
	For $r\geq0$, put
	\begin{align*}
		Q(r)&=\int_0^r N(s)\sigma(s)R(s)^q\dd s,\\
		S(r)&=\int_r^\infty N(s)\sigma(s)R(s)^{q+1}\dd s.
	\end{align*}
	With this notation, we can write the function $H$ in \eqref{eq:radial-H} as
	\[
	H(r)=R(r)Q(r)+S(r).
	\]
	
	We first show that $H$ is finite and positive on $[0,\infty)$. By the definition of $M$, we have
	\[
	0\leq Q(r)\leq M,\qquad \forall\,r\geq0.
	\]
	Since $R(s)\leq R(r)$ for every $s\geq r$, we also have
	\begin{align*}
		S(r)
		&=\int_r^\infty N(s)\sigma(s)R(s)^qR(s)\dd s\\
		&\leq R(r)\int_r^\infty N(s)\sigma(s)R(s)^q\dd s\\
		&=R(r)\bigl(M-Q(r)\bigr)<\infty.
	\end{align*}
	It follows that
		\begin{align}\label{eq:radial-bound}
			H(r)
			\nonumber&=R(r)Q(r)+S(r)\\
			\nonumber&\leq R(r)Q(r)+R(r)\bigl(M-Q(r)\bigr)\\
			&=MR(r).
	\end{align}
	
	To verify the strict positivity of $H$, fix $r\geq0$. If $Q(r)>0$, then $H(r)\geq R(r)Q(r)>0$. If $Q(r)=0$, then
	\[
	\int_r^\infty N(s)\sigma(s)R(s)^q\dd s=M-Q(r)=M>0.
	\]
	Since $R(s)>0$ for every $s\geq r$, we have
	\[
	S(r)=\int_r^\infty N(s)\sigma(s)R(s)^qR(s)\dd s>0.
	\]
	In this case, $H(r)=S(r)>0$. We have therefore proved that
	\[
	0<H(r)\leq MR(r),\qquad \forall\,r\geq0.
	\]
	
	We next compute the derivatives of $H$ on each edge. The continuity of $R$, together with the local integrability of $N\sigma R^q$ and $N\sigma R^{q+1}$, implies that $Q$, $S$ and $H$ are continuous on $[0,\infty)$. Fix $n\geq0$. Since $N(r)=N_n$ on $(n,n+1)$, the fundamental theorem of calculus implies that
	\[
	R'(r)=-\frac1{N_n},\qquad
	Q'(r)=N_n\sigma(r)R(r)^q,\qquad
	S'(r)=-N_n\sigma(r)R(r)^{q+1}
	\]
	for every $r\in(n,n+1)$. Differentiating $H(r)=R(r)Q(r)+S(r)$, we obtain
	\begin{align*}
		H'(r)
		&=R'(r)Q(r)+R(r)Q'(r)+S'(r)\\
		&=-\frac{Q(r)}{N_n}
		+N_n\sigma(r)R(r)^{q+1}
		-N_n\sigma(r)R(r)^{q+1}\\
		&=-\frac{Q(r)}{N_n}.
	\end{align*}
	Differentiating once more, we have
	\begin{equation}\label{eq:radial-H-second}
		H''(r)=-\frac{Q'(r)}{N_n}
		=-\sigma(r)R(r)^q,
		\qquad n<r<n+1.
	\end{equation}
	
	Since $Q$ is continuous on $[0,\infty)$, the derivative of $H$ on $(n,n+1)$ extends continuously to both endpoints, with
	\[
	H'(n+)=-\frac{Q(n)}{N_n},\qquad
	H'((n+1)-)=-\frac{Q(n+1)}{N_n}.
	\]
	Moreover, by the continuity of $\sigma$ and $R$ on $[n,n+1]$ and \eqref{eq:radial-H-second}, we have
	\[
	\sup_{n<r<n+1}|H''(r)|
	\leq\max_{n\leq r\leq n+1}\sigma(r)R(r)^q<\infty.
	\]
	We now regard $H$ as a radial function on $\G_N$ by setting $H(x)=H(d(o,x))$. On each edge $e_{n,j}$, we have
	\[
	H_{e_{n,j}}(s)=H(n+s),\qquad 0\leq s\leq1.
	\]
	Since $H$ is continuous in the radial coordinate, its values along all edges incident to $v_n$ agree at $v_n$. Furthermore, the preceding calculations show that
	\[
	H\in C(\G_N),\qquad
	H_e\in C^2((0,1))\cap C^1([0,1]),\qquad
	H_e''\in L^\infty(0,1)
	\]
	for every $e\in\E$. Thus $H\in X_{\mathrm{cl}}(\G_N)$.
	
	It remains to check the Kirchhoff condition. At the root $o=v_0$, we have $Q(0)=0$ and hence
	\[
	H'(0+)=-\frac{Q(0)}{N_0}=0.
	\]
	Since all $N_0$ edges incident to $o$ start at $o$, we obtain
	\[
	\mathcal K(H)(o)=-N_0H'(0+)=0.
	\]
	For each $n\geq1$, the continuity of $Q$ implies that
	\[
	H'(n-)
	=-\lim_{r\uparrow n}\frac{Q(r)}{N_{n-1}}
	=-\frac{Q(n)}{N_{n-1}},
\qquad
	H'(n+)
	=-\lim_{r\downarrow n}\frac{Q(r)}{N_n}
	=-\frac{Q(n)}{N_n}.
	\]
	Recall that $v_n$ is the terminal endpoint of the $N_{n-1}$ edges in layer $n-1$ and the initial endpoint of the $N_n$ edges in layer $n$. By \eqref{eq:normal}, we have
	\begin{align*}
		\mathcal K(H)(v_n)
		&=N_{n-1}H'(n-)-N_nH'(n+)\\
		&=N_{n-1}\left(-\frac{Q(n)}{N_{n-1}}\right)
		-N_n\left(-\frac{Q(n)}{N_n}\right)\\
		&=-Q(n)+Q(n)=0.
	\end{align*}
	Thus $H$ satisfies the Kirchhoff condition at every vertex of $\G_N$, even though its one-sided radial derivatives at $v_n$ may differ when $N_{n-1}\ne N_n$.
	
	Finally, since $0<M<\infty$, we can choose $A>0$ such that
	\[
	A^{q-1}M^q\leq1.
	\]
	Define
	\[
	u(x)=AH(r),\qquad r=d(o,x).
	\]
	By the preceding arguments, $u>0$ on $\G_N$, $u\in X_{\mathrm{cl}}(\G_N)$ and
	\[
	\mathcal K(u)(v)=A\mathcal K(H)(v)=0,
	\quad \forall\ v\in\V.
	\]
	We only need to verify the differential inequality on each open edge. For $n<r<n+1$, it follows from \eqref{eq:radial-bound} and \eqref{eq:radial-H-second} that
	\begin{align*}
		-u''(r)
		&=-AH''(r)\\
		&=A\sigma(r)R(r)^q\\
		&\geq A^qM^q\sigma(r)R(r)^q\\
		&\geq A^q\sigma(r)H(r)^q\\
		&=\sigma(r)u(r)^q,
	\end{align*}
	where the first inequality follows from $A^{q-1}M^q\leq1$ and the second from $H(r)\leq MR(r)$.
	
	Since $r=n+s$ on each edge $e_{n,j}$, the above inequality is equivalent to
	\[
	-u_{e_{n,j}}''(s)
	\geq\sigma(n+s)u_{e_{n,j}}(s)^q,
	\qquad 0<s<1.
	\]
	As $n\geq0$ and $1\leq j\leq N_n$ are arbitrary, $u=AH$ is a positive classical supersolution of \eqref{eq:problem} on $\G_N$. This completes the proof.
\end{proof}

\begin{remark}
	The integral criterion in \eqref{eq:radial-classification} is closely related to the general theory of superlinear integral equations developed by Kalton and Verbitsky \cite{KV}, as well as to the Green-function tests for superlinear elliptic inequalities on Riemannian manifolds \cite{GSV} and weighted graphs \cite{GHHS}. Indeed, when $R(0)<\infty$, the Green function with pole
	at the root is given by
	\[
	g_o(x)=R(d(o,x)).
	\]
	Hence, by \eqref{eq:integralofradial}, the second condition in \eqref{eq:radial-classification} is equivalent to
	\[
	\int_{\G_N}\sigma(x)g_o(x)^q\dd m(x)<\infty.
	\]
	
	The function $H$ in \eqref{eq:radial-H} can be interpreted as a Green potential associated with the one-dimensional radial reduction of the Kirchhoff Laplacian. More precisely, the Green kernel of the radial problem, with zero flux at the root and zero boundary value at infinity, is given by $G_{\mathrm{rad}}(r,s)=\min\{R(r),R(s)\}$.
	Consequently,
	\[
	H(r)=\int_0^\infty G_{\mathrm{rad}}(r,s)
	N(s)\sigma(s)R(s)^q\dd s.
	\]
	Since $G_{\mathrm{rad}}(r,s)\leq R(r)$, we immediately obtain
	\[
	H(r)\leq R(r)\int_0^\infty
	N(s)\sigma(s)R(s)^q\dd s=MR(r).
	\]
	This explains why the finiteness of the Green energy alone, in addition to $R(0)<\infty$, is  sufficient for the existence of a positive supersolution on radial chains with radial potentials.
	
	In particular, Theorem~\ref{thm:radial} requires neither monotonicity of the layer multiplicities nor a uniform bound on the vertex degrees. Moreover, the necessity of \eqref{eq:radial-classification} holds for all nonnegative nonzero weak supersolutions, without any symmetry assumption.
\end{remark}

To compare the existence characterization in Theorem~\ref{thm:radial} with the capacity condition from Section~\ref{sec:flow}, we next compute the capacity of closed balls in radial chains. This computation will also be used to examine the sharpness of our general nonexistence results.

\begin{proposition}\label{prop:chain-capacity}
	Let $\G_N$ be a radial chain as defined above. Then, for every $r>0$,
	\begin{equation}\label{eq:chain-capacity}
		\Cap_{\G_N}(\overline B_r)=R(r)^{-1}=\left(\int_r^\infty\frac{\dd s}{N(s)}\right)^{-1},
	\end{equation}
	where the right-hand side is understood to be zero if $R(r)=\infty$.
\end{proposition}
\begin{proof}
     Let $\varphi$ be admissible for $\Cap_{\G_N}(\overline B_r)$. Truncation to $[0,1]$ does not increase the energy, so we may assume $0\leq\varphi\leq1$ and $\varphi=1$ on $\overline B_r$.
	
	For each $n\geq0$, denote by $\varphi_{n,j}$, $j=1,\ldots,N_n$, the restrictions of $\varphi$ to the $N_n$ edges joining $v_n$ and $v_{n+1}$, parametrized by the radial coordinate $s\in[n,n+1]$. Define the radial average of $\varphi$ by
	\[
	\bar\varphi(s)
	:=\frac{1}{N_n}\sum_{j=1}^{N_n}\varphi_{n,j}(s),
	\qquad s\in[n,n+1].
	\]
	Since $\varphi$ is continuous at every vertex, we have
	\[
	\bar\varphi(n)=\varphi(v_n),
	\qquad
	\bar\varphi(n+1)=\varphi(v_{n+1}).
	\]
	Hence $\bar\varphi$ is continuous on $[0,\infty)$.

By Jensen's inequality, for almost every $s\in(n,n+1)$, we have
\[
N_n|\bar\varphi'(s)|^2
=N_n\left|\frac{1}{N_n}
\sum_{j=1}^{N_n}\varphi_{n,j}'(s)\right|^2
\leq\sum_{j=1}^{N_n}|\varphi_{n,j}'(s)|^2.
\]
	Integrating over each layer and summing over all $n\geq0$, we obtain
	\begin{equation}\label{eq:radial-average-energy}
		\int_{\G_N}|\bar\varphi'|^2\dd m=\int_0^\infty N(s)|\bar\varphi'(s)|^2\dd s\leq\sum_{n=0}^\infty\sum_{j=1}^{N_n}
		\int_n^{n+1}|\varphi_{n,j}'(s)|^2\dd s=\int_{\G_N}|\varphi'|^2\dd m.
	\end{equation}
	Thus radial averaging does not increase the Dirichlet energy.
	
	Noting that $\varphi=1$ on $\overline B_r$, we have
	\[
	\bar\varphi(s)=1,\quad \forall\ s\in[0,r].
	\]
	Moreover, since $\varphi$ has compact support, we can choose $T>r$ with $T\notin\mathbb N$ sufficiently large such that $\operatorname{supp}\varphi\subset D_T$. Thus, $\bar\varphi(r)=1$, $ \bar\varphi(T)=0$. Consequently, by the Cauchy-Schwarz inequality,
	\begin{equation*}
		1=\left|\int_r^T\bar\varphi'(s)\dd s\right|^2
		\leq
		\left(\int_r^T N(s)|\bar\varphi'(s)|^2\dd s\right)
		\left(\int_r^T\frac{\dd s}{N(s)}\right).
	\end{equation*}
	Combining this estimate with \eqref{eq:radial-average-energy}, we obtain
	\begin{align*}
		\int_{\G_N}|\varphi'|^2\dd m
		&\geq\int_r^T N(s)|\bar\varphi'(s)|^2\dd s\\
		&\geq
		\left(\int_r^T\frac{\dd s}{N(s)}\right)^{-1}\\
		&\geq R(r)^{-1}.
	\end{align*}
	Taking the infimum over all admissible functions $\varphi$ yields
	\begin{equation}\label{eq:chain-capacity-lower}
		\Cap_{\G_N}(\overline B_r)\geq R(r)^{-1}.
	\end{equation}
	
	On the other hand, fix $\rho>r$ and $T>\rho$. Define the radial function
	\[
	\varphi_{\rho,T}(s)=
	\begin{cases}
		1,&0\leq s\leq\rho,\\[4pt]
		\displaystyle
		\frac{\int_s^T N(t)^{-1}\dd t}
		{\int_\rho^T N(t)^{-1}\dd t},
		&\rho<s<T,\\[10pt]
		0,&s\geq T.
	\end{cases}
	\]
	By construction, $\varphi_{\rho,T}$ is continuous and piecewise affine on each edge, has compact support, and satisfies
	\[
	0\leq\varphi_{\rho,T}\leq1,
	\qquad
	\varphi_{\rho,T}=1\quad\text{on }\overline B_\rho.
	\]
	Since $\rho>r$, the function $\varphi_{\rho,T}$ is identically one in a neighborhood of $\overline B_r$. It is therefore an admissible function in the definition of $\Cap_{\G_N}(\overline B_r)$.
	
	Moreover, for $s\in(\rho,T)$, we have
	\[
	\varphi_{\rho,T}'(s)
	=-\frac{1}{N(s)}
	\left(\int_\rho^T\frac{\dd t}{N(t)}\right)^{-1},
	\]
	and $\varphi_{\rho,T}'(s)=0$ for $s\in(0,\rho)\cup(T,\infty)$. Using the radial integration formula
	\eqref{eq:integralofradial}, we obtain
	\begin{align*}
		\int_{\G_N}|\varphi_{\rho,T}'|^2\dd m
		&=\int_\rho^T N(s)|\varphi_{\rho,T}'(s)|^2\dd s\\
		&=\left(\int_\rho^T\frac{\dd t}{N(t)}\right)^{-2}
		\int_\rho^T\frac{\dd s}{N(s)}\\
		&=\left(\int_\rho^T\frac{\dd s}{N(s)}\right)^{-1}.
	\end{align*}
	Hence,
	\begin{equation}\label{eq:cap}
		\Cap_{\G_N}(\overline B_r)
		\leq\int_{\G_N}|\varphi_{\rho,T}'|^2\dd m
		=\left(\int_\rho^T\frac{\dd s}{N(s)}\right)^{-1}.
	\end{equation}
	For each fixed $\rho>r$, by the monotone convergence theorem, we have
	\[
	\lim_{T\to\infty}\int_\rho^T\frac{\dd s}{N(s)}
	=\int_\rho^\infty\frac{\dd s}{N(s)}
	=R(\rho).
	\]
	Hence, letting $T\to\infty$ in \eqref{eq:cap}, we obtain
	\begin{equation}\label{eq:cap2}
		\Cap_{\G_N}(\overline B_r)\leq R(\rho)^{-1},
		\qquad \forall\,\rho>r,
	\end{equation}
	where $R(\rho)^{-1}$ is understood to be zero if $R(\rho)=\infty$.
	
	We now distinguish two cases. If $R(r)=\infty$, then, since $N(s)\geq1$, we have
	\[
	\int_r^\rho\frac{\dd s}{N(s)}
	\leq\rho-r<\infty.
	\]
	It follows from
	\[
	R(r)=\int_r^\rho\frac{\dd s}{N(s)}+R(\rho)
	\]
	that $R(\rho)=\infty$ for every $\rho>r$. Consequently,
	\[
	\Cap_{\G_N}(\overline B_r)=0=R(r)^{-1}.
	\]
	If $R(r)<\infty$, then
	\[
	0\leq R(r)-R(\rho)
	=\int_r^\rho\frac{\dd s}{N(s)}
	\leq\rho-r.
	\]
	Therefore,
	\[
	\lim_{\rho\downarrow r}R(\rho)=R(r)>0.
	\]
	Letting $\rho\downarrow r$ in \eqref{eq:cap2} yields
	\[
	\Cap_{\G_N}(\overline B_r)\leq R(r)^{-1}.
	\]
	In either case, we conclude that
	\begin{equation}\label{eq:chain-capacity-upper}
		\Cap_{\G_N}(\overline B_r)\leq R(r)^{-1}.
	\end{equation}
	Combining \eqref{eq:chain-capacity-lower} and
	\eqref{eq:chain-capacity-upper} proves
	\eqref{eq:chain-capacity}.
\end{proof}

Proposition~\ref{prop:chain-capacity} shows that the tail resistance $R(r)$ is precisely the reciprocal of the capacity of $\overline B_r$. In particular, for $\sigma\equiv1$, the general
capacity test for nonexistence in the natural distance reduces to the divergence of $\int_1^\infty rR(r)^{q-1}\dd r$. On the other hand, under the condition $R(0)<\infty$,
Theorem~\ref{thm:radial} shows that the existence
of a positive supersolution for a general radial
potential is equivalent to
\begin{equation}\label{eq:chain-exact-integral}
	\int_0^\infty N(r)\sigma(r)R(r)^q\dd r<\infty.
\end{equation}

In what follows, we compare these two integral conditions for suitable choices of the layer multiplicities $\{N_n\}_{n\geq0}$. This comparison will allow us to identify the critical volume-growth regimes and to establish the sharpness of our general nonexistence results.

We next consider a radial chain with a decaying potential. This example serves two purposes: it shows that the capacity and volume tests in Theorem~\ref{thm:adapted} recover the exact critical exponent given by Theorem~\ref{thm:radial}, and it demonstrates that the uniform positive lower bound on the potential in Theorem~\ref{thm:main} cannot simply be removed while keeping the same volume condition in the natural distance.

\begin{figure}[!htbp]
\hypersetup{hidelinks}
\centering
\begin{tikzpicture}[x=5cm,y=1cm,font=\small]
 \fill[pattern=north east lines,pattern color=black!35]
   (0.5,0.7) rectangle (1,4.65);
 \draw[dashed,black!60] (0.5,0.6) -- (0.5,4.75);
 \draw[dashed,black!60] (1,0.6) -- (1,4.75);

 \node[anchor=east,align=right] at (-0.13,4.1)
   {Positive classical supersolutions\\
    (Theorem~\ref{thm:radial})};
 \draw[->] (0,4.1) -- (1.72,4.1);
 \draw[line width=1.4pt] (0,4.1) -- (0.5,4.1);
 \draw[fill=white] (0,4.1) circle (2pt);
 \fill (0.5,4.1) circle (2pt);
 \node[above=5pt,fill=white,inner sep=2pt] at (0.25,4.1)
   {Nonexistence};
 \node[above=5pt,fill=white,inner sep=2pt] at (1.12,4.1)
   {Existence};

 \node[anchor=east,align=right] at (-0.13,2.65)
   {Adapted capacity and volume\\
    integrals (Theorem~\ref{thm:adapted})};
 \draw[->] (0,2.65) -- (1.72,2.65);
 \draw[line width=1.4pt] (0,2.65) -- (0.5,2.65);
 \draw[fill=white] (0,2.65) circle (2pt);
 \fill (0.5,2.65) circle (2pt);
 \node[above=5pt,fill=white,inner sep=2pt] at (0.25,2.65)
   {Divergence};
 \node[above=5pt,fill=white,inner sep=2pt] at (1.12,2.65)
   {Convergence};

 \node[anchor=east,align=right] at (-0.13,1.2)
   {Natural-distance volume integral\\
    (Theorem~\ref{thm:main})};
 \draw[->] (0,1.2) -- (1.72,1.2);
 \draw[line width=1.4pt] (0,1.2) -- (1,1.2);
 \draw[fill=white] (0,1.2) circle (2pt);
 \fill (1,1.2) circle (2pt);
 \node[above=5pt,fill=white,inner sep=2pt] at (0.4,1.2)
   {Divergence};
 \node[above=5pt,fill=white,inner sep=2pt] at (1.38,1.2)
   {Convergence};

 \draw[->] (0,0.25) -- (1.72,0.25) node[right] {$q$};
 \foreach \x/\lab in {0/1,0.5/{\frac32},1/2}
   {\draw (\x,0.31) -- (\x,0.19) node[below=3pt] {$\lab$};}
 \draw[line width=1.4pt] (0.5,-0.7) -- (1,-0.7);
 \draw[fill=white] (0.5,-0.7) circle (2pt);
 \fill (1,-0.7) circle (2pt);
 \node[anchor=west,font=\scriptsize] at (1.08,-0.7)
   {Counterexample interval: $\frac32<q\leq2$};
\end{tikzpicture}
\caption{Critical exponents for the radial chain in Example~\ref{ex:decaying-potential}, with $q>1$ throughout. Filled threshold points belong to the nonexistence or divergence interval. The hatched strip represents $3/2<q\leq2$, where the natural-distance volume integral \eqref{eq:decaying-adapted-growth5} diverges despite the existence of a positive classical supersolution; both adapted integrals \eqref{eq:decaying-adapted-growth3} and \eqref{eq:decaying-adapted-growth4} converge.}
\label{fig:decaying-potential}
\end{figure}
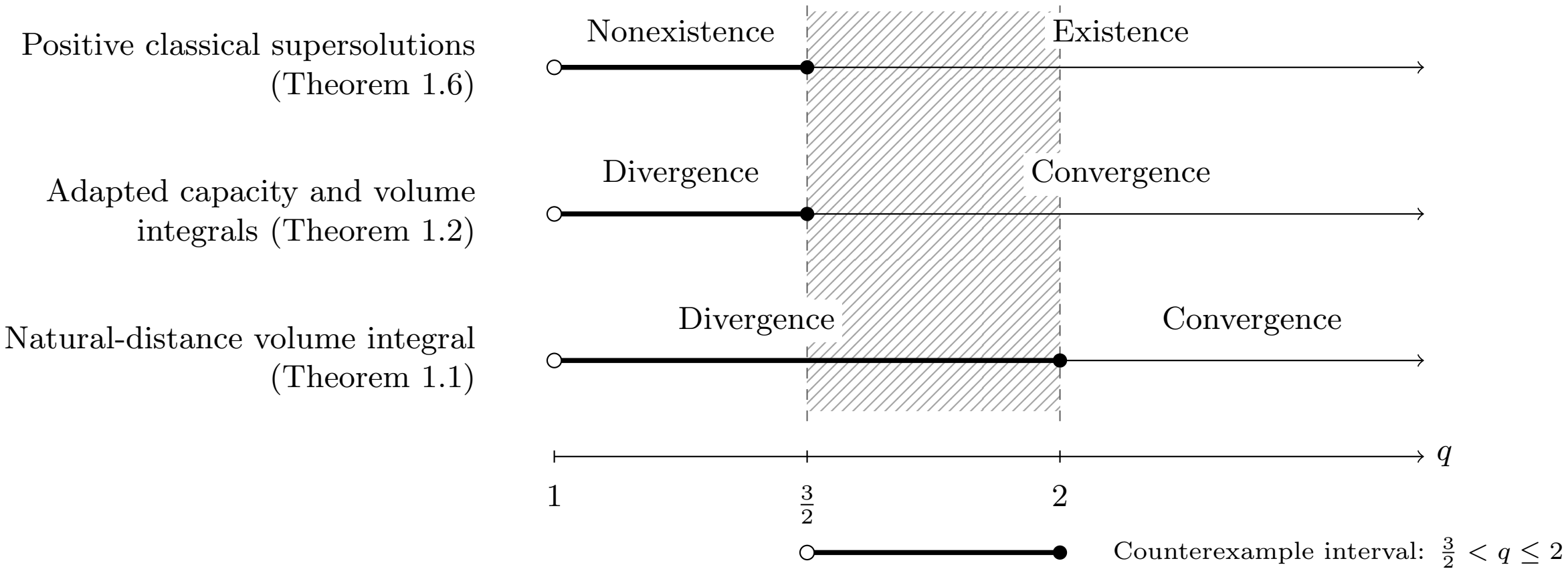

\begin{example}\label{ex:decaying-potential}
Let $\G_N$ be the radial chain with layer multiplicities
\[
 N_n=(n+1)^3,\qquad n\geq0.
\]
On each unit edge $e$ joining $v_n$ to $v_{n+1}$, with its physical coordinate $t\in[0,1]$ measured from $v_n$, set
\[
 \sigma_e(t)=(1+n+t)^{-1},\qquad
 k_e(t)=\sqrt{\sigma_e(t)}=(1+n+t)^{-1/2}.
\]
Thus, in the physical radial coordinate $r=n+t$, we have
\[
 \sigma(r)=(1+r)^{-1}.
\]
The potential is continuous and strictly positive on $\G_N$, but $\inf_{x\in\G_N}\sigma(x)=0$. Throughout the example, $q>1$.

\medskip
\noindent\textit{Step 1. The exact critical exponent.} By the definition of the radial multiplicity function,
\[
 N(r)=(\lfloor r\rfloor+1)^3\asymp(1+r)^3.
\]
More explicitly, for $r=n+t$, $n\geq0$ and $0\leq t<1$,
\[
 R(r)=\frac{1-t}{(n+1)^3}
       +\sum_{j=n+1}^\infty\frac{1}{(j+1)^3}.
\]
Equivalently, comparing the integrands in the definition of $R$, we also have
\[
 R(r)=\int_r^\infty\frac{\dd t}{N(t)}
 \asymp\int_r^\infty(1+t)^{-3}\dd t
 =\frac{1}{2}(1+r)^{-2}.
\]
In particular,
\[
 R(0)=\sum_{n=0}^\infty(n+1)^{-3}<\infty.
\]
Therefore, as $r\to\infty$,
\[
 N(r)\sigma(r)R(r)^q
 \asymp(1+r)^3(1+r)^{-1}(1+r)^{-2q}
 =(1+r)^{2-2q}.
\]
The integrand is locally integrable on $[0,\infty)$, so
\begin{equation*}
 \int_0^\infty N(r)\sigma(r)R(r)^q\dd r<\infty
 \quad\Longleftrightarrow\quad
 \int_1^\infty r^{2-2q}\dd r<\infty\quad\Longleftrightarrow\quad q>\frac32.
\end{equation*}
By Theorem~\ref{thm:radial}, a positive classical supersolution of \eqref{eq:problem} therefore exists if and only if $q>3/2$. The necessity statement of that theorem also rules out every nonzero nonnegative weak supersolution when $1<q\leq3/2$.

\medskip
\noindent\textit{Step 2. Capacity and volume in the adapted distance.}
Let $x\in\G_N$ have physical radius $r=d(o,x)$. Every path from $o$ to $x$ must traverse all intermediate radial levels, and the weight $k=\sqrt{\sigma}$ is the same on all edges at a given radius. Crossing the layers in order and then continuing to $x$ attains the least adapted length. Hence
\[
 s=d_\sigma(o,x)=\int_0^r(1+t)^{-1/2}\dd t
   =2\bigl(\sqrt{1+r}-1\bigr).
\]
Solving for $r$, we obtain
\begin{equation}\label{eq:decaying-distance}
 r=r(s):=s+\frac{s^2}{4}\asymp s^2
 \qquad\text{as }s\to\infty.
\end{equation}
The relation between the two distances is strictly increasing and unbounded. For every $s>0$, it gives the exact ball identities
\begin{equation}\label{eq:decaying-balls}
 B_{d_\sigma}(o,s)=B_d(o,r(s)),\qquad
 \overline B_{d_\sigma}(o,s)=\overline B_d(o,r(s)).
\end{equation}
In particular, every closed finite-radius adapted ball meets only finitely many layers, each containing finitely many edges. Thus the finite-edge hypothesis in Theorem~\ref{thm:adapted} is satisfied.

We first compute the weighted volume. By the radial integration formula \eqref{eq:integralofradial} and the ball identities \eqref{eq:decaying-balls},
\begin{equation}\label{eq:decaying-adapted-growth}
 \nu(B_{d_\sigma}(o,s))
 =\int_{B_d(o,r(s))}\sigma\dd m
   =\int_0^{r(s)}N(t)\sigma(t)\dd t
 \asymp\int_0^{r(s)}(1+t)^2\dd t
   \asymp r(s)^3\asymp s^6
 \qquad\text{as }s\to\infty,
\end{equation}
where we have used \eqref{eq:decaying-distance}. Capacity is still computed using the physical Dirichlet energy. Applying \eqref{eq:chain-capacity} to the same closed ball, we get
\begin{equation}\label{eq:decaying-adapted-growth2}
 \Cap_{\G_N}(\overline B_{d_\sigma}(o,s))=\Cap_{\G_N}(\overline B_d(o,r(s)))=R(r(s))^{-1}\asymp(1+r(s))^2\asymp s^4
 \qquad\text{as }s\to\infty.
\end{equation}
By \eqref{eq:decaying-adapted-growth2}, the capacity integral in Theorem~\ref{thm:adapted} satisfies
\begin{equation}\label{eq:decaying-adapted-growth3}
 \int_1^\infty
 s\,\Cap_{\G_N}(\overline B_{d_\sigma}(o,s))^{1-q}\dd s
 =\infty
 \quad\Longleftrightarrow\quad
 \int_1^\infty s^{5-4q}\dd s=\infty
 \quad\Longleftrightarrow\quad q\leq\frac32.
\end{equation}
Similarly, by \eqref{eq:decaying-adapted-growth}, its volume integral satisfies
\begin{equation}\label{eq:decaying-adapted-growth4}
 \int_1^\infty
 \frac{s^{2q-1}}{\nu(B_{d_\sigma}(o,s))^{q-1}}\dd s
 =\infty
 \quad\Longleftrightarrow\quad
 \int_1^\infty s^{5-4q}\dd s=\infty
 \quad\Longleftrightarrow\quad q\leq\frac32.
\end{equation}
Both integrals converge exactly when $q>3/2$. Thus the capacity and volume tests recover the exact critical exponent in this example. The existence of a positive classical supersolution in the convergence range follows from Theorem~\ref{thm:radial}, rather than from convergence alone.

\medskip
\noindent\textit{Step 3. Why the uniform positive lower bound matters.}
In the natural path distance $d$, the unweighted volume satisfies
\[
 m(B_d(o,r))=\int_0^rN(t)\dd t
 \asymp\int_0^r(1+t)^3\dd t
 \asymp r^4
 \qquad\text{as }r\to\infty.
\]
Hence the natural-distance volume integral in Theorem~\ref{thm:main} has the following divergence range:
\begin{equation}\label{eq:decaying-adapted-growth5}
 \int_1^\infty
 \frac{r^{2q-1}}{m(B_d(o,r))^{q-1}}\dd r=\infty
 \quad\Longleftrightarrow\quad
 \int_1^\infty r^{3-2q}\dd r=\infty\quad\Longleftrightarrow\quad q\leq2.
\end{equation}
It converges exactly when $q>2$. In particular, for every $3/2<q\leq2$, this integral diverges although Step~1 guarantees the existence of a positive classical supersolution. 

Thus the natural-distance volume condition in Theorem~\ref{thm:main} can fail to imply nonexistence when the potential approaches zero. The adapted distance accounts for the decay of the potential and gives the exact threshold for this radial chain. Figure~\ref{fig:decaying-potential} summarizes the comparison.
\end{example}

Example~\ref{ex:decaying-potential} gives the exact critical exponent for a decaying potential. We now show that the coefficient $(q-1)/2$ in \eqref{eq:finite-cap} cannot be increased. We use the Green function formula from the proof of Theorem~\ref{thm:radial} and the capacity argument from Proposition~\ref{prop:chain-capacity}. The idea is to choose a radial chain for which the ratio of the two integrals in \eqref{eq:finite-cap} tends to $(q-1)/2$.

\begin{proposition}\label{prop:sharp-capacity}
For each $q>1$, the coefficient $(q-1)/2$ in \eqref{eq:finite-cap} is optimal.
\end{proposition}
\begin{proof}
Fix $q>1$. On the radial chain constructed below, set $\sigma=k=1$. The adapted distance then agrees with the natural distance.

Set
\[
 a=\frac{2}{q-1},\qquad
 N_n=\left\lceil(n+1)^{1+a}\right\rceil,
 \qquad n\geq0,
\]
and consider the radial chain $\G_N$ defined at the beginning of this section. As already observed there, its closed finite-radius balls meet finitely many edges. The definition of $N(r)$ gives
\[
 N(r)\sim r^{1+a} \qquad\text{as }r\to\infty.
\]
Since $a>0$, the tail resistance in \eqref{eq:radial-R} is finite, and 
\[
 R(r)\sim\int_r^\infty s^{-1-a}\dd s
 =\frac1a r^{-a} \qquad\text{as }r\to\infty.
\]
Using $a(q-1)=2$, we obtain
\begin{equation}\label{eq:sharp-cap-profile}
 N(r)R(r)^q\sim a^{-q}r^{1+a-aq}
             =\frac{a^{-q}}r,\qquad
 rR(r)^{q-1}\sim a^{1-q}r^{1-a(q-1)}
             =\frac{a^{1-q}}r
  \qquad\text{as }r\to\infty.
\end{equation}
The integrals of these two functions over $[1,T]$ grow like $\log T$. The ratio of the two coefficients is $1/a=(q-1)/2$.

Take $T>1$ with $T\notin\mathbb N$. The distance from $o$ increases along each edge from $v_n$ to $v_{n+1}$, and $d(o,v_n)=n$. Thus $T$ is a regular radius by \eqref{eq:excr}. We use $D_T=B_d(o,T)$ and $G_T$ from the proof of Theorem~\ref{thm:radial}. By \eqref{eq:radial-R} and \eqref{eq:radial-finite-green},
\begin{equation}\label{eq:radgreen}
	 g_{D_T}(o,x)=G_T(r)=R(r)-R(T), \qquad r=d(o,x)<T.
\end{equation}

Fix $0<r<T$. Take a test function $\varphi$ in the definition of $\Cap_{D_T}(\overline B_r)$. Extend it by zero outside $D_T$ and take its radial average $\bar\varphi$ as in the proof of Proposition~\ref{prop:chain-capacity}. Then $\bar\varphi(r)\geq1$ because $\varphi\geq1$ on $\overline B_r$, and $\bar\varphi(T)=0$ because $\varphi$ vanishes on the boundary of $D_T$.
By Cauchy-Schwarz and \eqref{eq:radial-average-energy}, we have
\[
 \begin{aligned}
 1\leq|\bar\varphi(T)-\bar\varphi(r)|^2
 &=\left|\int_r^T\bar\varphi'(s)\dd s\right|^2\\
 &\leq G_T(r)\int_r^T N(s)|\bar\varphi'(s)|^2\dd s
 \leq G_T(r)\,\mathfrak a_{D_T}(\varphi,\varphi).
 \end{aligned}
\]
Thus every test function has energy at least $G_T(r)^{-1}$.

To attain this bound, take the radial test function $\varphi_0$ that equals one for $s\leq r$ and equals $G_T(s)/G_T(r)$ for $r<s\leq T$. The two pieces agree at $r$, and the function vanishes at $T$. By \eqref{eq:integralofradialder} and $G_T'(s)=-1/N(s)$, its energy is
\[
 \mathfrak a_{D_T}(\varphi_0,\varphi_0)=\int_r^T N(s)\left|\frac{G_T'(s)}{G_T(r)}\right|^2\dd s
 =\frac{1}{G_T(r)^2}\int_r^T\frac{\dd s}{N(s)}
 =G_T(r)^{-1}.
\]
Taking the infimum over all test functions, we deduce 
\begin{equation}\label{eq:sharp-cap-relative}
 \Cap_{D_T}(\overline B_r)
 =\left(\int_r^T\frac{\dd s}{N(s)}\right)^{-1}
 =G_T(r)^{-1},\qquad 0<r<T.
\end{equation}
The Green integral is already denoted by $M_{D_T}$ in \eqref{eq:radial-finite-energy}. For the capacity integral, write $I_T$. Since $\sigma=1$, by \eqref{eq:sharp-cap-relative}, the two integrals are
\begin{equation*}
 \begin{aligned}
 M_{D_T}&=\int_{D_T}g_{D_T}(o,x)^q\dd m(x)
          =\int_0^T N(r)G_T(r)^q\dd r,\\
 I_T&:=\int_0^T r\,\Cap_{D_T}(\overline B_r)^{1-q}\dd r
       =\int_0^T rG_T(r)^{q-1}\dd r.
 \end{aligned}
\end{equation*}
Both integrals are finite and positive. 

We now estimate $M_{D_T}$, $I_T$ and compute the limit of $M_{D_T}/I_T$. Using the identity $G_T(r)=R(r)-R(T)$ in \eqref{eq:radgreen}, we know $0\leq G_T\leq R<\infty$, so
\[
 M_{D_T}\leq\int_0^T N(r)R(r)^q\dd r,\qquad
 I_T\leq\int_0^T rR(r)^{q-1}\dd r.
\]
The contributions from $[0,1]$ are bounded independently of $T$. Integrating \eqref{eq:sharp-cap-profile} gives the upper bounds
\[
 M_{D_T}\leq\bigl(a^{-q}+o(1)\bigr)\log T,
 \qquad
 I_T\leq\bigl(a^{1-q}+o(1)\bigr)\log T.
\]
For the lower bounds, fix $0<\delta<1$ and restrict to $1\leq r\leq T^\delta$. Since $R$ is decreasing,
\[
 \sup_{1\leq r\leq T^\delta}
 \left|1-\frac{G_T(r)}{R(r)}\right|
 \leq\frac{R(T)}{R(T^\delta)}
 \sim T^{-a(1-\delta)}\longrightarrow0  \qquad\text{as }T\to\infty.
\]
Thus $G_T(r)/R(r)$ tends to one uniformly on this interval. For fixed $q$ and $\delta$, it follows that
\begin{equation*}
 M_{D_T}\geq(1-o(1))
           \int_1^{T^\delta}N(r)R(r)^q\dd r,\qquad
 I_T\geq(1-o(1))
       \int_1^{T^\delta}rR(r)^{q-1}\dd r  \qquad\text{as }T\to\infty.
\end{equation*}
Apply \eqref{eq:sharp-cap-profile} on $[1,T^\delta]$ and use $\log(T^\delta)=\delta\log T$. The lower bounds become
\[
 M_{D_T}\geq\bigl(\delta a^{-q}+o(1)\bigr)\log T,
 \qquad
 I_T\geq\bigl(\delta a^{1-q}+o(1)\bigr)\log T.
\]
Here all error terms tend to zero as $T\to\infty$ for fixed $\delta$. Divide the upper and lower bounds by $\log T$. First let $T\to\infty$, and then let $\delta\uparrow1$. The upper and lower bounds have the same limiting coefficients. Therefore,
\begin{equation}\label{eq:sharp-cap-logs}
 M_{D_T}\sim a^{-q}\log T,\qquad
 I_T\sim a^{1-q}\log T,\qquad
 \frac{M_{D_T}}{I_T}\longrightarrow\frac1a=\frac{q-1}{2}.
\end{equation}

The limit in \eqref{eq:sharp-cap-logs} is taken through noninteger radii. If a larger coefficient $c>(q-1)/2$ were valid in \eqref{eq:finite-cap}, it would require $M_{D_T}/I_T\geq c$ at every such radius. For sufficiently large $T$, the ratio is less than $c$, a contradiction. Thus the coefficient in Proposition~\ref{prop:lower} is optimal.
\end{proof}

\subsection{Sharp logarithmic and iterated-logarithmic endpoints}
\label{sec:sharp}

We now turn from the capacity estimate to the volume bounds in Corollary~\ref{cor:volume}, which give conditions for nonexistence. To check how sharp these bounds are, fix the number $s$ of logarithms. We keep the power of $r$ and the powers of the first $s-1$ logarithms fixed. We change only the exponent $\theta$ of the last logarithm. We then use Theorem~\ref{thm:radial} to determine for which values of $\theta$ the resulting chains admit a positive supersolution.

For sufficiently large $r$, $\log_j r$ means applying the logarithm $j$ times. When $s=1$, the product before the last logarithm is empty and equals one, so the volume formula has just one logarithmic factor.

\begin{proof}[Proof of Theorem~\ref{thm:sharp}]
Choose an integer $r_0$ so large that $\log_s r_0\geq1$. For $r\geq r_0$, set
\[
 f(r)=r^{\frac{q+1}{q-1}}
 \left(\prod_{j=1}^{s-1}(\log_j r)^{\frac{1}{q-1}}\right)
 (\log_s r)^\theta.
\]
Use $N_n=\lceil f(n)\rceil$ for $n\geq r_0$ and $N_n=1$ for $0\leq n<r_0$. These are positive integers, so they define a radial chain $\G_N$ as in Section~\ref{sec:radial}. The finitely many initial layers allow us to use the logarithms only where they are defined and positive.

We first compare $N(r)=N_{\lfloor r\rfloor}$ with $f(r)$. Taking the logarithm of the product, we get
\[
 \log f(r)=\frac{q+1}{q-1}\log r
 +\frac{1}{q-1}\sum_{j=1}^{s-1}\log(\log_j r)
 +\theta\log(\log_s r).
\]
By the chain rule, $(\log_1 r)'=1/r$ and $(\log_{j+1}r)'=(\log_j r)'/\log_j r$. Thus
\[
 \frac{\mathrm d}{\mathrm dr}\log(\log_j r)
 =\frac{(\log_j r)'}{\log_j r}
 =\frac{1}{r\prod_{\ell=1}^{j}\log_\ell r}.
\]
Differentiate $\log f(r)$ and multiply by $r$. Since each $\log_\ell r$ tends to infinity, we obtain
\begin{equation}\label{eq:derivative limit}
 \frac{rf'(r)}{f(r)}
=\frac{q+1}{q-1}
+\frac{1}{q-1}\sum_{j=1}^{s-1}
\frac{1}{\prod_{\ell=1}^{j}\log_\ell r}
+\frac{\theta}{\prod_{\ell=1}^{s}\log_\ell r}
\longrightarrow\frac{q+1}{q-1}\qquad\text{as }r\to\infty.
\end{equation}
For sufficiently large $r_1\geq r_0$ and $r\geq r_1$, it follows from \eqref{eq:derivative limit} that 
\[
 \log\frac{f(r)/r}{f(r_1)/r_1}
 =\int_{r_1}^r\left(\frac{tf'(t)}{f(t)}-1\right)\frac{\dd t}{t}
 \geq\frac{1}{q-1}\log\frac{r}{r_1}.
\]
In particular, $f(r)/r\to\infty$. By \eqref{eq:derivative limit}, we obtain $|f'(t)/f(t)|\leq C/t$ for large $t$, so
\[
 \left|\log\frac{f(r)}{f(\lfloor r\rfloor)}\right|
 \leq\int_{\lfloor r\rfloor}^{r}\left|\frac{f'(t)}{f(t)}\right|\dd t
 \leq C\log\frac{r}{\lfloor r\rfloor}\longrightarrow0\qquad\text{as }r\to\infty.
\]
Since $N(r)=\lceil f(\lfloor r\rfloor)\rceil$ for $r\geq r_0$,
\[
 \frac{f(\lfloor r\rfloor)}{f(r)}
 \leq\frac{N(r)}{f(r)}
 <\frac{f(\lfloor r\rfloor)}{f(r)}+\frac{1}{f(r)}.
\]
Both bounds tend to one, so $N(r)\sim f(r)$.

We next use $N(r)\sim f(r)$ and \eqref{eq:derivative limit} to compute the volume and tail resistance. We have
\begin{align*}
 \frac{\mathrm d}{\mathrm dr}\bigl(rf(r)\bigr)
 &=f(r)\left(1+\frac{rf'(r)}{f(r)}\right)
 \sim\frac{2q}{q-1}N(r),\\
 -\frac{\mathrm d}{\mathrm dr}\left(\frac{r}{f(r)}\right)
 &=\frac{1}{f(r)}\left(\frac{rf'(r)}{f(r)}-1\right)
 \sim\frac{2}{q-1}\frac{1}{N(r)}.
\end{align*}
Fix $r_1$ sufficiently large and integrate the two comparisons over $[r_1,r]$ and $[r,\infty)$, respectively. Using $t/f(t)\to0$ as $t\to\infty$, we obtain from \eqref{eq:integralofradial} and \eqref{eq:radial-R}
\begin{equation}\label{eq:sharp-asympt-volume}
 m(B(o,r))
 =\int_0^{r_1}N(t)\dd t+\int_{r_1}^r N(t)\dd t
 \sim\frac{q-1}{2q}\bigl[tf(t)\bigr]_{r_1}^{r}
 \sim\frac{q-1}{2q}\,rf(r),
\end{equation}
\begin{equation}\label{eq:sharp-asympt-R}
	 R(r)=\int_r^\infty\frac{\dd t}{N(t)}
	\sim-\frac{q-1}{2}\left[\frac{t}{f(t)}\right]_{r}^{\infty}
	=\frac{q-1}{2}\,\frac{r}{f(r)}.
\end{equation}
The asymptotic relation \eqref{eq:sharp-volume} follows directly from \eqref{eq:sharp-asympt-volume}. Moreover, by \eqref{eq:sharp-asympt-R} and the fact that $N\geq1$, we have
\[
R(0)=\int_0^r\frac{\dd t}{N(t)}+R(r)
\leq r+R(r)<\infty
\]
for sufficiently large $r$.

We now apply \eqref{eq:radial-classification} with $\sigma=1$. The integrand of $M$ is locally integrable since $N$ is locally bounded and $R(r)\leq R(0)$. By $N(r)\sim f(r)$ and \eqref{eq:sharp-asympt-R},
\begin{equation*}
 N(r)R(r)^q
 \sim\left(\frac{q-1}{2}\right)^q r^q f(r)^{1-q}=\left(\frac{q-1}{2}\right)^q
   \frac{1}{r\left(\prod_{j=1}^{s-1}\log_j r\right)
                  (\log_s r)^{\theta(q-1)}}.
\end{equation*}
As in the proof of Corollary~\ref{cor:volume}, set $t=\log_s r$, so
\[
 \dd t=\frac{\dd r}{r\prod_{j=1}^{s-1}\log_j r}.
\]
It then follows that
\begin{align*}
 M<\infty
 &\quad\Longleftrightarrow\quad
 \int_{r_0}^\infty
 \frac{\dd r}{r\left(\prod_{j=1}^{s-1}\log_j r\right)
                 (\log_s r)^{\theta(q-1)}}<\infty\\
 &\quad\Longleftrightarrow\quad
 \int_{\log_s r_0}^\infty t^{-\theta(q-1)}\dd t<\infty\\
 &\quad\Longleftrightarrow\quad\theta>\frac{1}{q-1}.
\end{align*}
The claimed existence threshold now follows from Theorem~\ref{thm:radial}.

When $\theta>1/(q-1)$, take the positive classical supersolution $u=AH$ constructed in Theorem~\ref{thm:radial}. The second term in \eqref{eq:radial-H} is nonnegative, so $H(r)/R(r)\geq\int_0^r N(t)R(t)^q\dd t$. Together with $H(r)\leq MR(r)$ from \eqref{eq:radial-bound}, this gives
\[
 0\leq M-\frac{H(r)}{R(r)}
 \leq \int_r^\infty N(t)R(t)^q\dd t
 \longrightarrow 0
 \qquad\text{as }r\to\infty,
\]
since $M<\infty$. Thus $H(r)/R(r)\to M$, and \eqref{eq:sharp-asympt-R} yields the decay of $u$,
\[
 u(r)\sim AMR(r)\sim \frac{AM(q-1)}{2}\,\frac{r}{f(r)}
 \qquad\text{as }r\to\infty.
\]
\end{proof}

\begin{remark}
	The integrability condition in \eqref{eq:radial-classification} is closely related to the radial ODE approach in \cite[Proposition~3.1]{GS}, where Grigor'yan and Sun introduce
	\[
	\gamma(r)=\int_r^\infty\frac{\dd t}{\alpha(t)}
	\]
	and impose an integrability condition on $\gamma^q|\beta|$ to study an exterior radial equation. Taking $\alpha=N$ and $\beta=N\sigma$, we recover the integral appearing in \eqref{eq:radial-classification}.
	
	In the present setting, however, $N$ is an integer-valued piecewise constant function whose values may vary arbitrarily from one layer to another. The construction in \eqref{eq:radial-H} yields a positive function defined on the entire metric graph and satisfying the Kirchhoff
	condition at every vertex, including the root.
	
	Related smooth models with iterated-logarithmic growth have been considered in \cite{QS}. Our radial chains provide metric-graph counterparts of these models and demonstrate the sharpness of the general volume bounds for nonexistence.
\end{remark}

\noindent
\textbf{Acknowledgements} Y. Lin is supported by the National Natural Science Foundation of China (Grant No. 12471088). Y. Sun was funded by the National Natural Science Foundationof China (Grant No. 12371206) and the Fundamental Research Funds for the Central Universities, No. 050-63263078.\\

\noindent\textbf{Conflict of interest}
The authors declare there are no conflicts of interest regarding the publication of this paper.
\\

\noindent\textbf{Data availability}
Data sharing is not applicable as no datasets were used or analysed during the current study.
\\

\section*{Declaration on the use of generative AI}
This manuscript combines mathematics developed by the authors with AI-assisted research. During its preparation, the authors used ChatGPT (GPT-6.2 Sol and GPT-6.3 Astra) to assist with literature searches, the exploration and review of proof strategies, checking calculations and hypotheses, and drafting and revising parts of the exposition and LaTeX source. The final manuscript, including its statements and proofs, is the work of the authors. AI-generated suggestions were treated as proposals for review; the authors are responsible for the accuracy of the mathematical content and references.

The involvement of AI tools by section was as follows:
\begin{itemize}
	\item \textbf{Section 1 (Introduction):} The Introduction was written by the authors. AI assistance related mainly to literature and novelty review and to checking references relevant to the framing of the results.
	\item \textbf{Section 2 (Metric graph calculus and finite Green functions):} AI was used to help develop, organize, and check parts of the analysis and exposition concerning weak and classical formulations, adapted distances, finite cut domains, Green functions, and capacities. The interaction also helped identify technical issues involving artificial boundary points, Kirchhoff and Neumann conditions, and the treatment of edges carrying zero current. The authors reviewed and incorporated the material in this section.
	\item \textbf{Section 3 (Green functions, capacity estimates, and Liouville theorems):} The authors used AI to develop and refine candidate proofs for the continuous metric-graph arguments based on Green-current path decompositions, one-dimensional Hardy estimates, relative capacity, and first-hitting points. AI also helped review hypotheses and limiting steps in the resulting Liouville criteria. The discrete flow-decomposition and Green-testing methods that inform this section are attributed to the relevant prior work in the manuscript. The authors take responsibility for the final arguments and their scope.
	\item \textbf{Section 4 (Radial chains and sharp geometric examples):} AI-assisted research contributed to developing and checking the radial-chain solvability criterion, the construction of positive supersolutions, and examples realizing sharp logarithmic and iterated-logarithmic endpoints. The authors selected, revised, and take responsibility for the constructions and proofs presented in the manuscript.
\end{itemize}

\end{document}